\documentclass[twoside,letterpaper]{article}
\usepackage[preprint]{aistats2027}
\usepackage[overload]{textcase}
\usepackage{amsmath, amssymb, amsthm, bm}
\usepackage{enumitem}
\usepackage{bbm}
\usepackage[hidelinks]{hyperref}
\usepackage{color}
\usepackage{comment}
\theoremstyle{plain}

\usepackage{graphicx}
\usepackage{subcaption}

\newtheorem{theorem}{Theorem}

\newtheorem{proposition}{Proposition}

\newtheorem{lemma}{Lemma}
\newtheorem*{lemma*}{Lemma}

\theoremstyle{remark}
\newtheorem{remark}{Remark}

\newcommand{\D}{\mathcal{D}}

\newcommand{\pa}[1]{\left(#1\right)}

\begin{document}
\runningtitle{Interaction in Private Estimation for Gaussian Time Series}
\runningauthor{Yann Issartel, Timoth\'ee Ly, Fran\c{c}ois Roueff}

\twocolumn[
\aistatstitle{Interaction in Private Estimation for Gaussian Time Series:\\
More Pain, No Gain}
\aistatsauthor{Yann Issartel \And Timoth\'ee Ly \And Fran\c{c}ois Roueff}
\vspace{4pt}
\aistatsaddress{LTCI, T\'el\'ecom Paris, Institut Polytechnique de Paris}
]

\begin{abstract}
We study two estimation problems for centered stationary Gaussian processes under local differential privacy (LDP): spectral density estimation and fixed-lag autocovariance estimation. 
When restricted to non-interactive LDP mechanisms, the minimax rates for both problems are known to involve an effective sample size $N\alpha^4$.
For small $\alpha$, this is much smaller than the usual $N\alpha^2$ for independent observations.
Interestingly, previous work reports that allowing sequentially interactive mechanisms restores the larger effective sample size $N\alpha^2$.
Our main result, however, shows that no such improvement is possible:
for both problems, the effective sample size remains $N\alpha^4$.
Thus, the extra effort of designing sequentially interactive estimators brings no gain: simple non-interactive estimators are already minimax optimal.
Our lower bounds rely on a new control of the KL divergence between privatized Gaussian laws, valid uniformly over all sequentially interactive LDP mechanisms.
\end{abstract}

%\medskip
%\noindent\textbf{MSC 2020:}
%62G05; 62M15; 62C20.

%\tableofcontents

%%%%%%

\section{Introduction}  \label{section-intro}

Dependent observations arise in applications such as mobility
tracking, electricity monitoring, and surveys conducted through
social networks~\cite{deMontjoyeEtAl2013,VoyezEtAl2025,Goodman1961}.
These data can reveal sensitive information, motivating statistical
methods that preserve privacy while learning dependence structures.

Differential privacy provides a formal framework for protecting
individual data~\cite{Dwo06}.
In its local model, each observation is privatized before being
communicated to the statistician, removing the need for a trusted
curator~\cite{duchi2018minimax}.
Sequential interaction additionally allows each release to depend
on previous private releases.
We investigate whether this flexibility improves the estimation
of dependence in stationary Gaussian processes.

To study this question, we consider two classical statistical
problems for centered stationary Gaussian processes: estimating
a fixed-lag autocovariance coefficient and recovering the spectral
density. These problems have been studied under local differential
privacy (LDP) in~\cite{kroll2024nonparametric,butucea2025nonparametric,issartel2026privacy}.
We first recall their non-interactive LDP minimax rates,
then present our result for sequential interaction.

%\ya: ci-dessus j'ai ajouté un eprhase LDP + 3 ref (dont Kroll) pour Reviewer 2

\paragraph{Fixed-lag autocovariance coefficient and spectral density estimation.} 
Let \(X=(X_t)_{t\in\mathbb Z}\) be a centered real-valued stationary
Gaussian process with spectral density \(f\). 
Its autocovariance function, denoted \(\gamma_f\), is defined by
\(\gamma_f(h)=\operatorname{Cov}(X_0,X_h)\), for \(h\in\mathbb Z\) and
is given by the Fourier coefficients of \(f\):
\begin{equation}
\label{eq:gamma-fourier-inversion}
\gamma_f(h)
=
\int_{-\pi}^{\pi}f(\lambda)e^{ih\lambda}\,d\lambda,
\qquad h\in\mathbb Z.
\end{equation}
Under the summability assumptions imposed below, \(f\) admits in turn
the pointwise Fourier representation
\begin{equation}
\label{eq:f-fourier-representation}
f(\lambda)
\ = \
\frac{1}{2\pi}
\sum_{h\in\mathbb Z}\gamma_f(h)e^{-ih\lambda},
\qquad \lambda\in[-\pi,\pi].
\end{equation}
Since \(X\) is Gaussian, its law is fully determined by \(\gamma_f\), or
equivalently by \(f\). We refer to \cite{brockwell1991time} for background
on stationary Gaussian processes and spectral densities.

Given the first \(N\) observations $X_1,\ldots,X_N$ of the process $X$, we consider two
estimation problems. The first is to estimate the autocovariance coefficient \(\gamma_f(h)\) at a fixed lag \(h\geq 1\), with squared-error loss. 
The second is to estimate the spectral density \(f\),
with squared \(L^2([-\pi,\pi])\)-loss. 

We now specify the class of spectral densities over which these two
estimation problems are studied. 
The value \(\gamma_f(0)\) is the marginal variance and measures the
overall scale of the process. When \(\gamma_f(0)>0\), the normalized
dependence structure is described by the autocorrelation function
\(\rho_f(h)=\gamma_f(h)/\gamma_f(0)\), \(h\in\mathbb Z\).
This leads to the following parameter class, which controls these two
components separately. 
For fixed constants $C_0\geq1$, $C_1>0$ and $s>1/2$,
let $\mathcal F(C_0,C_1,s)$ denote the class of spectral
densities $f$ such that
\begin{equation}
\label{defi-parameter-class-F}
\gamma_f(0)\in[C_0^{-1},C_0],
\quad
\sum_{h\in\mathbb Z\setminus\{0\}}
|h|^{2s}|\rho_f(h)|^2\le C_1^2.
\end{equation}
In this class, the variance \(\gamma_f(0)\) is bounded from below and
above, while the autocorrelation sequence satisfies a Sobolev-type
decay condition. 
 Such assumptions are standard in minimax estimation, even without privacy; see, for example, \cite{GolubevNussbaumZhou2010}.

%ya: j'ai ajouté la phrase ci-dessus pour le Reviewer 1

%%%%%%

\subsection{Non-interactive LDP: model and known rates}

\paragraph{Local differential privacy (LDP): the non-interactive model.}
For \(\alpha>0\), let \(\mathcal M_\alpha\) denote the class of all
Markov kernels \(K\), from \(\mathbb R\) to an arbitrary standard Borel
space, satisfying
\begin{equation}
\label{eq:alpha-ldp-cond}
K(S\mid x)
\leq
e^\alpha K(S\mid x'),
\end{equation}
for all \(x,x'\in\mathbb R\) and all measurable sets \(S\) of the
output space of \(K\).
Such a kernel is called \(\alpha\)-locally differentially private
(\(\alpha\)-LDP).

In the non-interactive model of local differential privacy,
the statistician receives a privatized variable \(Z_i\) in place of each observation \(X_i\); we write $Z=(Z_1,\ldots,Z_N)$ for the privatized sample.
For each \(i\in[N]\), where \([N]:=\{1,\ldots,N\}\), let \(K_i\) be a
Markov kernel from \(\mathbb R\) to an arbitrary standard Borel space.
Conditionally on the whole process \(X\), the variables
\(Z_1,\ldots,Z_N\) are independent and satisfy
\(Z_i\sim K_i(\cdot\mid X_i)\), \(i\in[N]\).
We assume that \(K_{1:N}=(K_1,\ldots,K_N)\) belongs to
\(\mathcal M_\alpha^N\), meaning that \(K_i\in\mathcal M_\alpha\) for
every \(i\in[N]\), and call such \(K_{1:N}\) a \textit{non-interactive
\(\alpha\)-LDP mechanism}.

%%%%%%

\paragraph{Minimax rates under non-interactive LDP.}

For a spectral density \(f\) and
a privacy mechanism \(K_{1:N}\),  write
\(P_{f,K_{1:N}}\) for the joint law of \((X,Z)\), and
\(\mathbb E_{f,K_{1:N}}\) for the corresponding expectation.
Write \(\|\cdot\|\) for the norm of
\(L^2([-\pi,\pi])\).

Previous work~\cite[Theorems~1 and~3]{issartel2026privacy} establishes the following minimax rate for the $L^2$ recovery of the spectral density.
For every \(N\geq2\) and every \(\alpha>0\), the minimax risk
\[
\inf_{K_{1:N}\in\mathcal M_\alpha^N} \inf_{\hat f}
\sup_{f\in\mathcal F(C_0,C_1,s)}
\mathbb E_{f,K_{1:N}}\left[\|\hat f(Z)-f\|^2\right]
\]
is, up to constants depending only on $(C_0,C_1,s)$,
\begin{equation}
\underset{C_0,C_1,s}{\asymp}
1\wedge\left[(\alpha^4\wedge1)N\right]^{-\frac{2s}{2s+1}}.
\label{eq:minimax-risk-spectral-density}
\end{equation}
Here, the second inf is over all measurable \(L^2([-\pi,\pi])\)-valued
estimators based on the privatized sample \(Z\). The notation
\(a\underset{S}{\asymp}b\) for a list $S$ of quantities means that
$a/b$ and $b/a$ are upper bounded by some finite positive constants
depending only on these quantities. These two constants are universal
if the list $S$ is empty.

A striking feature of the result in
\eqref{eq:minimax-risk-spectral-density} is the \(\alpha^4\) privacy
cost: in the strong privacy regime \(\alpha\leq1\),
\eqref{eq:minimax-risk-spectral-density} shows that local privacy
reduces the effective sample size from \(N\) to \(N\alpha^4\).  This
contrasts sharply with the usual \(\alpha^2\) dependence found in much
of the LDP literature for i.i.d. observations.

Turning to fixed-lag autocovariance estimation, the same unusual
$\alpha^4$ privacy cost already arises when estimating a single
coefficient~\cite[Propositions~3 and~4]{issartel2026privacy}.
For fixed \(h\geq1\), all \(N\geq h+1\) and all \(\alpha>0\), the minimax risk
\[
\inf_{K_{1:N}\in\mathcal M_\alpha^N} \inf_{\hat g}
\sup_{f\in\mathcal F(C_0,C_1,s)}
\mathbb E_{f,K_{1:N}}\left[|\hat g(Z)-\gamma_f(h)|^2\right]
\]
is, up to constants depending only on $(C_0,C_1,s,h)$,
\begin{equation}
\underset{C_0,C_1,s,h}{\asymp}
1\wedge\left[(\alpha^4\wedge1)(N-h)\right]^{-1}.
\label{minimax-rate:lag-h-autocovariance}
\end{equation}
Here, the second inf is over all real-valued measurable estimators
based on the privatized sample \(Z\).

The testing result of~\cite[Proposition~5]{issartel2026privacy}
further shows that the $\alpha^4$ privacy cost persists locally
around every spectral density bounded away from zero.
It is therefore not an artifact of the global supremum over $\mathcal F(C_0,C_1,s)$ or of a pathological least favorable spectral density.

\begin{remark}
    The upper-bound constant in~\eqref{minimax-rate:lag-h-autocovariance}
    is independent of $h$, while the lower-bound constant depends on $h$
    because of the Sobolev class $\mathcal F(C_0,C_1,s)$.
    We use this class here for simplicity, to present both estimation
    problems in a common framework; without this Sobolev constraint,
    \cite[Proposition~5]{issartel2026privacy} provides a testing lower
    bound with a constant independent of $h$.
\end{remark}

%\smallskip 

\textbf{Question of the present paper:} Can sequential
interaction improve the dependence on the privacy parameter and restore
an effective sample size of order \(N\alpha^2\)?

\begin{remark}
 The distinction between $N\alpha^2$ and $N\alpha^4$ matters when
$\alpha$ can shrink with $N$. Indeed, in this paper, as in earlier
work on these problems~\cite{kroll2024nonparametric,butucea2025nonparametric,issartel2026privacy},
minimax rates are given up to multiplicative constants.
Thus, if $\alpha$ is fixed, then $\alpha^2$ and $\alpha^4$ are just
constants, and the effect of privacy does not show up in the rate (as it is absorbed into the multiplicative constants).
\end{remark}

%\ya: jai ajouté cette Rmq pour le Reviewer 3

%%%%%
%%%%%%%

\subsection{Sequential interaction: model and main result}

To formulate the above question precisely, we now introduce the
sequentially interactive LDP model.

\smallskip 
\noindent \textbf{The sequentially interactive LDP model.}
For each \(i\in[N]\), let \(\mathcal Z_i\) be an arbitrary standard
Borel space and let \(K_i\) be a Markov kernel from
\(\mathbb R\times\mathcal Z_1\times\cdots\times\mathcal Z_{i-1}\)
to \(\mathcal Z_i\), with the convention that \(K_1\) is a Markov
kernel from \(\mathbb R\) to \(\mathcal Z_1\).
Conditionally on the whole process \(X\), the privatized variables are
generated sequentially according to
\begin{equation}
\label{eq:sequential-generation}
Z_i\mid X,Z_{1:(i-1)}
\, \sim \, K_i(\cdot\mid X_i,Z_{1:(i-1)}),
\end{equation}
for \(i\in[N]\).
Thus, \(Z_i\) depends on the original sample only through \(X_i\), but
may also depend on the previously released variables
\(Z_1,\ldots,Z_{i-1}\).  In this case, we call the resulting
$K_{1:N}=(K_1,\ldots,K_N)$ a \textit{sequentially interactive
  mechanism}.

For \(\alpha>0\), let
\(\mathcal M_{\alpha,\mathrm{int}}^N\) denote the class of all such
mechanisms \(K_{1:N}=(K_1,\ldots,K_N)\) such that, for all
\(i\in[N]\) and
\(z_{1:(i-1)}\in\mathcal Z_1\times\cdots\times\mathcal Z_{i-1}\),
the Markov kernel
\(K_i(\cdot\mid\cdot,z_{1:(i-1)})\) belongs to
\(\mathcal M_\alpha\).
That is, condition~\eqref{eq:alpha-ldp-cond} holds for each
\(K_i\), with the previous releases \(z_{1:(i-1)}\) held fixed.
Such a mechanism is called a \textit{sequentially interactive
\(\alpha\)-LDP mechanism}.
The non-interactive class \(\mathcal M_\alpha^N\) is a subclass of
\(\mathcal M_{\alpha,\mathrm{int}}^N\).

%%%

\paragraph{Minimax rates under sequentially interactive LDP.}

The work \cite{butucea2025nonparametric} claims that sequential
interaction decreases the cost induced by the privacy parameter relative
to non-interactive procedures, both for estimating a fixed-lag
autocovariance coefficient and for \(L^2\)-recovery of the spectral
density. In particular, their interactive rates involve \(N\alpha^2\),
rather than \(N\alpha^4\); see \cite[Theorems~3 and~7]{butucea2025nonparametric}.  Surprisingly, the following result
contradicts these claims by showing that no such improvement is
possible: the effective sample size actually remains \(N\alpha^4\)
under sequentially interactive local privacy.

\begin{theorem}
\label{thm:interactive-rates}
The two non-interactive minimax rates
\eqref{eq:minimax-risk-spectral-density} and
\eqref{minimax-rate:lag-h-autocovariance} remain valid when the class
\(\mathcal M_\alpha^N\) of non-interactive \(\alpha\)-LDP mechanisms is enlarged to the class
\(\mathcal M_{\alpha,\mathrm{int}}^N\) of sequentially interactive
\(\alpha\)-LDP mechanisms.
\end{theorem}

The upper bounds follow immediately from the non-interactive procedures
constructed in \cite[Theorem~3 and Proposition~3]{issartel2026privacy}, since every non-interactive mechanism is also sequentially interactive.
The new contribution here is the matching lower bounds, which show
that no sequentially interactive mechanism can improve these rates.

%%%%%

\paragraph{Comparison with \cite{butucea2025nonparametric}.}
We now explain why the estimators proposed
in~\cite{butucea2025nonparametric} do not attain their claimed
\(N\alpha^2\)-based rates.
This point may be of independent interest because it concerns the
proposed estimation procedures themselves (rather than just a
technical point in the analysis), and because similar errors could
easily arise in other sequentially interactive constructions.

The issue is most clearly seen in the fixed-lag estimator introduced before Theorem~3 of \cite{butucea2025nonparametric}. 
The construction first releases $Z_{i-h}=\widetilde X_{i-h}+\xi_{i-h}$, where
\[
\xi_{i-h}\sim\operatorname{Lap}(4\tau_N/\alpha),\quad
\widetilde X_{i-h}:=(X_{i-h}\wedge\tau_N)\vee(-\tau_N),
\]
and then forms the product \(W_{i,h}=X_iZ_{i-h}\).
The idea is interesting: the earlier private release \(Z_{i-h}\) is reused to construct a proxy for the lag-\(h\) autocovariance, which is well-motivated since its expectation approximately matches the target: \(\mathbb E[W_{i,h}]\approx\mathbb E[X_iX_{i-h}]=\gamma_f(h)\).
Finally, to release \(W_{i,h}\) privately, the construction naturally clips it at a poly-log level
\[\widetilde\tau_N \ \asymp \ \log^{1+\delta}(N)\tau_N^2,
\qquad \text{ for some } \delta>0,\]
thus defining $\widetilde W_{i,h}:=(W_{i,h}\wedge\widetilde\tau_N)\vee(-\widetilde\tau_N)$,
before adding a second Laplace noise calibrated to this threshold $\widetilde\tau_N$.
Unfortunately, the clipping level \(\widetilde\tau_N\) does not account for the privacy noise already introduced in \(Z_{i-h}\).
Indeed, \(W_{i,h}\) contains the term \(X_i\xi_{i-h}\), whose scale grows as \(\tau_N/\alpha\), whereas \(\widetilde\tau_N\) does not depend on \(\alpha\).
Hence, for small \(\alpha\), the clipped product \(\widetilde W_{i,h}\) is driven by the privacy noise and no longer preserves the covariance signal.

This suggests a simple correction: replace the clipping threshold
$\widetilde\tau_N$ by $\widetilde\tau_N/\alpha$ to account for the
noise in the first release $Z_{i-h}$.
Then, the second Laplace noise must be calibrated to this
larger threshold: its scale becomes proportional to
$\widetilde\tau_N/\alpha^2$.
Its contribution to the variance of the estimator
is therefore of order $1/(N\alpha^4)$, up to log factors.
Thus, correcting the clipping threshold brings back the
$\alpha^4$ privacy cost as predicted by our lower bounds.
This will also be illustrated in our numerical simulations.

For completeness, the technical error in the analysis in~\cite{butucea2025nonparametric} can be traced to the concentration bound used in the proof of Theorem~3: $N\,\mathbb P(|\xi_{i-h}|\geq \widetilde\tau_N/\tau_N)\lesssim N^{-3}$
for the Laplace noise $\xi_{i-h}$ defined above.
Since both thresholds $\tau_N$ and  $\widetilde\tau_N$ grow only
poly-logarithmically with $N$, this bound fails for sufficiently small
$\alpha$. 

The $L^2$ spectral-density estimator underlying their Theorem~7 starts from the same construction and again clips the resulting products at a threshold that does not scale with the privacy parameter $\alpha$. It is therefore affected by the same mismatch between the scale of the privacy noise and the clipping threshold, which invalidates the claimed $N\alpha^2$-based rate.

%%%%%%

%%%%%%%%%%%%%%%%%%

\section{KL bounds under sequential interaction}  \label{section-estimators-upper-bounds}

The rates in~\eqref{eq:minimax-risk-spectral-density}
and~\eqref{minimax-rate:lag-h-autocovariance} are already attained by
non-interactive procedures~\cite{issartel2026privacy}.  To prove
Theorem~\ref{thm:interactive-rates}, the challenge is to show matching
lower bounds for the larger class of sequentially interactive
mechanisms. The following KL bound in
Theorem~\ref{thm:KL-bound-gaussian} is pivotal to obtain these lower
bounds.

\subsection{Key result}
\label{section:2.1.main-result}

\textit{Notation.} For probability measures $P$ and $Q$ on a common measurable space,
write $P\ll Q$ when $P$ is absolutely continuous with respect to $Q$.
Their KL divergence is defined by
\[
\D(P\|Q)
:=
\int \log\!\left(\frac{dP}{dQ}\right)\,dP
\]
if $P\ll Q$, and $\D(P\|Q):=+\infty$ otherwise.
Throughout, $\log$ denotes the natural logarithm.
Recall that $P_{f,K_{1:N}}$ is the joint law of $(X,Z)$,
where $X$ is the underlying Gaussian process, and $Z=(Z_1,\ldots,Z_N)$ is the vector of privatized observations. 
Write $P_{f,K_{1:N}}^Z$ for the marginal law of $Z$.

Theorem~\ref{thm:KL-bound-gaussian} bounds the KL divergence between the privatized
laws $P_{f_+,K_{1:N}}^Z$ and $P_{f_-,K_{1:N}}^Z$ of two Gaussian
processes whose spectral densities $f_+$ and $f_-$ differ only in their lag-$h$ Fourier component.
The bound holds uniformly over all sequentially interactive
$\alpha$-LDP mechanisms $K_{1:N}\in\mathcal M_{\alpha,\mathrm{int}}^N$.

\begin{theorem} 
\label{thm:KL-bound-gaussian} 
There exists a universal constant $C$ such that the following holds
for all integers $h,N\geq1$, all $\alpha,a>0$, and all $\delta\in[-1,1]$.
If two spectral densities $f_+$ and $f_-$  satisfy
\begin{equation}
\label{eq:min-f_pm}
f_\pm(\lambda)\geq\frac{3a}{4\pi}, \, \quad \,
f_+(\lambda)-f_-(\lambda)=\frac{a\delta}{2\pi}\cos(h\lambda),
\end{equation} 
for all $\lambda\in[-\pi,\pi]$,
then, for any $K_{1:N}\in\mathcal M_{\alpha,\mathrm{int}}^N$,
\[
\D\!\left(P_{f_+,K_{1:N}}^Z\,\middle\|\,P_{f_-,K_{1:N}}^Z\right)
\leq C(\alpha^4\wedge1)(N-h)_+\delta^2,
\] 
where $x_+:=\max\{x,0\}$.
\end{theorem} 

The two conditions in~\eqref{eq:min-f_pm} have simple roles:
the spectral densities are bounded away from zero, and the corresponding
autocovariance functions agree at every lag except $\pm h$.
Then, for fixed $a$, their squared $L^2$-distance is of order $\delta^2$.
To understand how much of this separation remains visible after
privatization, we look at the KL divergence between the privatized laws $P_{f_\pm,K_{1:N}}^Z$.
When $\alpha\leq1$, the theorem shows that this divergence is at most
of order $N\alpha^4\delta^2$.
Compared with the usual $N\delta^2$ without privacy, this introduces
an extra factor $\alpha^4$: the effective sample size thus drops from $N$
to $N\alpha^4$. 
The privacy cost is therefore greater than the familiar reduction
to $N\alpha^2$ in many i.i.d. estimation problems.
This additional loss was established for non-interactive mechanisms
in~\cite{issartel2026privacy}; Theorem~\ref{thm:KL-bound-gaussian}
shows that it persists under sequential interaction.

Theorem~\ref{thm:KL-bound-gaussian} is the key to extending
the minimax lower-bound arguments to sequentially interactive
mechanisms, thereby proving Theorem~\ref{thm:interactive-rates}.
Proof sketches for these lower bounds are given in
Appendix~\ref{sec:proof-lb}.

%%%%%%%%%%%%

The proof of Theorem~\ref{thm:KL-bound-gaussian} has three steps.
\begin{enumerate}[label=\textit{Step \arabic*:}, leftmargin=*, topsep=2pt, partopsep=0pt, itemsep=2pt, parsep=0pt]
    \item We reduce the privatized KL divergence for the two Gaussian
    processes in Theorem~\ref{thm:KL-bound-gaussian} to that of two
    Gaussian \textit{lag-$h$-only processes}, meaning that their
    autocovariances vanish outside lags $0$ and $\pm h$.

        \item To control the privatized KL divergence of these
    lag-$h$-only processes, we develop a new technical tool,
    Proposition~\ref{prop:abstract-kl-iteration} below, which can be understood schematically as follows.
    By repeatedly applying conditional KL contraction along the process,
    with a contraction factor of order $\alpha^2$, it bounds the privatized divergence by a sum of the form
    $\alpha^2\sum_{\ell\geq0}\alpha^{2\ell}\D_\ell$,
    where $\D_\ell$ are conditional KL divergences involving
    only the original process $X$.

    \item We bound the remaining conditional divergences
    $\D_\ell$ uniformly in $\ell$ using the stationary Gaussian structure
    of $X$, and sum the geometric weights.
\end{enumerate}

The initial reduction in Step~1 and the Gaussian bound in Step~3
follow the non-interactive argument~\cite{issartel2026privacy}.
The main new ingredient lies in the contraction argument for
sequentially interactive mechanisms, whose difficulty
is explained next.

\paragraph{Why sequential interaction requires a new argument.}
In the non-interactive case, the proof simplifies further, by reducing the privatized KL divergence for a lag-$h$-only
process to those of $1$-dependent processes
\cite[proof of Theorem~2]{issartel2026privacy}.
This reduction relies on an independence property that
sequential interaction no longer guarantees.

To see this, let $X$ be a lag-$h$-only Gaussian process and
assume $N\geq h$.
Set \(I_r=r+h\mathbb Z\), for \(r=1,\ldots,h\).
Observe that the sets $I_r\cap[N]$, $r=1,\ldots,h$, partition $[N]$, and the corresponding
blocks $X_{I_r\cap[N]}$ are mutually independent.
Within each block, only consecutive observations can have
nonzero covariance, so each block is a segment of a
$1$-dependent Gaussian process.
For simplicity, write $P_\pm:=P_{f_\pm,K_{1:N}}$ for the joint laws of $(X,Z)$
under the two spectral densities $f_\pm$ of the reduced
lag-$h$-only model.
Under a non-interactive mechanism $K_{1:N}$, each privatized block $Z_{I_r\cap[N]}$ is generated only from $X_{I_r\cap[N]}$.
The blocks $Z_{I_r\cap[N]}$ therefore remain independent under both
$P_+$ and $P_-$, and KL-tensorization gives
\begin{equation}
\label{eq:noninteractive-kl-tensorization}
\D\!\left(P_+^{Z_{1:N}}\middle\|P_-^{Z_{1:N}}\right)
=\sum_{r=1}^h
\D\!\left(P_+^{Z_{I_r\cap[N]}}\middle\|P_-^{Z_{I_r\cap[N]}}\right).
\end{equation}
Each term on the right is the privatized KL divergence for a $1$-dependent process.

This $1$-dependence makes it possible to control each term by directly iterating conditional KL contractions along the process, one observation $Z_i$ at a time, as shown in~\cite{issartel2026privacy}.
By contrast, under sequential interaction, this reduction to $1$-dependent processes is no longer available.
Instead, we must work with lag-$h$-only processes.
For these processes, directly iterating KL contractions one observation at a time no longer suffices.

The obstacle under sequential interaction is that a release $Z_i$ with $i\in I_r$ may depend on earlier releases $Z_{j}$, $j<i$, from other blocks $I_{r'}$, $r'\neq r$.
The privatized blocks $Z_{I_r\cap[N]}$, $r\in[h]$, may therefore become dependent,
preventing the KL decomposition~\eqref{eq:noninteractive-kl-tensorization}.
The next proposition provides a new contraction bound that accounts
for this dependence and appears to be novel. It will allow us to prove
Theorem~\ref{thm:KL-bound-gaussian}.

%%%%%%%%%%%%%%%%%

\subsection{A general KL bound for lag-$h$-only processes through contracting kernels}
\label{sec:prop-general-KL-lag-h-only}

The next proposition applies in a more general setting:
it requires neither Gaussianity nor $\alpha$-LDP.
Instead, it relies on the following assumptions.
\begin{itemize}[topsep=0pt, partopsep=0pt, itemsep=2pt, parsep=0pt]
    \item[--] A stationary process $X$ with
    \textit{lag-$h$-only dependence}.
    This means that the $h$ sub-processes
    $(X_{r+kh})_{k\in\mathbb Z}$, $r=1,\ldots,h$, are mutually
    independent, and each is $1$-dependent.

    \item[--] Observations $Z_{1:N}$ generated by a sequentially
    interactive mechanism as in~\eqref{eq:sequential-generation},
    now allowing $X_i$ to lie in any standard Borel space $\mathcal X$.

    \item[--]  Contraction property.
    For $\beta\in(0,1]$, a sequentially interactive mechanism
    $K_{1:N}$ is called \textit{$\beta$-contracting} if,
    for all $i\in[N]$, fixed histories $z_{<i}:=(z_1,\ldots,z_{i-1})$, and
    probability measures $P$ and $Q$ on $\mathcal X$,
    the kernel $K_i^{z_{<i}}:=K_i(\cdot\mid\cdot,z_{<i})$ satisfies
    \[
    \D\!\left(K_i^{z_{<i}}\circ P\,\middle\|\,K_i^{z_{<i}}\circ Q\right)
    \ \leq \ \beta\,\D(P\|Q).
    \]
\end{itemize}
\textit{Notation.} 
For concision, we introduce shorthand notation for KL divergence
and conditional KL divergence.
 For any two probability measures $P_+$ and $P_-$ and any random variables
$U$ and $V$, let $P_\pm^U$ denote the law of $U$ under $P_\pm$,
and $P_\pm^{U\mid V=v}$ its conditional law given $V=v$.
We write $\D(U):=\D(P_+^U\|P_-^U)$ for the KL divergence, and
$\D(U\mid V):=\int\D(P_+^{U\mid V=v}\|P_-^{U\mid V=v})\,P_+^V(dv)$
for the conditional KL divergence, defined when $P_+^V\ll P_-^V$.
We also write $\langle m\rangle_h:=[m]\cap\{h,2h,\ldots\}$
for the set of positive multiples of $h$ not exceeding
an integer $m$.

\begin{proposition}
\label{prop:abstract-kl-iteration}
Let $h,N\geq1$ and $\beta\in(0,1]$.
Let $X=(X_t)_{t\in\mathbb Z}$ take values in a standard Borel
space $\mathcal X$, and let $P_+$ and $P_-$ be probability
measures under which $X$ is stationary and lag-$h$-only dependent.
Suppose that $Z_{1:N}$ is generated from $X$ by a sequentially interactive mechanism $K_{1:N}$, common to both $P_+$ and $P_-$.
If $K_{1:N}$ is $\beta$-contracting, then $\D(Z_{1:N})$ is bounded by
\begin{equation}
\label{eq:abstract-kl-iteration}
\beta\sum_{\substack{m,\ell\geq0\\m+\ell h<N}}
\beta^{m+\ell}(N-m-\ell h)
\D\!\left(X_0\!\mid\!X_{\langle m+\ell h\rangle_h}\right),
\end{equation}
provided that all conditional KL divergences on the right-hand
side are well defined.
\end{proposition}

Conditioning on an empty $X_{\langle m+\ell h\rangle_h}$ is understood as no conditioning.
Thus, when $\langle m+\ell h\rangle_h$ is empty, the corresponding conditional KL term
is simply $\D(X_0)=\D(P_+^{X_0}\|P_-^{X_0})$.

Proposition~\ref{prop:abstract-kl-iteration} bounds the KL divergence
between the laws of the released data $Z_{1:N}$ by a weighted sum
of conditional KL divergences involving only the original process $X$.
The effect of the $\beta$-contracting mechanism $K_{1:N}$ is captured by the powers of $\beta$,
while the remaining divergences depend only on the two laws of $X$.
We explain the proof of this proposition in Section~\ref{sec:proof-kl-iteration}.

%%%%%%%%%%%%

\subsection{From the general KL bound for lag-$h$-only processes to Theorem~\ref{thm:KL-bound-gaussian}}

We now explain how to prove Theorem~\ref{thm:KL-bound-gaussian}
using Proposition~\ref{prop:abstract-kl-iteration}, following
the three steps outlined in
Section~\ref{section:2.1.main-result}.
This is an informal account; the rigorous proof is deferred to
Appendix~\ref{subsection:proof-lower-bound-thm}.

\smallskip

\textit{Step 1: Reduction to lag-$h$-only processes.}
By the assumption~\eqref{eq:min-f_pm} of Theorem~\ref{thm:KL-bound-gaussian}, the two spectral densities $f_+$ and $f_-$ differ only in their
lag-$h$ Fourier component, but their common part may contain
many other nonzero coefficients.
The first step removes this common dependence.

Writing $f=(f_++f_-)/2$, we decompose the two densities as
\begin{flalign}
\label{eq:spectral-decomposition-lagh}
&f_\pm(\lambda)=
\left(f(\lambda)-\frac{a}{2\pi}\right)
+a\,\underbrace{\left(\frac{2\pm\delta\cos(h\lambda)}{4\pi}\right)}_{=:\,g_{\pm,h}(\lambda)}.&&
\end{flalign}
The assumption~\eqref{eq:min-f_pm} ensures that the common
component $f-a/(2\pi)$ is nonnegative, and hence is a spectral
density.
We can therefore obtain a Gaussian process with spectral
density $f_\pm$ by adding two independent Gaussian processes:
one with spectral density $f-a/(2\pi)$, common to both alternatives,
and the other with spectral density $a g_{\pm,h}$.

The common process can be seen as independent noise with the same law
under both alternatives.
Intuitively, removing this noise can only make the two alternatives
easier to distinguish, even after privatization.
In other words, removing the common noise can only increase
the privatized KL divergence.
This is precisely what the following inequality states:
\begin{equation}
\label{eq:kl-reduction-to-lagh-processes}
\begin{gathered}
\sup_{K_{1:N}\in\mathcal M_{\alpha,\mathrm{int}}^N}
\D\!\left(P_{f_+,K_{1:N}}^Z\,\middle\|\,P_{f_-,K_{1:N}}^Z\right)\\
\leq\sup_{K_{1:N}\in\mathcal M_{\alpha,\mathrm{int}}^N}
\D\!\left(P_{g_{+,h},K_{1:N}}^Z\,\middle\|\,P_{g_{-,h},K_{1:N}}^Z\right).
\end{gathered}
\end{equation}
Here, the factor $a$ in~\eqref{eq:spectral-decomposition-lagh} is absorbed into the privacy mechanisms.
This reduction adapts the non-interactive argument
of~\cite[proof of Theorem~2]{issartel2026privacy} to sequential interaction.
This reduction follows from Proposition~\ref{prop:shared-latent-reduction}, as explained in the detailed proof of Theorem~\ref{thm:KL-bound-gaussian} in Appendix~\ref{subsection:proof-lower-bound-thm}.

It remains to control the divergence for the two processes
with spectral densities $g_{+,h}$ and $g_{-,h}$.
Both have unit variance, and their autocovariances vanish
outside lags $0$ and $\pm h$.
They are therefore precisely the lag-$h$-only processes
to which Proposition~\ref{prop:abstract-kl-iteration} applies.

\smallskip

\textit{Step 2: Applying the KL bound for lag-$h$-only processes.}
Fix a sequentially interactive $\alpha$-LDP mechanism $K_{1:N}$,
and write $P_\pm:=P_{g_{\pm,h},K_{1:N}}$.
Such a mechanism is $\beta_\alpha$-contracting with
$\beta_\alpha:=\frac12(e^\alpha-e^{-\alpha})^2\wedge1$,
which is of order $\alpha^2$ for small $\alpha$
\cite[Lemma~3]{issartel2026privacy}.
Proposition~\ref{prop:abstract-kl-iteration} therefore applies and bounds
$\D(Z_{1:N})$ by
\[
\sum_{\substack{m,\ell\geq0\\m+\ell h<N}}
\beta_\alpha^{1+m+\ell}(N-m-\ell h)
\D\!\left(X_0\mid X_{\langle m+\ell h\rangle_h}\right),
\]
using the notation $\langle m\rangle_h:=[m]\cap\{h,2h,\ldots\}$.
Observing that $X_0$ has the same standard Gaussian
law under both alternatives, we have $\D(X_0)=0$.
All terms with no conditioning therefore vanish.
The remaining terms have $m+\ell h\geq h$, hence $m+\ell\geq1$, so that
their weights $\beta_\alpha^{1+m+\ell}$ contain the factor
$\beta_\alpha^2$.
Since $\beta_\alpha$ is of order $\alpha^2$, this is where
the factor $\alpha^4$ appears.
For $\alpha\leq1/2$, summing the geometric weights bounds
$\D(Z_{1:N})$ by a universal constant times
\begin{equation}
\label{eq:privatized-kl-conditional-bound}
\alpha^4(N-h)_+ \, \sup_{q\geq1}\D(X_0\mid X_{\langle qh\rangle_h}),
\end{equation}
where $q$ denotes the number of conditioning variables in
$X_{\langle m+\ell h\rangle_h}$ in the previous inequality.

\smallskip

\textit{Step 3: Controlling the conditional Gaussian KL divergences.}
We use the following bound on conditional KL divergences
between stationary Gaussian processes.
If a centered stationary Gaussian process $Y$
has unit variance and spectral densities $\varphi_+$ and
$\varphi_-$ under the two alternative distributions $P_+$ and $P_-$, with densities bounded from above and away from zero, that is $0<a\leq\varphi_\pm\leq b$, then, for all $q\geq1$,
\begin{flalign}
\label{eq:conditional-gaussian-kl-bound}
&\D(Y_0\mid Y_{1:q})
\underset{a,b}{\lesssim}\max_{\pm}\left\|\varphi_\pm-\frac1{2\pi}\right\|_2
\left\|\varphi_+-\varphi_-\right\|_\infty.&&
\raisetag{20.5pt}
\end{flalign}
Thus, the bound is uniform in the number $q$ of
conditioning variables.
This result was established in~\cite[Lemma~5]{issartel2026privacy}.
For completeness, we recall its detailed statement in
Lemma~\ref{lem:lemma-conditional-KL-gaussian-general-sp-densities}
in the appendix.

To apply this result, consider the subprocess $Y_k=X_{kh}$.
Its spectral densities are $g_{\pm,1}$, obtained by taking $h=1$
in the definition of $g_{\pm,h}$ in~\eqref{eq:spectral-decomposition-lagh}.
Thus, applying~\eqref{eq:conditional-gaussian-kl-bound}
to this subprocess controls the conditional divergences
in~\eqref{eq:privatized-kl-conditional-bound}: for all $q\geq1$,
$\D(X_0\mid X_h,\ldots,X_{qh})$ is bounded, up to a universal constant, by
\[
\max_\pm\left\|g_{\pm,1}-\frac1{2\pi}\right\|_2
\left\|g_{+,1}-g_{-,1}\right\|_\infty
\ \lesssim \ \delta^2,
\]
where the last inequality follows because each norm is of order $|\delta|$.
The boundedness condition required to apply~\eqref{eq:conditional-gaussian-kl-bound} holds, since $1/(4\pi)\leq g_{\pm,1}\leq3/(4\pi)$.

For $\alpha\leq1/2$, combining the last display with~\eqref{eq:privatized-kl-conditional-bound} gives
$\D(Z_{1:N}) \lesssim \alpha^4(N-h)_+\delta^2$.
For $\alpha>1/2$, the data-processing inequality
(Lemma~\ref{lem:contraction-key}~\ref{item:lem:contraction-key3})
gives $\D(Z_{1:N})\leq\D(X_{1:N})\lesssim(N-h)_+\delta^2$.
The last inequality is a straightforward Gaussian calculation,
since neither privacy nor interaction is involved.
Together, these bounds give
\[
\D(Z_{1:N})\ \lesssim\ (\alpha^4\wedge1)(N-h)_+\delta^2.
\]
Taking the supremum over sequentially interactive $\alpha$-LDP
mechanisms, and using the reduction~\eqref{eq:kl-reduction-to-lagh-processes}
in Step~1, proves Theorem~\ref{thm:KL-bound-gaussian}.
For its rigorous proof, see Appendix~\ref{subsection:proof-lower-bound-thm}.

%%%%%%%%%%

%%%%%%%

\section{Sketch of Proposition~\ref{prop:abstract-kl-iteration}}
\label{sec:proof-kl-iteration}

Here, we give an informal proof of Proposition~\ref{prop:abstract-kl-iteration};
its detailed proof is deferred to Appendix~\ref{appendix:proof-kl-iteration-1-dependent-process}.
Recall the general setting of the proposition.
Under the two probability measures $P_+$ and $P_-$,
the process $X$ is stationary and lag-$h$-only, and
 $Z_{1:N}$ is generated from $X$ by a sequentially interactive, $\beta$-contracting mechanism $K_{1:N}$.
We use the notation $\D(U)$ and $\D(U\mid V)$ introduced in Section~\ref{sec:prop-general-KL-lag-h-only}.
Any vector $Z_{1:t}$ with $t<1$ is understood to be empty.

%%%%%

\subsection{A first backward iteration and the remaining difficulty}
\label{main:subsec:1st-backward_iteration}

The next lemma contracts a conditional KL divergence by
a factor $\beta$, replacing $Z_n$ by its underlying
observation $X_n$.
The key point is that this contraction remains valid when
conditioning on both the previous releases $Z_{<n}$ and
any finite collection $X_I$ of future observations.

\begin{lemma}
\label{lem:conditional-contraction}
Let $n\in[N]$. For any finite set 
\(I\subseteq\{n+1,n+2,\ldots\}\), if  $P_+^{Z_{<n},X_I}\ll
P_-^{Z_{<n},X_I}$, we have
\[
 \D\!\pa{Z_n\mid Z_{<n},X_I}
\ \leq\
\beta\,
\D\!\pa{X_n\mid Z_{<n},X_I}. 
\]
\end{lemma}

Applying Lemma~\ref{lem:conditional-contraction} with
$n=k$ and $I=\varnothing$, together with the chain rule
(Lemma~\ref{lem:standard-properties-kl}),
gives $\D(Z_{1:N})=\sum_{k\in[N]}\D(Z_k\mid Z_{<k})$,
which is bounded by
\begin{equation}
\label{eq:initial-conditional-kl-contraction}
\beta\sum\nolimits_{k\in[N]}\D(X_k\mid Z_{<k}).
\end{equation}
The divergences on the right involve the original observations
$X_k$, but the previous releases $Z_{<k}$ remain in the
conditioning.
To remove them, we use the following one-step backward
inequality.

\begin{lemma}
\label{lem:one-step-iteration}
Let $1\le i<j \le N$, and
$I\subseteq\{j+1,j+2,\ldots\}$ be finite.
If $P_+^{Z_{1:i},X_j,X_I}\ll P_-^{Z_{1:i},X_j,X_I}$, then
$\D(X_j\mid Z_{1:i},X_I)$ is bounded by
\[
\D(X_j\mid Z_{<i},X_I)
\,+\, \beta\,\D(X_i\mid Z_{<i},X_j,X_I).
\]
\end{lemma}
This inequality removes $Z_i$ from the conditioning.
The price is an additional divergence term multiplied by $\beta$,
in which $X_i$ replaces $X_j$ as the variable being compared,
while $X_j$ moves into the conditioning.
Lemmas~\ref{lem:conditional-contraction} and~\ref{lem:one-step-iteration} are proved in Appendix~\ref{appendix:KL-lemmas-proof}.

We now bound each term $\D(X_k\mid Z_{<k})$ on the right-hand
side of~\eqref{eq:initial-conditional-kl-contraction}.
For $k=1$, there is nothing to do.
For $k\geq2$, we first apply
Lemma~\ref{lem:one-step-iteration} with
$i=k-1$, $j=k$, and $I=\varnothing$.
We then apply the same lemma to the term
$\beta\,\D(X_{k-1}\mid Z_{<k-1},X_k)$
in the resulting bound, and repeat this operation on the
term carrying the new factor $\beta$ at each step.
This bounds $\D(X_k\mid Z_{<k})$ by
\begin{equation}
\label{eq:first-backward-iteration}
\sum\nolimits_{j\in[k]}
\beta^{k-j}
\D(X_j\mid Z_{1:j-2},X_{j+1:k}),
\end{equation}
where $Z_{1:j-2}$ is empty for $j\leq2$, and $X_{j+1:k}$
is empty for $j=k$.

Recall that $X$ is a lag-$h$-only process.
If $h=1$, this means that $X$ is $1$-dependent.
Thus, $X_{1:j-2}$ is independent of the whole block
$(X_j,\ldots,X_k)$ under both $P_+$ and $P_-$.
Since the releases $Z_{1:j-2}$ are generated only from
$X_{1:j-2}$, they are also independent of this block.
Consequently, $\D(X_j\mid Z_{1:j-2},X_{j+1:k})$ equals
\[
\D(X_j\mid X_{j+1:k})=\D(X_0\mid X_{1:k-j}),
\]
where the last equality follows from stationarity of the process $X$.
Substituting this identity into~\eqref{eq:first-backward-iteration}
removes all privatized observations $Z$ from the conditioning.
For $h=1$, the resulting bound thus involves only terms
$\D(X_0\mid X_{1:k-j})$, which depend solely on the original
process $X$.

For $h>1$, this argument no longer suffices.
The past $Z_{1:j-2}$ may contain $Z_{j-h}$, whose underlying
observation $X_{j-h}$ can depend on $X_j$.
We must therefore use the lag-$h$ structure more carefully.
The conditional independence properties presented next
will allow us to do so.

%%%%%%%%%%%%

\subsection{General independence properties under sequential interaction}
\label{subsec:independence-conditional}

We establish two conditional independence properties
for sequentially interactive mechanisms.
These properties will be key to handling lag-$h$-only dependence
and ultimately simplifying the conditioning
in~\eqref{eq:first-backward-iteration}.
We emphasize that the following lemmas are general:
they do not require Gaussianity, stationarity,
lag-$h$-only dependence, or a $\beta$-contraction assumption.

The first lemma concerns independent blocks $X_{I_1},\ldots,X_{I_\ell}$
of the process $X$.
Although their releases $Z_{I_1\cap[N]},\ldots,Z_{I_\ell\cap[N]}$
may become dependent through interaction,
the original blocks remain independent \textit{conditionally}
on the first $n$ releases $Z_{1:n}$.

\begin{lemma}
\label{lem:independent-oartition-private-condtioning}
Let $P$ be a probability measure under which $Z_{1:n}$
is generated from $X$ by a sequentially interactive mechanism as in~\eqref{eq:sequential-generation}.
Let $I_1,\ldots,I_\ell$ be pairwise disjoint subsets of
$\mathbb Z$, with $\ell\geq2$ and
$[n]\subseteq\bigcup_{r=1}^{\ell}I_r$.
If $X_{I_1},\ldots,X_{I_\ell}$ are independent under $P$, then
\[
P^{(X_{I_1},\ldots,X_{I_\ell})\mid Z_{1:n}=z}
=\bigotimes\nolimits_{r\in[\ell]}P^{X_{I_r}\mid Z_{1:n}=z},
\]
for \(P^{Z_{1:n}}\)-almost every \(z\).
\end{lemma}

The idea of the proof of Lemma~\ref{lem:independent-oartition-private-condtioning} is to condition on the releases successively.
Indeed, suppose that the blocks are independent conditionally on the previous releases
$Z_{<n}$.
Once $Z_{<n}$ are fixed, $Z_n$ depends on
the data only through $X_n$, which belongs to a single block.
Conditioning further on $Z_n$ updates the law of that block,
while leaving the other blocks unchanged.
Their conditional independence is therefore preserved.

The second lemma concerns a block $X_I$ that is independent
of a sequence $X_{m:n}$ conditionally on the previous releases $Z_{<m}$.
It shows that replacing $X_{m:n}$ by its releases $Z_{m:n}$
preserves this conditional independence.

\begin{lemma}
\label{lem:independent-oartition-private-condtioning-Z}
Let $P$ be a probability measure under which $Z_{1:n}$
is generated from $X$ by a sequentially interactive mechanism as in~\eqref{eq:sequential-generation}.
Let $m\in[n]$ and $I\subseteq\mathbb Z$ satisfy
$I\cap\{m,\ldots,n\}=\varnothing$.
If $X_I$ and $X_{m:n}$ are conditionally independent given
$Z_{<m}$ under $P$, then
\[
P^{(X_I,Z_{m:n})\mid Z_{<m}=z}
=P^{X_I\mid Z_{<m}=z}\otimes P^{Z_{m:n}\mid Z_{<m}=z},
\]
for \(P^{Z_{<m}}\)-almost every \(z\).
\end{lemma}

The intuition behind Lemma~\ref{lem:independent-oartition-private-condtioning-Z} is the following. Once $Z_{<m}$ is fixed, the subsequent releases
$Z_{m:n}$ are generated only from $X_{m:n}$.
They are therefore conditionally independent of $X_I$.
Lemmas~\ref{lem:independent-oartition-private-condtioning} and~\ref{lem:independent-oartition-private-condtioning-Z} are proved in Appendix~\ref{appendix:independence-lemmas-proof}

%%%%

\subsection{Application to lag-$h$-only processes}

We now apply Lemmas~\ref{lem:independent-oartition-private-condtioning} and ~\ref{lem:independent-oartition-private-condtioning-Z}
to simplify the conditional KL terms $\D(X_j\mid Z_{1:j-2},X_{j+1:k})$
in~\eqref{eq:first-backward-iteration}.
Since the case $h=1$ was handled in Section~\ref{main:subsec:1st-backward_iteration}, we assume $h>1$.
For $r\in[h]$, set $I_r=r+h\mathbb Z$.
By the lag-$h$-only dependence of $X$, the subprocesses
$X_{I_1},\ldots,X_{I_h}$ are independent.
Let $j^*\in[h]$ be the unique index such that $j\in I_{j^*}$.

First, we apply
Lemma~\ref{lem:independent-oartition-private-condtioning}
with $n=j-2$.
It shows that the subprocesses $X_{I_r}$, $r=1,\ldots,h$, remain
independent conditionally on $Z_{1:j-2}$.
We can therefore remove from $X_{j+1:k}$ all observations
outside the subprocess $X_{I_{j^*}}$ containing $X_j$.
Writing 
\[
\langle j+1:k\rangle_{j^*}
:=[j+1:k]\cap I_{j^*}
\]
for the indices of the remaining future observations, we obtain
\begin{equation*}
\D(X_j\mid Z_{1:j-2},X_{j+1:k})
 =
\D(X_j\mid Z_{1:j-2},X_{\langle j+1:k\rangle_{j^*}}).
\end{equation*}
Second, for $j\leq h$, all earlier releases $Z_{1:j-2}$
concern subprocesses other than the one containing $X_j$,
so $Z_{1:j-2}$ can be removed from the conditioning.
For $j>h$, all indices between $j-h+1$ and $j-2$
belong to other subprocesses (i.e. outside $I_{j^*}$).
By Lemma~\ref{lem:independent-oartition-private-condtioning},
the data at these indices, $X_{j-h+1:j-2}$, are therefore independent of
$(X_j,X_{\langle j+1:k\rangle_{j^*}})$ conditionally on $Z_{1:j-h}$.
Lemma~\ref{lem:independent-oartition-private-condtioning-Z}
transfers this independence to their releases $Z_{j-h+1:j-2}$.
We can then remove these releases as well:
\[
\D(X_j\!\mid\! Z_{1:j-2},X_{\langle j+1:k\rangle_{j^*}})
=\D(X_j\!\mid\! Z_{1:j-h},X_{\langle j+1:k\rangle_{j^*}}).
\]
After these simplifications, the conditioning contains two blocks:
the future observations $X_{\langle j+1:k\rangle_{j^*}}$,
which all belong to the same subprocess as $X_j$;
and the past releases $Z_{1:j-h}$, whose last term $Z_{j-h}$
is generated from $X_{j-h}$ in that same subprocess.

The following lemma states both simplifications for a general conditioning on $Z_{<i}$, for $i\le j$.

\begin{lemma}
\label{lem:conditioning-reduced-to-subprocess}
Under the assumptions of
Proposition~\ref{prop:abstract-kl-iteration},
suppose that
$P_+^{(Z_{<a},X_{a+1:t})}\ll P_-^{(Z_{<a},X_{a+1:t})}$
for all $1\leq a\leq t\leq N$.
Let $h>1$, $1\leq j\leq k\leq N$, and $i\in[j]$.
Then $\D(X_j\mid Z_{<i},X_{j+1:k})
=\D(X_j\mid Z_{<i},X_{\langle j+1:k\rangle_{j^*}})$
\[=
\begin{cases}
\D(X_j\mid X_{\langle j+1:k\rangle_{j^*}}), &  \, \ i\leq j-h,\\[2pt]
\D(X_j\mid Z_{1:j-h},X_{\langle j+1:k\rangle_{j^*}}), &  \, \ i>j-h.
\end{cases}
\]
\end{lemma}
Lemma~\ref{lem:conditioning-reduced-to-subprocess} thus removes from the conditioning, the future observations $X$ from other subprocesses, as well as
recent releases $Z$.
We now combine Lemma~\ref{lem:conditioning-reduced-to-subprocess}
with the one-step backward inequality (Lemma~\ref{lem:one-step-iteration})
to bound the terms $\D(X_j\mid Z_{1:j-2},X_{j+1:k})$
in~\eqref{eq:first-backward-iteration}
by conditional KL divergences involving only $X$.
The resulting bound is given in the following lemma.

\begin{lemma}
\label{lem:remove-transcript-interactive-main}
Under the assumptions of
Proposition~\ref{prop:abstract-kl-iteration},
suppose that
$P_+^{(Z_{<a},X_{a+1:t})}\ll P_-^{(Z_{<a},X_{a+1:t})}$
for all $1\leq a\leq t\leq N$.
Then, for $1\leq j\leq k\leq N$, we have
\[
\D(X_j\mid Z_{1:j-2},X_{j+1:k})
\leq\sum_{\substack{\ell\geq0\\\ell h<j}}\beta^\ell
\D\!\left(X_0\mid X_{\langle k-j+\ell h\rangle_h}\right).
\]
\end{lemma}
Finally, combining Lemma~\ref{lem:remove-transcript-interactive-main}
with~\eqref{eq:initial-conditional-kl-contraction}
and~\eqref{eq:first-backward-iteration}
bounds the privatized divergence $\D(Z_{1:N})$ by conditional KL divergences involving
only $X$.
Rearranging the resulting sums gives the inequality in
Proposition~\ref{prop:abstract-kl-iteration}.
Its detailed proof is given in
Appendix~\ref{appendix:proof-kl-iteration-1-dependent-process},
and those of Lemmas~\ref{lem:conditioning-reduced-to-subprocess}
and~\ref{lem:remove-transcript-interactive-main}
in Appendix~\ref{appendix:KL-lemmas-proof}.

%%%%%%%%%%%%%%

%%%%%%%%%%%

\section{Numerical experiments}
\label{sec-numerics}

We compare the autocovariance estimators proposed
in~\cite{issartel2026privacy} and~\cite{butucea2025nonparametric}
through their squared estimation error (SEE) as the privacy parameter $\alpha$ varies.
In particular, we investigate how the clipping threshold
in the sequentially interactive estimator of~\cite{butucea2025nonparametric} affects its performance, and compare it with the corrected version
discussed in the introduction.

%%%%%%%%%%
%\tim{J'ai déplacé une partie de l'annexe dans le main paper + rajouté des détails sur les estimateurs comme dans la 1ere version. Mes ajouts sont commentés.}

\paragraph{Experimental setup.}

We simulate $N=2^{30}$ observations (roughly $10^9$) from
a centered stationary Gaussian AR(1) process defined by
$X_{t+1}=\phi X_t+\varepsilon_t$,
where $\phi=0.8$ and the innovations $\varepsilon_t$ are
i.i.d. $\mathcal N(0,\sigma_\varepsilon^2)$ with
$\sigma_\varepsilon^2= 0.5184$.
Its autocovariance function is
\[\begin{cases}
\gamma(0) &=\frac{\sigma_\varepsilon^2}{1-\phi^2}= 1.44,\\ 
\gamma(h) &=\gamma(0)\phi^h= 1.44 \times 0.8^h,\quad \text{ for } h\geq1.
\end{cases}
\]
We use $N_{\mathrm{MC}}=64$ independent (Monte Carlo) replications
to construct the box plots.

We compare five estimators for the variance $\gamma(0)$ and the autocovariances $\gamma(h)$, whose constructions are recalled below.
\begin{itemize}[topsep=2pt]

    \item \textbf{IR}: We use the non-interactive estimator of~\cite{issartel2026privacy}, with one simplification: to estimate the variance, we estimate the probability $\mathbb{P}(|X_0|>1)$ instead of $\mathbb{P}(|X_0|>C_0)$, thus replacing the threshold $C_0$ by $1$. 
    
    The estimator uses the privatized observations
    $Z_i=(Z_{i,1},Z_{i,2})$, where
    $Z_{i,1}=\mathbf{1}_{\{|X_i|>1\}}+W_{i,1}$ and
    $Z_{i,2}=\operatorname{sgn}(X_i)+W_{i,2}$.
     These noises $W_{i,j}$ are i.i.d.
    $\operatorname{Lap}(3/\alpha)$ and independent of $X$.

    Using $\gamma(h) =\gamma(0)\rho(h)$, the estimator takes the form $\tilde\gamma(h)=\tilde\gamma(0)\tilde\rho(h)$. 

    Let $\Phi$ denote the standard normal distribution function
    and $\Pi_{[a,b]}(x)=(x\wedge b)\vee a$ the projection onto $[a,b]$.
    Let $p = \mathbb{P}(|X_0| >1)$. 
    Define
    \[
    I_{C_0}
    =
    \left[
    2\bigl(1-\Phi(C_0^{1/2})\bigr),
    2\bigl(1-\Phi(C_0^{-1/2})\bigr)
    \right] \]
    and 
    \[ 
    \hat{p}=\Pi_{I_{C_0}}
    \left(\frac1N\sum_{i=1}^N Z_{i,1}\right).
    \]
    Then
    \[ \tilde\gamma(0)    =
    \left(\frac{1}{\Phi^{-1}(1-\hat p/2)}\right)^2.
    \]
    For $1\leq h<N$, the Gaussian identity
    $\mathbb E[\operatorname{sgn}(X_0)\operatorname{sgn}(X_h)]
    =(2/\pi)\arcsin(\rho(h))$
    motivates the estimator
    \[
    \tilde\rho(h)
    =
    \sin\left(
    \frac{\pi}{2(N-h)}
    \sum_{i=1}^{N-h}Z_{i,2}Z_{i+h,2}
    \right).
    \]
    The resulting autocovariance estimator $\tilde\gamma(h)=\tilde\gamma(0)\tilde\rho(h)$
    achieves the non-interactive minimax rate in~\eqref{minimax-rate:lag-h-autocovariance}, up to a multiplicative constant, see \cite[Section~3.1]{issartel2026privacy}.
   
    For the IR estimator, we take $C_0 = 2.5$.
    Since the true variance is $\gamma(0)=1.44$, this provides a loose bound rather than precise prior knowledge of the variance.
    This choice will allow us to assess IR's performance when only a rough bound on the variance is available.

\item \textbf{BKK}: We implement the sequentially interactive estimator of~\cite{butucea2025nonparametric}, which we discussed at the end of Section~\ref{section-intro}.
    For some constant $\delta>0$, define $\tau_N^2 = 8 \log^{1 + \delta}(N)$ and $\tilde{\tau}_N = 16 \log^{1 + \delta}(N) \tau_N^2$. %\ya{@Tim: preciser la valeur de $\delta$ prisse dasn les simus? j'ai aussi ajouté le factor 8}
    To estimate the variance, the released private observations are 
    \[\forall i \in [N], \quad \bar{Z}_{i,0} = \Pi_{[-\tau_N, \tau_N]} (X_i^2) + \xi_i\]
    where $(\xi_j)_{j \in [N]} \overset{i.i.d.}{\sim} \operatorname{Lap}(2 \tau_N / \alpha)$.    
    For the estimation of the autocovariance at non zero lag $h$, the procedure operates in two successive privatization steps. First, the released private observations are
    \[\forall i \in [N], \quad Z_{i} = \Pi_{[-\tau_N, \tau_N]} (X_i) + \xi_i\]
    where $(\xi_i)_{i \in [N]} \overset{i.i.d.}{\sim} \operatorname{Lap}(4 \tau_N / \alpha)$.    
    Second,  the resulting privatized observations are used to construct the products 
    \[\forall i \geq h+1, \quad W_{i,h}=X_i Z_{i-h},\] which are themselves truncated at a threshold $\tilde{\tau}_N$ and perturbed with independent Laplace noise
    \[\forall i \geq h+1, \quad \bar{Z}_{i,h} = \Pi_{[-\tilde{\tau}_N, \tilde{\tau}_N]} (W_{i,h}) + \tilde{\xi}_i \]
    where $(\tilde{\xi}_i)_{i \in [N]} \overset{i.i.d.}{\sim} \operatorname{Lap}(4 \tilde{\tau}_N / \alpha)$.    
    For each fixed lag $0\leq h<N$, the estimator is
    \[\tilde{\gamma}(h) = \frac{1}{N-h} \sum_{i=h+1}^N \bar{Z}_{i,h}. \]
    In their theoretical analysis, \cite{butucea2025nonparametric}
consider lags $0\leq h\leq R$, where $R=o(N)$.

    %\tim{ \textbf{Important} Ajout de la constante R pour l'ordre du lag : Dans le papier IR, vous précisez bien un rate en (N-h), dans celui de BKK ils donnent un rate en N à condition d'avoir $0 \leq h \leq R$ avec $R = o(N)$. Je n'ai pas précisé les rates donc faudrait-il tout simplement enlever R ici aussi? } \ya{oui j'ai retiré R de la défi des estimateur (leur estimateur est bien défini pour tout $h$; c'est seulemnt ensuite que leur analyse math suppose $R=o(N)$).}
        
     \item \textbf{BKK$^\star$}: We modify BKK to account for the privacy noise in the first releases, following the correction we proposed at the end of Section~\ref{section-intro}.
    Specifically, instead of their second clipping threshold $\tilde\tau_N$, we use  $\tilde\tau_N^\star=\tilde\tau_N/\alpha$,
    and calibrate the second Laplace noise to this modified threshold.
    
    To estimate $\gamma(0)$, we replace the clipping threshold $\tau_N$ by $\tau_N^2$. Since $X_i^2\geq0$, the clipped values lie in $[0,\tau_N^2]$, so their sensitivity is $\tau_N^2$, rather than $2\tau_N^2$. We therefore add Laplace noise with scale
    $\tau_N^2/\alpha$ to ensure $\alpha$-LDP.

    \item \textbf{BKK-IR}: We propose to plug the BKK$^\star$ estimator of the variance in the IR estimator of the autocovariance at non-zero lag. 
    That way, this estimator does not rely on the knowledge of $C_0$. 

    Because the variance estimator from BKK$^\star$ consumes all the privacy budget $\alpha$, we adjust its noise scale to account for the $2\alpha/3$ already used by the IR autocorrelation estimator. The remaining budget for the variance is $\alpha/3$, so the released private observations are
    \[
    \forall i\in[N],\quad \bar{Z}_{i,0}=\Pi_{[0,\tau_N^2]}(X_i^2)+\xi_i, \]
    where $(\xi_i)_{i\in[N]}\overset{\mathrm{i.i.d.}}{\sim}
    \operatorname{Lap}(3\tau_N^2/\alpha)$.
    As in the BKK$^\star$ algorithm above, the variance estimator is obtained
    by averaging the privatized observations:
   $\tilde\gamma(0)=\frac1N\sum_{i=1}^{N}\bar Z_{i,0}$.
    For $1\leq h<N$, the BKK-IR autocovariance estimator is then
    $\tilde\gamma(h)=\tilde\gamma(0)\tilde\rho(h)$,
    where $\tilde\rho(h)$ is the IR autocorrelation estimator defined above.

    \item \textbf{No-DP}: The empirical autocovariance estimator
    based on the original observations,
    \[
    \tilde\gamma_{\mathrm{No\text{-}DP}}(h)
    =
    \frac{1}{N-h}\sum_{i=1}^{N-h}X_iX_{i+h},
    \qquad 0\leq h<N.
    \]
\end{itemize} 
Additional experiments with $N=2^{29}$ and $N_{\mathrm{MC}}=128$, and with $N=2^{28}$ and $N_{\mathrm{MC}}=256$, for lags $h=0,\ldots,4$, are reported in Appendix~\ref{appendix:additional-experiments}. All computations were performed on an NVIDIA A100-SXM4 GPU with 80 GB of memory. %\tim{The source code will be provided in a later version of the paper.}

\paragraph{Results.}
The figures below show box plots of squared estimation errors
across Monte Carlo replications, against $\alpha$ on logarithmic axes.
The dashed lines indicate reference slopes proportional to
$\alpha^{-2}$ or $\alpha^{-4}$.
The black curves connect the medians for each private estimator,
while the horizontal black line represents the non-private benchmark given by the median performance of No-DP.

We first discuss the estimation of $\gamma(2)$ in Figure~\ref{fig:sigma2_N}.

\noindent\textbf{IR(green).}
For the smallest values of $\alpha$, its error remains of constant order.
As $\alpha$ increases, the error decreases approximately as $\alpha^{-4}$, consistently with the theoretical $1/(N\alpha^4)$ rate~\eqref{minimax-rate:lag-h-autocovariance}.
For large $\alpha$, it levels off near the non-private benchmark.

\noindent\textbf{BKK(red).}
It exhibits an approximately $\alpha^{-2}$ decay, but its error remains much larger than that of IR.
This apparent scaling does not translate into a gain over the non-interactive estimator.
For small $\alpha$, these observations are consistent with the explanation given in the introduction: the estimator is dominated by privacy noise, while clipping distorts the covariance signal.

\noindent\textbf{BKK$^\star$(yellow).}
The corrected estimator exhibits an approximately $\alpha^{-4}$ decay and improves over BKK in the interesting regime between excessive privacy noise at small $\alpha$ and excessive clipping at large $\alpha$.
However, its error remains substantially larger than that of IR over a broad range of $\alpha$.
More experiments are presented in Appendix~\ref{appendix:additional-experiments}.

\begingroup
\setlength{\intextsep}{4pt}
\begin{figure}[!h]
    \centering
    \includegraphics[width=0.95\linewidth]{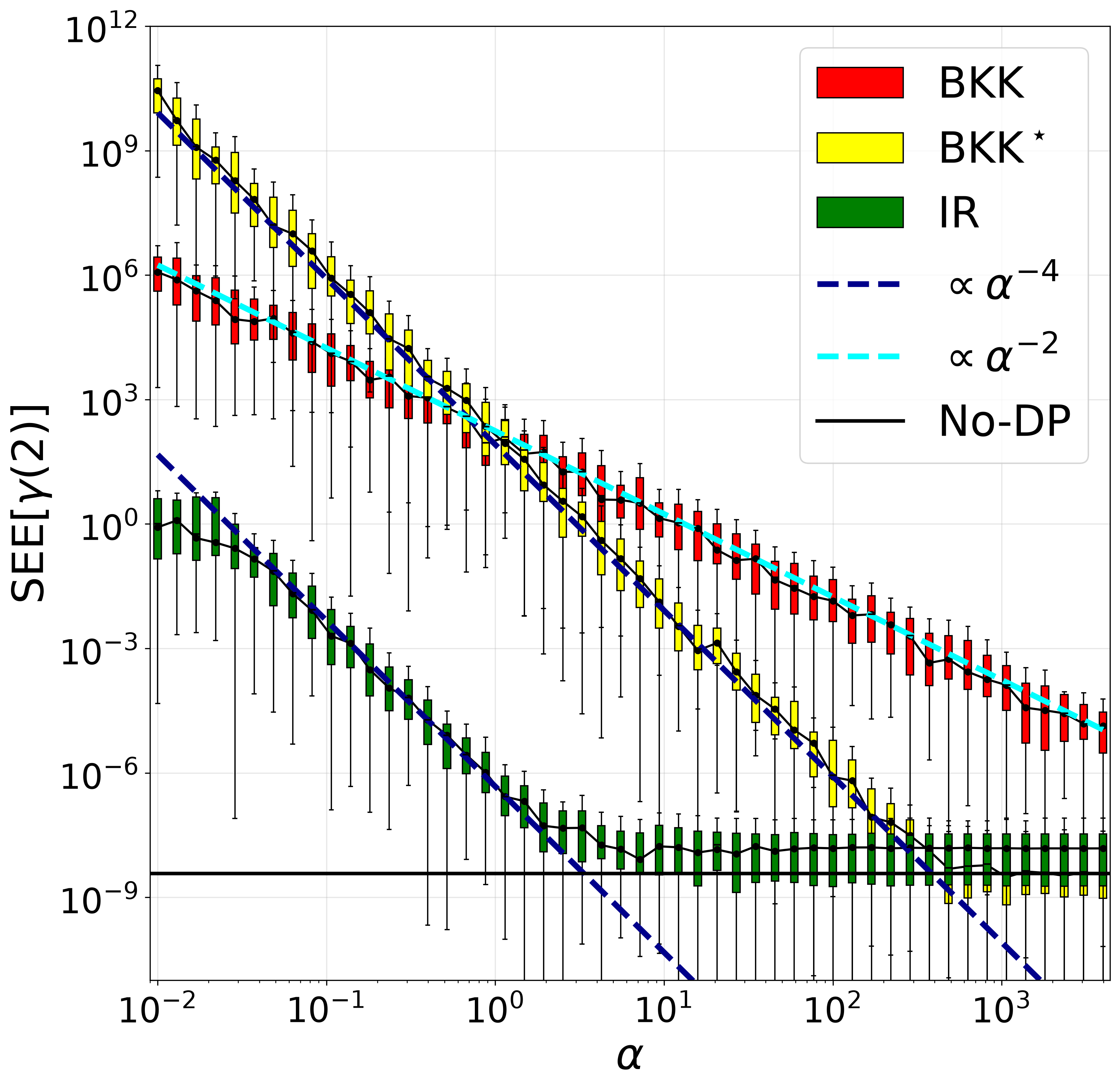}
    \caption{Estimation of $\gamma(2)= 0.9216$, with $N=2^{30}$ and 64 Monte Carlo replications.}
    \label{fig:sigma2_N}
\end{figure}
\endgroup

%The figures show box plots of the squared estimation errors (SEE) across Monte Carlo replications, against $\alpha$ on logarithmic axes.The dashed lines indicate reference slopes proportional to $\alpha^{-2}$ or $\alpha^{-4}$.The black curves connect the medians for each private estimator, while the horizontal black line represents the non-private benchmark (the median performance of No-DP).

\begin{figure}[h!]
\centering
\includegraphics[width=0.95\linewidth]{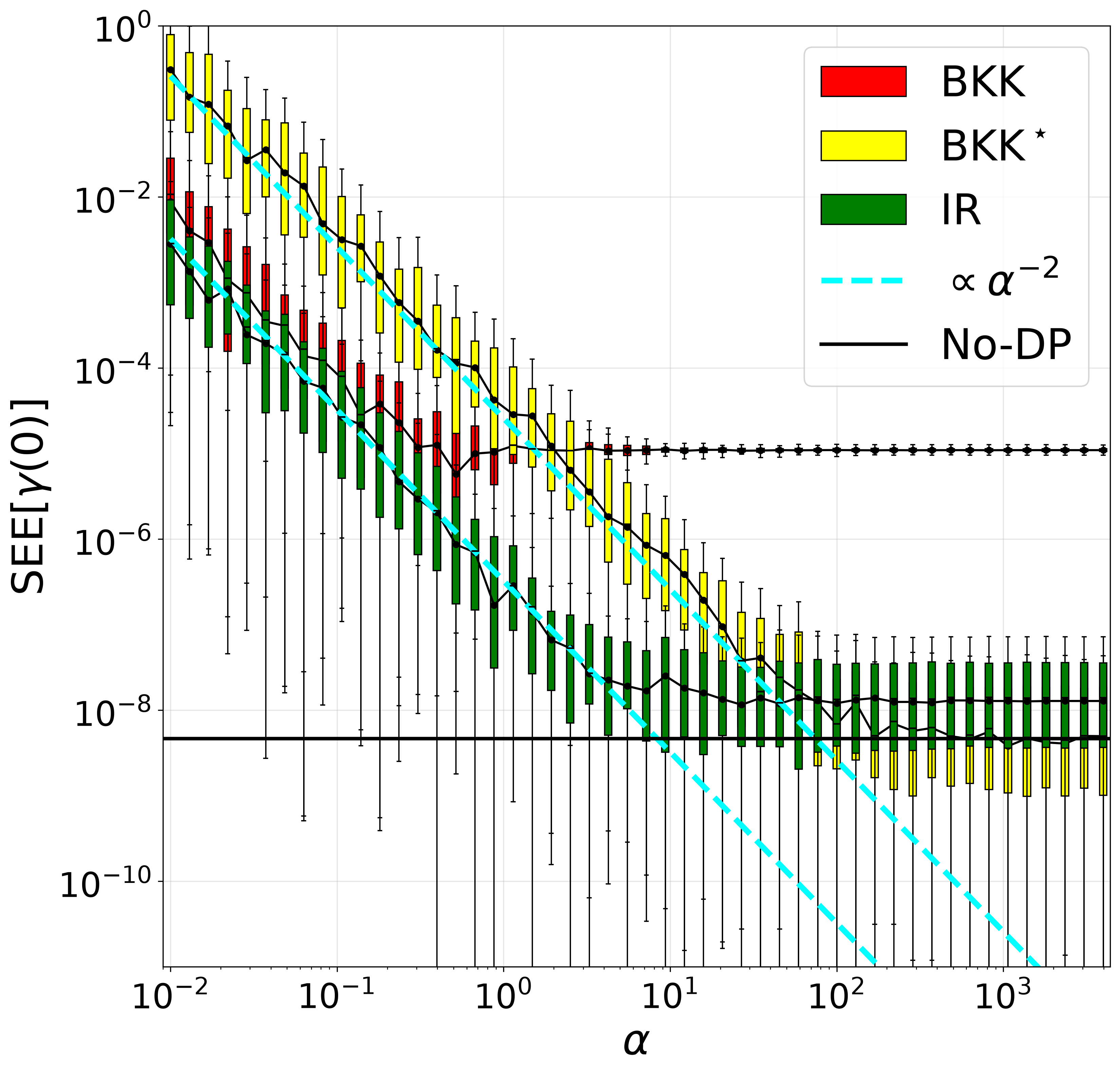}
\caption{Estimation of $\gamma(0) = 1.44$}
\label{fig:sigma0_N}
\end{figure}

Figure~\ref{fig:sigma0_N} compares BKK, BKK$^\star$ and IR for estimating the variance $\gamma(0)=1.44$.
All three estimators exhibit an approximately $\alpha^{-2}$ decrease for small $\alpha$.
For large $\alpha$, IR approaches the non-private benchmark, whereas BKK levels off at a higher error.
 A possible explanation is the bias introduced by clipping the squared observations at a threshold calibrated to $X$ rather than $X^2$. This bias can persist even when the privacy noise becomes negligible. We investigate it by correcting the clipping for the estimator of $\gamma(0)$ in BKK$^\star$, and it indeed approaches the non-private benchmark, with performance comparable to that of IR for large $\alpha$.

\begin{figure}[!htb]
    \centering
    \includegraphics[width=0.9\linewidth]{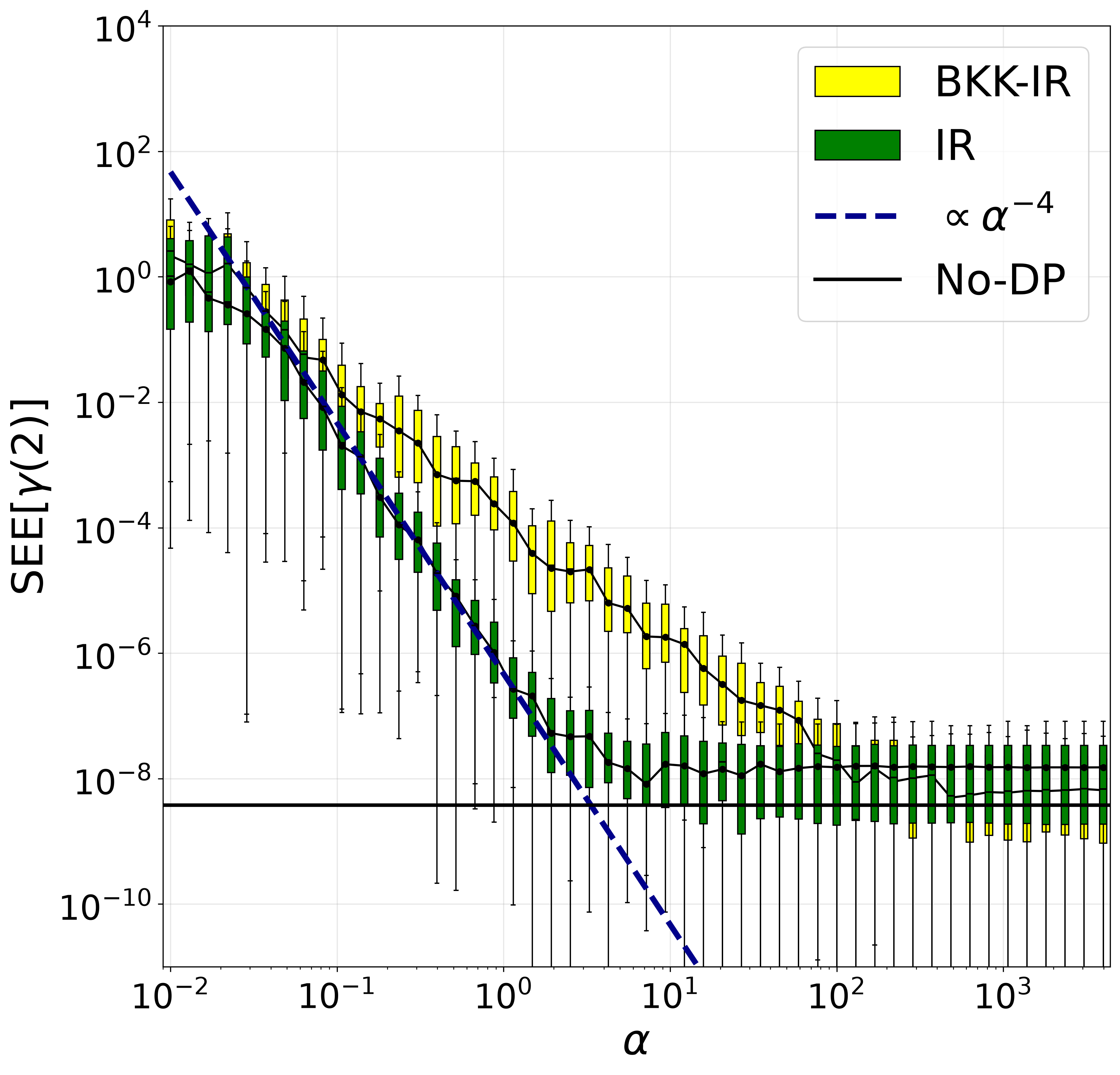}    
    \caption{Influence of $C_0$ on the estimation of $\gamma(2)= 0.9216$.}
\label{fig:sigma_BKKIR_2}
\end{figure}

Note that the IR estimator of $\gamma(0)$ uses the prior information that $\gamma(0)\in[C_0^{-1},C_0]$. Could this additional information explain its better performance in these experiments? To investigate this question, we compare IR with BKK-IR in Figure~\ref{fig:sigma_BKKIR_2}. For nonzero lags, BKK-IR combines IR's autocorrelation estimate with BKK$^\star$'s variance estimate and does not depend on $C_0$.

In Figure~\ref{fig:sigma_BKKIR_2}, with $C_0=2.5$, we observe that the IR (green) estimator remains better than the BKK-IR (yellow) estimator. (We also observe that the BKK-IR squared error decreases approximately as $\alpha^{-2}$ over an intermediate range of $\alpha$.)  The performance gap suggests that prior knowledge on $\gamma(0)$ ---knowing the bound $\gamma(0)\in[C_0^{-1},C_0]$---
may contribute to IR's better performance, although this comparison
also involves a change in the variance estimator.
 While prior information is natural in applications, one could investigate estimating a bounding interval for $\gamma(0)$ using a subset of observations. 
 
Experiments on a broader range of lags $h$ are presented in Appendix~\ref{appendix:additional-experiments}, exhibiting the same behavior.

%\tim{Note that the IR estimator of $\gamma(0)$ uses the prior information that $\gamma(0)\in[C_0^{-1},C_0]$. This additional information may partly explain its better performance in these experiments. We therefore added comparisons in Appendix~\ref{appendix:additional-experiments} of the covariance at nonzero lags between the IR estimator and a modified version in which the plugged-in value of $\tilde{\gamma}(0)$ is obtained from the BKK estimator, and is therefore independent of $C_0$.}

%%%%%%%%%%%%%%%%

%%%%%%%%%%%

%%%%%%%

%%%%%%%%%%

\subsection*{AI use statement}
We had already written the paper and obtained its results before using generative AI tools.
We only used generative AI tools for polishing the text and formatting the manuscript.
We have not used these tools for developing the theoretical results, proving theorems, or conducting the numerical experiments.
We take full responsibility for the final content of this work.

\subsubsection*{Acknowledgements}
Timothée Ly is also affiliated with the FinAI-Lab, which receives financial support from BNP Paribas. The authors gratefully acknowledge this support, which contributed to the resources and efforts dedicated to the numerical experiments presented in this work.

%%%%%%%%%%%%%%%%%%%%%%%%%%%%%%%%%%%%%%%%%%%%%%%%%%%%%%%%%%%

%%%%%%%%%%%%

\clearpage
\onecolumn
\appendix

\counterwithin{theorem}{section}
\counterwithin{proposition}{section}
\counterwithin{lemma}{section}
\counterwithin{corollary}{section}
\counterwithin{definition}{section}
\counterwithin{remark}{section}

\section{Proof sketch of Theorem~\ref{thm:interactive-rates}}
\label{sec:proof-lb}

\subsection{Minimax lower bound for spectral density estimation}

The proof follows the same strategy as in the non-interactive
case~\cite{issartel2026privacy}, but uses
the new ingredient given by the KL bound of
Theorem~\ref{thm:KL-bound-gaussian}.
We explain the proof informally below.
The technical details are similar to those in the non-interactive case, which can be found in~\cite{issartel2026privacy}.

\smallskip 

\textit{Step 1: Construction of the finite family.}
The idea is to construct a family of spectral densities that are
well separated in $L^2$, but difficult to distinguish from privatized
observations.
For an integer $H\geq1$ and an amplitude $\varepsilon>0$, consider
\[
f_\omega(\lambda)=\frac{1}{2\pi}\left(1+2\varepsilon\sum_{h\in[H]}\omega_h\cos(h\lambda)\right), \qquad \omega\in\{-1,1\}^H.
\]
All these processes have unit variance, and their first $H$ autocovariance coefficients are
of the form $\gamma_{f_\omega}(h)=\varepsilon\omega_h$, and all remaining
coefficients at positive lags are zero.
The unknown parameter is thus the sign vector $\omega$.
We will choose the amplitude $\varepsilon$ and the number of coefficients $H$ later 

\smallskip 

\textit{Step 2: From estimation risk to neighboring KL divergences.}
Restricting the set of possible spectral densities can only make
estimation easier.
For choices of $(H, \varepsilon)$ ensuring that the family
$\{f_\omega:\omega\in\{-1,1\}^H\}$ is contained in
$\mathcal F(C_0,C_1,s)$, we obtain, for all mechanisms
$K_{1:N}$ and all estimators $\hat f$,
\[
\sup_{f\in\mathcal F(C_0,C_1,s)}
\mathbb E_{f,K_{1:N}}\|\hat f-f\|^2
\ \geq\
\max_{\omega\in\{-1,1\}^H}
\mathbb E_{f_\omega,K_{1:N}}\|\hat f-f_\omega\|^2.
\]
Using Assouad's lemma, we can bound this last risk from below:
\[
\max_{\omega\in\{-1,1\}^H}
\mathbb E_{f_\omega,K_{1:N}}\|\hat f-f_\omega\|^2
\ \gtrsim \
H\varepsilon^2
\left(1-\max_{\omega\sim\omega'}\sqrt{\frac12
\D\!\left(P_{f_\omega,K_{1:N}}^Z
\,\middle\|\,P_{f_{\omega'},K_{1:N}}^Z\right)}\right),
\]
where $\omega\sim\omega'$ means that the two sign vectors differ
in exactly one coordinate.

\smallskip 

\textit{Step 3: KL control and choice of parameters.}
For neighboring sign vectors $\omega\sim\omega'$, the spectral
densities $f_\omega$ and $f_{\omega'}$ differ at a single lag; hence
Theorem~\ref{thm:KL-bound-gaussian} applies and gives
\[
\D\!\left(P_{f_\omega,K_{1:N}}^Z
\,\middle\|\,P_{f_{\omega'},K_{1:N}}^Z\right)
\ \lesssim\ (\alpha^4\wedge1)N\varepsilon^2,
\]
uniformly over all $\omega\sim\omega'$ and all sequentially interactive $\alpha$-LDP mechanisms $K_{1:N}\in\mathcal M_{\alpha,\mathrm{int}}^N$.

We choose $\varepsilon$ so that these divergences remain below
a sufficiently small constant.
The bound in Step~2 then yields a risk of at least order
$H\varepsilon^2$.
To make this lower bound as large as possible, we choose $H$
as large as allowed by the class constraint
$f_\omega\in\mathcal F(C_0,C_1,s)$.
In the interesting regime $\alpha<1$ and $N\alpha^4\geq1$, these two requirements
lead to $\varepsilon^2\asymp(N\alpha^4)^{-1}$ and
$H\asymp(N\alpha^4)^{1/(2s+1)}$.
Substituting these choices into the risk lower bound in Step~2 gives
\[
H\varepsilon^2\asymp(N\alpha^4)^{-2s/(2s+1)}.
\]
This bound holds for all sequentially interactive
$\alpha$-LDP mechanisms and all estimators, hence it gives the claimed
minimax lower bound, matching the rate in~\eqref{eq:minimax-risk-spectral-density} in this regime.

%%%%%%%%%%%

\subsection{Minimax lower bound for fixed-lag autocovariance estimation}

For fixed-lag autocovariance estimation, two spectral densities
suffice.
We use a two-point testing argument, using Theorem~\ref{thm:KL-bound-gaussian}
to control the divergence between their privatized laws.
We explain the argument informally below.
The technical details are similar to  the non-interactive case, which can be found
in~\cite{issartel2026privacy}.

\smallskip

\textit{Step 1: Construction of two spectral densities.}
Here, only one autocovariance coefficient needs to be estimated,
so two spectral densities suffice.
For the target lag $h\geq1$ and an amplitude $\varepsilon>0$, consider
\[
f_\pm(\lambda)=\frac{1}{2\pi}\pm\frac{\varepsilon}{\pi}\cos(h\lambda).
\]
Their lag-$h$ autocovariances are $\gamma_{f_\pm}(h)=\pm\varepsilon$.
We will choose $\varepsilon$ later.

\smallskip

\textit{Step 2: From estimation risk to testing error.}
As before, we restrict the estimation problem to this finite family.
Any estimator $\hat\gamma(h)$ induces a test between $f_+$ and $f_-$
by taking the sign of its estimate.
Whenever this test chooses the wrong sign, the squared estimation
error is at least $\varepsilon^2$.
Le Cam's two-point method, combined with Pinsker's inequality,
therefore gives
\[
\begin{aligned}
\sup_{f\in\mathcal F(C_0,C_1,s)}
\mathbb E_{f,K_{1:N}}|\hat\gamma(h)-\gamma_f(h)|^2
&\ \geq\
\max_{\nu\in\{+,-\}}
\mathbb E_{f_\nu,K_{1:N}}|\hat\gamma(h)-\nu\varepsilon|^2\\
&\ \gtrsim\
\varepsilon^2\left(1-\sqrt{\frac12
\D\!\left(P_{f_+,K_{1:N}}^Z
\,\middle\|\,P_{f_-,K_{1:N}}^Z\right)}\right).
\end{aligned}
\]

\smallskip

\textit{Step 3: KL control and choice of amplitude.}
Since $f_+$ and $f_-$ differ only at lag $h$,
Theorem~\ref{thm:KL-bound-gaussian} gives
\[
\D\!\left(P_{f_+,K_{1:N}}^Z
\,\middle\|\,P_{f_-,K_{1:N}}^Z\right)
\ \lesssim\ (\alpha^4\wedge1)(N-h)_+\varepsilon^2,
\]
uniformly over all sequentially interactive $\alpha$-LDP mechanisms
$K_{1:N}\in\mathcal M_{\alpha,\mathrm{int}}^N$.
We choose $\varepsilon$ so that this divergence remains below
a sufficiently small constant, while keeping $f_+$ and $f_-$
in $\mathcal F(C_0,C_1,s)$.
For fixed $h$, in the regime $\alpha<1$ and
$(N-h)\alpha^4\geq1$, this leads to
$\varepsilon^2\asymp((N-h)\alpha^4)^{-1}$.
Substituting this choice into the bound in Step~2 gives
\[
\sup_{f\in\mathcal F(C_0,C_1,s)}
\mathbb E_{f,K_{1:N}}|\hat\gamma(h)-\gamma_f(h)|^2
\ \gtrsim\ \frac{1}{(N-h)\alpha^4}.
\]
Since this bound holds for all sequentially interactive
$\alpha$-LDP mechanisms and all estimators, it gives the claimed
minimax lower bound, matching the rate
in~\eqref{minimax-rate:lag-h-autocovariance} in this regime.

%%%%%

%%%%%%

\section{Technical tools}  \label{section:element_proofs}

This section collects auxiliary tools used in the proofs of
Theorem~\ref{thm:KL-bound-gaussian} and
Proposition~\ref{prop:abstract-kl-iteration}.
We first present a reduction principle for removing a shared
latent component, then KL contraction results for Markov kernels,
and finally a conditional KL bound for stationary Gaussian processes.
These tools build on the non-interactive study~\cite{issartel2026privacy},
with adaptations needed to handle sequential interaction.

\textit{Notation: kernel composition.}
Let $K$ be a Markov kernel from a measurable space $\mathcal X$
to a measurable space $\mathcal Z$, written $K(A\mid x)$.
For a probability measure \(P\) on \(\mathcal X\), we write
\(K\circ P\) for the probability measure on \(\mathcal Z\) defined by
\[
(K\circ P)(A)
:=
\int_{\mathcal X}K(A\mid x)\,P(dx),
\qquad
A\subseteq\mathcal Z\ \text{measurable};
\]
see, for instance,~\cite{polyanskiy2025information}.
This notation extends naturally to sequentially interactive
mechanisms. Let \(K_{1:N}=(K_1,\ldots,K_N)\), where \(K_i\) is a
Markov kernel from
\(\mathcal X_i\times\mathcal Z_1\times\cdots\times\mathcal Z_{i-1}\)
to \(\mathcal Z_i\), and let \(P\) be a probability measure on
\(\mathcal X_1\times\cdots\times\mathcal X_N\).
We define \(K_{1:N}\circ P\) by
\[
\begin{aligned}
&(K_{1:N}\circ P)(A_1\times\cdots\times A_N)
\\
&\quad:=
\int
\left[
\int_{A_1}K_1(dz_1\mid x_1)
\int_{A_2}K_2(dz_2\mid x_2,z_1)
\cdots
\int_{A_N}K_N(dz_N\mid x_N,z_{1:(N-1)})
\right]
P(dx),
\end{aligned}
\]
for measurable \(A_i\subseteq\mathcal Z_i\).

\textit{\(\alpha\)-LDP mechanisms on general input spaces.}
For a general measurable input space \(\mathcal X\), we write
\(\mathcal M_\alpha(\mathcal X)\) for the class obtained by replacing
\(\mathbb R\) with \(\mathcal X\) in the definition of
\(\mathcal M_\alpha\) given in Section~\ref{section-intro}.
For a product measurable space
\(\mathcal X=\mathcal X_1\times\cdots\times\mathcal X_N\), we then
denote by \(\mathcal M_{\alpha,\mathrm{int}}^N(\mathcal X)\) the class
of sequentially interactive mechanisms
\(K_{1:N}=(K_1,\ldots,K_N)\) such that, for every \(i\in[N]\) and
every fixed \(z_{1:(i-1)}\), the kernel
\(K_i(\cdot\mid\cdot,z_{1:(i-1)})\) belongs to
\(\mathcal M_\alpha(\mathcal X_i)\).

%%%%%%%

\subsection{Reduction principles for privatized KL divergence}
\label{subsection:reduction-results}

We extend the shared-latent reduction principle
of~\cite[Proposition~7]{issartel2026privacy}
to sequentially interactive mechanisms.
Let \(P\) and \(Q\) be two probability measures on a common measurable
space, and let
\(U=(U_1,\ldots,U_N)\) and \(V\) be random variables taking values in
\(\mathcal U=\mathcal U_1\times\cdots\times\mathcal U_N\) and
\(\mathcal V\), respectively. We write \(P^Y\) and \(Q^Y\) for the law
of any variable \(Y\) under \(P\) and \(Q\). Assume that
\begin{equation}
\label{eq:independence_U-V_under_P-Q}
P^{U,V}=P^U\otimes P^V,
\qquad
Q^{U,V}=Q^U\otimes P^V.
\end{equation}
Thus, \(U\) and \(V\) are independent under both laws, and the
distribution of \(V\) is shared.
Let
\(\mathcal X=\mathcal X_1\times\cdots\times\mathcal X_N\), and let
\(g:\mathcal U\times\mathcal V\to\mathcal X\) be of the form
\[
g(u,v)
=
\bigl(g_1(u_1,v),\ldots,g_N(u_N,v)\bigr),
\]
where each
\(g_i:\mathcal U_i\times\mathcal V\to\mathcal X_i\) is measurable.

\begin{proposition}
\label{prop:shared-latent-reduction}
Under the above assumptions, for every \(\alpha>0\),
\[
\sup_{K_{1:N}\in\mathcal M_{\alpha,\mathrm{int}}^N(\mathcal X)}
\D\!\left(
K_{1:N}\circ P^{g(U,V)}
\,\middle\|\,
K_{1:N}\circ Q^{g(U,V)}
\right)
\ \leq\
\sup_{\widetilde K_{1:N}
\in\mathcal M_{\alpha,\mathrm{int}}^N(\mathcal U)}
\D\!\left(
\widetilde K_{1:N}\circ P^U
\,\middle\|\,
\widetilde K_{1:N}\circ Q^U
\right).
\]
\end{proposition}

The proof adapts the argument of
\cite[proof of Proposition~7]{issartel2026privacy}
to sequentially interactive mechanisms, and is given in
Appendix~\ref{sec:proof-reduction-general} for completeness.

%%%%%
%%%%%%%
%%%%%%

\subsection{KL contraction for Markov kernels}
\label{subsection:KL-contraction-results}

We first recall the notion of a contracting Markov kernel.
For \(\beta\in(0,1]\), a Markov kernel \(K\) is called
\textit{\(\beta\)-contracting} if, for every pair of probability
measures \(P\) and \(Q\) on its input space,
\begin{equation}
\label{eq:def:contracting-kernel}
\D\!\left(K\circ P\,\middle\|\,K\circ Q\right)
\ \leq\
\beta\,\D\!\left(P\,\middle\|\,Q\right).
\end{equation}
%By the data-processing inequality, every Markov kernel is \(1\)-contracting.

%%%%%

\paragraph{Local privacy implies KL contraction}

The following KL contraction bound under local differential privacy
is proved in~\cite[Lemma~3]{issartel2026privacy}.
Their proof is formulated directly in terms of Markov kernels,
without relying on conditional densities.
This avoids questions of existence and measurability, as well as the need to turn the kernel privacy condition~\eqref{eq:alpha-ldp-cond} into a density
inequality holding simultaneously for all input values.

\begin{lemma}[KL contraction under \(\alpha\)-LDP]
\label{lem:oriented-kl-contraction-ldp}
Let \(\alpha>0\), and set
\[
\beta_\alpha
:=
\frac12\left(e^\alpha-e^{-\alpha}\right)^2\wedge1.
\]
Then, for any measurable space \(\mathcal X\), every kernel
\(K\in\mathcal M_\alpha(\mathcal X)\) is
\(\beta_\alpha\)-contracting.
\end{lemma}

Thus, under \(\alpha\)-local differential privacy, the KL divergence is
contracted by the factor \(\beta_\alpha\), which is equivalent to
\(2\alpha^2\) as \(\alpha\downarrow0\).
Applying this lemma to each kernel $K_i(\cdot\mid\cdot,z_{<i})$,
with the previous releases $z_{<i}$ held fixed, shows that every
sequentially interactive $\alpha$-LDP mechanism is
$\beta_\alpha$-contracting.

%%%%%%

\paragraph{KL contraction implies conditional KL contraction}
%\label{subsection:condtional-KL-contraction}

We now state a conditional version of \eqref{eq:def:contracting-kernel}. We first introduce some notation.

\textit{Notation: conditional laws and KL divergences.}
Given a joint law \(P^{X,Z}\), we write \(P^X\) for its first marginal
and \(P^{Z\mid X}\) for a regular version of the conditional
distribution of \(Z\) given \(X\). For every \(x\), we write
\(P^{Z\mid X=x}:=P^{Z\mid X}(\cdot\mid x)\).
For two joint laws \(P^{X,Z}\) and \(Q^{X,Z}\), with
\(P^X\ll Q^X\) and \(Z\) taking values in a standard Borel space, we
define the conditional KL divergence from
\(P^{Z\mid X}\) to \(Q^{Z\mid X}\) by
\[
\D\!\left(
P^{Z\mid X}
\,\middle\|\,
Q^{Z\mid X}
\,\middle|\,
P^X
\right)
:=
\int
\D\!\left(
P^{Z\mid X=x}
\,\middle\|\,
Q^{Z\mid X=x}
\right)
P^X(dx).
\]
We refer to
\cite{polyanskiy2025information,kallenberg2021foundations} for the
underlying measure-theoretic details.

Recall that, for random variables $U$ and $V$ under two
probability measures $P_+$ and $P_-$, we use the shorthand notation for the KL and conditional KL divergences
\begin{equation*}
\D(U)
\ := \
\D\!\left(
P_+^U
\,\middle\|\,
P_-^U
\right),
\qquad
\D(U\mid V)
\ := \
\D\!\left(
P_+^{U\mid V}
\,\middle\|\,
P_-^{U\mid V}
\,\middle|\,
P_+^V
\right),
\end{equation*}
where the conditional KL divergence is defined only when \(P_+^V\ll P_-^V\).

\begin{lemma}
\label{lem:general-contraction-with-contiionning}
Let \(P_+\) and \(P_-\) be two probability measures defined on a common
measurable space.
Let \(X,Y,Z\) be variables defined on this space, taking values in
\(\mathcal X,\mathcal Y,\mathcal Z\), respectively, with
\(\mathcal X\) and \(\mathcal Z\) standard Borel spaces.
Let \(\beta\in(0,1]\), and let \(K\) be a Markov kernel from
\(\mathcal X\times\mathcal Y\) to \(\mathcal Z\).
Assume that, for every \(y\in\mathcal Y\), the Markov kernel
\(K^{(y)}\) from \(\mathcal X\) to \(\mathcal Z\), defined by
\(K^{(y)}(\cdot\mid x)
:=
K(\cdot\mid x,y)\),
is \(\beta\)-contracting.
If \(P_+^Y\ll P_-^Y\) and
\[
P_\pm^{Z\mid(X,Y)=(x,y)}
=
K(\cdot\mid x,y),
\qquad
\text{for }P_\pm^{(X,Y)}\text{-almost every }(x,y),
\]
then
\[
\D\!\left(Z\mid Y\right)
\ \leq\
\beta\,
\D\!\left(X\mid Y\right).
\]
\end{lemma}

To prove this lemma, we adapt the argument of
\cite[Lemma~4]{issartel2026privacy} by allowing the kernel
to depend on the conditioning variable $Y$.
This variable may represent the previous releases $Z_{<i}$
in a sequentially interactive mechanism.
The proof is given in
Appendix~\ref{proof-general-condiotional-contraction}.

\subsection{Conditional KL bound for Gaussian processes}
\label{subsection:gaussian-bounds}

The following bound, proved in~\cite[Lemma~5]{issartel2026privacy},
controls the conditional Gaussian KL divergences used in the
proof of Theorem~\ref{thm:KL-bound-gaussian}.

\begin{lemma}
\label{lem:lemma-conditional-KL-gaussian-general-sp-densities}
Let \(X=(X_t)_{t\in\mathbb Z}\) be a real-valued process defined on a
measurable space, and let \(P_+\) and \(P_-\) be two probability
measures on this space under which \(X\) is a centered stationary
Gaussian process with spectral density \(f_\pm\) and unit variance.
Assume that there exist \(0<a\leq1/(2\pi)\leq b\) such that
\[
a
\ \leq\
f_\pm(\lambda)
\ \leq\
b,
\qquad
\lambda\in[-\pi,\pi].
\]
Then there exists a constant \(C_{a,b}\), depending only on \((a,b)\),
such that, for every \(k\geq1\),
\[
  \D\!\pa{X_0\mid X_{1:k}}
\ \leq\
C_{a,b}\,
\max_{\pm\in\{+,-\}}
\left\|f_\pm-\frac1{2\pi}\right\|
\sup_{\lambda\in[-\pi,\pi]}
\left|f_+(\lambda)-f_-(\lambda)\right|.
\]
\end{lemma}

%%%%
%%%%%

%%%%%%%%%%%%%%

%%%%

\section{Proof of Theorem~\ref{thm:KL-bound-gaussian}} \label{subsection:proof-lower-bound-thm}

This section proves Theorem~\ref{thm:KL-bound-gaussian}.
As outlined in Section~\ref{section-estimators-upper-bounds}, the proof
combines three main ingredients: a reduction to a lag-\(h\)-only model,
a KL contraction argument, and a Gaussian KL bound. The required tools were stated in
Section~\ref{section:element_proofs}.

Concretely, the proof is organized into four steps.
Step~1 uses Proposition~\ref{prop:shared-latent-reduction} to reduce
the model to a lag-\(h\)-only model.
Steps~2 and~3 then implement the KL-contraction part of the argument,
providing two bounds in terms of conditional KL divergences involving
the underlying process \(X\):
Step~2 gives a bound for large values of \(\alpha\), while Step~3 uses
Proposition~\ref{prop:abstract-kl-iteration} and
Lemma~\ref{lem:oriented-kl-contraction-ldp} to obtain a sharper bound
for small values of \(\alpha\).
Step~4 then controls these conditional KL divergences using
Lemma~\ref{lem:lemma-conditional-KL-gaussian-general-sp-densities}.

%%%%%%
\smallskip 
%%%%%%

\noindent\textit{Notation.} Recall that, in the statistical model of Section~\ref{section-intro},
for any spectral density \(f\), any \(N\geq1\), \(\alpha>0\), and
\(K_{1:N}\in\mathcal M_{\alpha,\mathrm{int}}^N\), we denote by \(P_{f,K_{1:N}}\) the
joint law of \((X,Z)\), where \(X\) has spectral density \(f\).
In particular, by the definition of (sequentially interactive) kernel composition given at the
beginning of Section~\ref{section:element_proofs}, the marginal law of \(Z\) under \(P_{f,K_{1:N}}\) satisfies
\begin{equation}
\label{eq:privatized-law-composition}
P_{f,K_{1:N}}^Z
\ = \
K_{1:N}\circ P_{f,K_{1:N}}^{X_{1:N}}.
\end{equation}
For \(j\leq k\), we write \(X_{j:k}:=(X_j,\ldots,X_k)\), with the
convention that \(X_{j:k}\) is empty when \(j>k\).

%%%%%%
\smallskip 
%%%%%%

\begin{proof}[Proof of Theorem~\ref{thm:KL-bound-gaussian}]
Fix \(N,h\geq1\), \(a>0\), \(\delta\in[-1,1]\), and two spectral
densities \(f_+\) and \(f_-\) satisfying~\eqref{eq:min-f_pm}. 
Set
\[\Delta_h(\lambda)
\ := \
\frac{1}{\pi}\cos(h\lambda),
\qquad \lambda\in[-\pi,\pi].\]

\textbf{Step 1: Reduction to a lag-\(h\)-only model.}
By~\eqref{eq:min-f_pm}, we have
\[f 
\ := \
f_+-\frac{a\delta}{4}\Delta_h
\ = \ 
f_-+\frac{a\delta}{4}\Delta_h \;.\]
We now aim to simplify the problem by replacing the common part \(f\) of
\(f_\pm\) by \(1/(2\pi)\), the spectral density of a unit-variance
Gaussian white noise.

Using~\eqref{eq:min-f_pm}, the fact that \(\Delta_h\) takes values in
\([-1/\pi,1/\pi]\), and \(|\delta|\leq1\), we have
\(f\geq 3a/(4\pi)-a/(4\pi)=a/(2\pi)\),
and can therefore decompose \(f_\pm\) into a common nonnegative
component and a normalized component:
\begin{equation}
\label{eq:decomp-lagh-reduction-new}
f_\pm
\ = \ 
f\pm\frac{a\delta}{4}\Delta_h
\ = \
\underbrace{\left(f-\frac{a}{2\pi}\right)}_{\geq0}
\ +\
a\left(\frac1{2\pi}\pm\frac{\delta}{4}\Delta_h\right).
\end{equation}

We can thus apply Proposition~\ref{prop:shared-latent-reduction} with
\[\mathcal U=\mathcal V=\mathcal X=\mathbb R^N
\qquad\text{and}\qquad
g(u,v)=v+\sqrt a\,u,\]
where \(P^U\), \(Q^U\), and \(P^V=Q^V\) are the laws of the first \(N\)
observations of centered stationary Gaussian processes with spectral
densities
\[
\frac1{2\pi}+\frac{\delta}{4}\Delta_h,
\qquad \qquad 
\frac1{2\pi}-\frac{\delta}{4}\Delta_h,
\qquad \qquad 
f-\frac{a}{2\pi},
\]
respectively.
Under \(P^{U,V}=P^U\otimes P^V\) and
\(Q^{U,V}=Q^U\otimes P^V\), the vectors \(U\) and \(V\) are independent.
By~\eqref{eq:decomp-lagh-reduction-new}, \(g(U,V)\) has the law of the
first \(N\) observations of the process with spectral density \(f_+\)
under \(P\), and \(f_-\) under \(Q\).

Hence, using~\eqref{eq:privatized-law-composition}, the \(N\)-coordinate
version of Proposition~\ref{prop:shared-latent-reduction} gives, for any \(\alpha>0\),
\begin{equation}
\label{eq:kl-reduction-lagh-only}
\sup_{K_{1:N}\in\mathcal M_{\alpha,\mathrm{int}}^N}
\D\!\left(
P_{f_+,K_{1:N}}^Z
\,\middle\|\,
P_{f_-,K_{1:N}}^Z
\right)
\ \leq \
\sup_{\widetilde K_{1:N}\in\mathcal M_{\alpha,\mathrm{int}}^N}
\D\!\left(
P_{\frac1{2\pi}+\frac{\delta}{4}\Delta_h,\widetilde K_{1:N}}^Z
\,\middle\|\,
P_{\frac1{2\pi}-\frac{\delta}{4}\Delta_h,\widetilde K_{1:N}}^Z
\right).
\end{equation}
We call a lag-\(h\)-only model a model of centered stationary Gaussian
processes whose covariances vanish at all lags except \(0\) and \(\pm h\).
Thus, the two spectral densities \(\frac1{2\pi}\pm\frac{\delta}{4}\Delta_h\) define such a model.

%%%%%%
\bigskip
%%%%%%

For the remainder of the proof, fix \(\alpha>0\) and
\(K_{1:N}\in\mathcal M_{\alpha,\mathrm{int}}^N\), and use the
shorthand notation
\[
P_\pm
\ := \
P_{\frac1{2\pi}\pm\frac{\delta}{4}\Delta_h,K_{1:N}}.
\]

%%%%%%
%\medskip
%%%%%%

\textbf{Step 2: A bound for the lag-\(h\)-only model via the
data processing inequality.}
By~\eqref{eq:privatized-law-composition} and the data processing
inequality (see
Lemma~\ref{lem:contraction-key}~\ref{item:lem:contraction-key3}), we
have
\[
\D\!\left(
P_+^Z
\,\middle\|\,
P_-^Z
\right)
\ = \
\D\!\left(
K_{1:N}\circ P_+^{X_{1:N}}
\,\middle\|\,
K_{1:N}\circ P_-^{X_{1:N}}
\right)
\ \leq \
\D\!\left(
P_+^{X_{1:N}}
\,\middle\|\,
P_-^{X_{1:N}}
\right).
\]
For each \(r\in[h\wedge N]\), set
\[
n_r:=\left\lfloor\frac{N-r}{h}\right\rfloor+1,
\qquad
X^{(r)}:=(X_r,X_{r+h},\ldots,X_{r+(n_r-1)h}).
\]
For \(q\geq1\), set
\(Y_q:=(X_h,X_{2h},\ldots,X_{qh})\), with the convention that \(Y_0\)
is empty. Under both \(P_+\) and \(P_-\), the vectors
\(X^{(1)},\ldots,X^{(h\wedge N)}\) are mutually independent.
Therefore, the tensorization property~\ref{item:tensor-kl-va} in
Lemma~\ref{lem:standard-properties-kl}, the chain rule, and
stationarity give
\[
\begin{aligned}
\D\!\left(
P_+^{X_{1:N}}
\,\middle\|\,
P_-^{X_{1:N}}
\right)
&\ = \
\sum_{r=1}^{h\wedge N}
\D\!\left(
P_+^{X^{(r)}}
\,\middle\|\,
P_-^{X^{(r)}}
\right)
\\
&\ = \
\sum_{r=1}^{h\wedge N}
\sum_{q=0}^{n_r-1}
\D\!\left(
P_+^{X_0\mid Y_q}
\,\middle\|\,
P_-^{X_0\mid Y_q}
\,\middle|\,
P_+^{Y_q}
\right).
\end{aligned}
\]
All the conditional KL divergences above are well defined, since the
laws of \(Y_q\) under \(P_+\) and \(P_-\) are nondegenerate Gaussian
laws.
Since \(X_0\) has the same distribution under \(P_+\) and \(P_-\), the
term \(q=0\) vanishes. Moreover,
\[
\sum_{r=1}^{h\wedge N}(n_r-1)
=
N-(h\wedge N)
=
(N-h)_+.
\]
Combining the preceding displays gives
\begin{equation}
\label{eq:dpi-X-Z_1:N-with-chain-rule}
\D\!\left(
P_+^Z
\,\middle\|\,
P_-^Z
\right)
\ \leq \
(N-h)_+\
\sup_{q\geq1}\
\D\!\left(
P_+^{X_0\mid Y_q}
\,\middle\|\,
P_-^{X_0\mid Y_q}
\,\middle|\,
P_+^{Y_q}
\right).
\end{equation}

%%%%%%
%\bigskip
%%%%%%

\textbf{Step 3: A bound for the lag-\(h\)-only model for small
\(\alpha\).}
By Lemma~\ref{lem:oriented-kl-contraction-ldp}, for every \(i\in[N]\)
and every fixed \(z_{1:(i-1)}\), the kernel
\(K_i(\cdot\mid\,\cdot\,,z_{1:(i-1)})\) is
\(\beta_\alpha\)-contracting. Since \(X\) is stationary and
lag-\(h\)-only dependent under \(P_+\) and \(P_-\),
Proposition~\ref{prop:abstract-kl-iteration} yields
\[
\begin{aligned}
\D\!\left(
P_+^Z
\,\middle\|\,
P_-^Z
\right)
\ \leq \
\beta_\alpha
\sum_{k=0}^{N-1}
\beta_\alpha^k
\sum_{\ell=0}^{\lfloor (N-k-1)/h\rfloor}
\beta_\alpha^\ell
(N-k-h\ell)
\D\!\left(
P_+^{X_0\mid Y_{\lfloor k/h\rfloor+\ell}}
\,\middle\|\,
P_-^{X_0\mid Y_{\lfloor k/h\rfloor+\ell}}
\,\middle|\,
P_+^{Y_{\lfloor k/h\rfloor+\ell}}
\right).
\end{aligned}
\]
All the terms for which \(\lfloor k/h\rfloor+\ell=0\) vanish.
For every remaining term, \(k+h\ell\geq h\), and hence
\(N-k-h\ell\leq(N-h)_+\). Therefore, whenever
\(\beta_\alpha<1\),
\[
\begin{aligned}
\D\!\left(
P_+^Z
\,\middle\|\,
P_-^Z
\right)
\ \leq \
\frac{\beta_\alpha^2(2-\beta_\alpha)}
{(1-\beta_\alpha)^2}\,
(N-h)_+
\sup_{q\geq1}
\D\!\left(
P_+^{X_0\mid Y_q}
\,\middle\|\,
P_-^{X_0\mid Y_q}
\,\middle|\,
P_+^{Y_q}
\right).
\end{aligned}
\]
Here, the geometric factor follows by extending the sum to all
\(k,\ell\geq0\) such that \(k+\ell\geq1\), and using
\[
\sum_{\substack{k,\ell\geq0\\k+\ell\geq1}}
\beta_\alpha^{k+\ell}
=
\frac{1}{(1-\beta_\alpha)^2}-1
=
\frac{\beta_\alpha(2-\beta_\alpha)}
{(1-\beta_\alpha)^2}.
\]
Combining this with~\eqref{eq:dpi-X-Z_1:N-with-chain-rule}, and with
the convention that
\(\frac{\beta_\alpha^2(2-\beta_\alpha)}
{(1-\beta_\alpha)^2}
:=+\infty\)
when \(\beta_\alpha=1\),
we obtain
\begin{equation}
\label{eq:X-Z_1:N-general-case}
\D\!\left(
P_+^Z
\,\middle\|\,
P_-^Z
\right)
\ \leq \
\left(
1\wedge
\frac{\beta_\alpha^2(2-\beta_\alpha)}
{(1-\beta_\alpha)^2}
\right)
(N-h)_+
\sup_{q\geq1}
\D\!\left(
P_+^{X_0\mid Y_q}
\,\middle\|\,
P_-^{X_0\mid Y_q}
\,\middle|\,
P_+^{Y_q}
\right).
\end{equation}

%%%%%
%\bigskip 
%%%%%%

\textbf{Step 4: Uniform Gaussian bound for the conditional KL
divergences.}
Set
\(\widetilde f_\pm:=\frac1{2\pi}\pm\frac{\delta}{4}\Delta_1\).
Under \(P_+\) and \(P_-\), the subprocess
\((X_{qh})_{q\in\mathbb Z}\) is a centered stationary Gaussian process
with spectral density \(\widetilde f_+\) and \(\widetilde f_-\),
respectively.
We can therefore apply
Lemma~\ref{lem:lemma-conditional-KL-gaussian-general-sp-densities}
to this subprocess.
Since \(|\delta|\leq1\), these spectral densities satisfy
\(\frac1{4\pi}\leq \widetilde f_\pm\leq\frac3{4\pi}\).
Moreover,
\[
\max_{\pm\in\{+,-\}}
\left\|
\widetilde f_\pm-\frac1{2\pi}
\right\|
=
\frac{|\delta|}{4}\|\Delta_1\|,
\qquad \qquad
\sup_{\lambda\in[-\pi,\pi]}
|\widetilde f_+(\lambda)- \widetilde f_-(\lambda)|
=
\frac{|\delta|}{2\pi}.
\]
Hence, Lemma~\ref{lem:lemma-conditional-KL-gaussian-general-sp-densities}
gives a universal constant \(C>0\) such that
\begin{equation}
\label{eq:X-Z_1:N-general-case-supbound}
\sup_{q\geq1}
\D\!\left(
P_+^{X_0\mid Y_q}
\,\middle\|\,
P_-^{X_0\mid Y_q}
\,\middle|\,
P_+^{Y_q}
\right)
\ \leq \
C\delta^2.
\end{equation}

%%%%
%\bigskip
%%%%%

\textbf{Conclusion.}
Recall from Lemma~\ref{lem:oriented-kl-contraction-ldp} that
\(\beta_\alpha=\frac12(e^\alpha-e^{-\alpha})^2\wedge1\).
In particular, \(\beta_\alpha\sim2\alpha^2\) as
\(\alpha\downarrow0\), and therefore
\[
\frac{\beta_\alpha^2(2-\beta_\alpha)}
{(1-\beta_\alpha)^2}
\ \sim \
8\alpha^4.
\]
Consequently, there exists a universal constant \(C'\) such that, for
every \(\alpha>0\),
\[
1\wedge
\frac{\beta_\alpha^2(2-\beta_\alpha)}
{(1-\beta_\alpha)^2}
\ \leq \
C'(1\wedge\alpha^4).
\]
Combining this with~\eqref{eq:X-Z_1:N-general-case}
and~\eqref{eq:X-Z_1:N-general-case-supbound} therefore gives
\[
\D\!\left(
P_+^Z
\,\middle\|\,
P_-^Z
\right)
\ \leq \
\widetilde C(\alpha^4\wedge1)(N-h)_+\delta^2,
\]
for some universal constant \(\widetilde C\).
Since
\(P_\pm =
P_{\frac1{2\pi}\pm\frac{\delta}{4}\Delta_h,K_{1:N}}\)
for an arbitrary
\(K_{1:N}\in\mathcal M_{\alpha,\mathrm{int}}^N\), taking the
supremum over \(K_{1:N}\) and using
\eqref{eq:kl-reduction-lagh-only} concludes the proof of
Theorem~\ref{thm:KL-bound-gaussian}.
\end{proof}

%%%%%%%%

\section{Proof of Proposition~\ref{prop:abstract-kl-iteration}}
\label{appendix:proof-kl-iteration-1-dependent-process}

Throughout this section, we work under the assumptions of
Proposition~\ref{prop:abstract-kl-iteration}.
We recall the notation introduced in the main paper.
For $r\in[h]$, integers $m\geq0$, and $i,j\in\mathbb Z$,
\[
I_r=r+h\mathbb Z,
\qquad
\langle m\rangle_r=\{1,\ldots,m\}\cap I_r,
\qquad
\langle i:j\rangle_r=[i:j]\cap I_r,
\]
with $\langle 0\rangle_r=\emptyset$ and
$\langle i:j\rangle_r=\emptyset$ when $i>j$.
Thus, $\langle j\rangle_r=\langle 1:j\rangle_r$ for $j\geq0$.

The proof combines the lemmas of Section~\ref{sec:proof-kl-iteration}.
To apply those lemmas, we will need the following domination result.

\begin{lemma}
\label{lem:conditioning-domination}
Suppose that the right-hand side of the inequality in
Proposition~\ref{prop:abstract-kl-iteration}
is well defined and finite.
Then, for every $1\leq j\leq t\leq N$, we have
\[
P_+^{(Z_{<j},X_{j:t})}
\ll
P_-^{(Z_{<j},X_{j:t})}.
\]
\end{lemma}

The proof of Lemma~\ref{lem:conditioning-domination}
is given in Section~\ref{section-proof-domination-lemme}.

%%%%%%%%

\begin{proof}[Proof of Proposition~\ref{prop:abstract-kl-iteration}]
If the right-hand side of the inequality in
Proposition~\ref{prop:abstract-kl-iteration} is infinite,
there is nothing to prove.
We therefore assume that it is finite.
Lemma~\ref{lem:conditioning-domination} then ensures,
by marginalization, that all domination assumptions
needed below are satisfied.

The proof is divided into three steps.
We first apply the conditional contraction inequality
(Lemma~\ref{lem:conditional-contraction}) to each release.
We then iterate the one-step backward inequality
(Lemma~\ref{lem:one-step-iteration}) along consecutive indices.
Finally, we apply
Lemma~\ref{lem:remove-transcript-interactive-main} to remove the releases $Z$ in the conditioning.

\smallskip

\textbf{Step 1: Conditional contraction.}
The chain rule~\ref{item:chain-rule-va} in
Lemma~\ref{lem:standard-properties-kl}
and Lemma~\ref{lem:conditional-contraction},
applied with $n=k$ and $I=\varnothing$, give
\begin{equation}
\label{eq:prop-kl-conditional-contraction}
\D(Z_{1:N})
\ = \ 
\sum_{k\in[N]} \D(Z_k\mid Z_{<k})
\ \leq \
\beta\sum_{k\in[N]} \D(X_k\mid Z_{<k}).
\end{equation}

\textbf{Step 2: Backward iteration along consecutive indices.}
Fix $k\in[N]$.
For each $s=2,\ldots,k$, applying
Lemma~\ref{lem:one-step-iteration}
with $i=s-1$, $j=s$ and $I=[s+1:k]$ gives
\[
\D(X_s\mid Z_{<s},X_{s+1:k})
\ \leq \
\D(X_s\mid Z_{1:s-2},X_{s+1:k})
+
\beta\,
\D(X_{s-1}\mid Z_{<s-1},X_{s:k}).
\]
The conditional KL divergence in the second term has the same
form as the left-hand side, with $s$ replaced by $s-1$.
For $k\geq3$, successive substitution gives
\begin{equation}
\label{eq:prop-kl-first-backward-iteration}
\begin{aligned}
\D(X_k\mid Z_{<k})
\ &\leq \ 
\D(X_k\mid Z_{1:k-2})
+\beta\,\D(X_{k-1}\mid Z_{1:k-3},X_k)
+\beta^2\,\D(X_{k-2}\mid Z_{<k-2},X_{k-1:k})\\
&\ \vdots\\
\ &\leq \
\sum_{s\in[k]}\beta^{k-s}
\D(X_s\mid Z_{1:s-2},X_{s+1:k})\,.
\end{aligned}
\end{equation}
For $k=2$, the final bound follows from a single application.
For $k=1$, it is an equality.
In the sum, the conditioning on releases is empty when $s=1$.

\smallskip

\textbf{Step 3: Removing the remaining releases.}
Lemma~\ref{lem:remove-transcript-interactive-main}
gives, for every $1\leq j\leq k\leq N$,
\[
\D(X_j\mid Z_{1:j-2},X_{j+1:k})
\ \leq \
\sum_{\ell\geq0,\, \ell h<j}
\beta^\ell
\D(X_0\mid X_{\langle k-j+\ell h\rangle_h})\,.
\]
Substituting this bound into the final inequality
in~\eqref{eq:prop-kl-first-backward-iteration},
with $s$ renamed as $j$, and then
into~\eqref{eq:prop-kl-conditional-contraction} yields
\[
\D(Z_{1:N})
\ \leq \ 
\beta
\sum_{k\in[N]}\ \sum_{j\in[k]} \
\sum_{\ell\geq0,\, \ell h<j} \, 
\beta^{k-j+\ell}
\D(X_0\mid X_{\langle k-j+\ell h\rangle_h}).
\]
Setting $m=k-j$, the constraints become
$m,\ell\geq0$ and $m+\ell h<k\leq N$.
Therefore
\[
\D(Z_{1:N})
\ \leq \
\beta
\sum_{\substack{m,\ell\geq0\\m+\ell h<N}} \ 
\sum_{k=m+\ell h+1}^{N}
\beta^{m+\ell}\, 
\D(X_0\mid X_{\langle m+\ell h\rangle_h}).
\]
For each fixed pair $(m,\ell)$, the summand does not depend
on $k$, and the inner sum contains $N-m-\ell h$ terms.
Thus,
\[
\D(Z_{1:N})
\leq
\beta
\sum_{\substack{m,\ell\geq0\\m+\ell h<N}}
\beta^{m+\ell}(N-m-\ell h)
\D(X_0\mid X_{\langle m+\ell h\rangle_h}),
\]
which is the claimed inequality, and concludes the proof of Proposition~\ref{prop:abstract-kl-iteration}.
\end{proof}

%%%%%%

\section{Proofs of the KL divergence lemmas}
\label{appendix:KL-lemmas-proof}

In this section, we prove the KL divergence lemmas from
Section~\ref{sec:proof-kl-iteration}:
Lemmas~\ref{lem:conditional-contraction},
\ref{lem:one-step-iteration},
\ref{lem:conditioning-reduced-to-subprocess}
and~\ref{lem:remove-transcript-interactive-main}.
We then prove the domination lemma
(Lemma~\ref{lem:conditioning-domination}) used in the proof
of Proposition~\ref{prop:abstract-kl-iteration}.

%%%%%%%%

\subsection{Proofs of Lemmas~\ref{lem:conditional-contraction} and~\ref{lem:one-step-iteration}}

\begin{proof}[Proof of Lemma~\ref{lem:conditional-contraction}]
Set
\(W:=\left(Z_{<n},X_I\right)\).
Writing \(w=(z_{<n},x_I)\), we have
\[
P_\pm^{Z_n\mid (X_n,W)=(x,w)}
=
K_n(\cdot\mid x,z_{<n}),
\qquad
\textup{for }P_\pm^{(X_n,W)}\text{-almost every }(x,w).
\]
Since
\(K_n(\cdot\mid\cdot,z_{<n})\) is
\(\beta\)-contracting for every fixed \(z_{<n}\),
and \(P_+^W\ll P_-^W\) by assumption,
Lemma~\ref{lem:general-contraction-with-contiionning} applies with
\((X,Y,Z,K)=(X_n,W,Z_n,\bar K_n)\), where \(\bar K_n\) is defined by
$\bar K_n(\cdot\mid x,w)
:=
K_n(\cdot\mid x,z_{<n})$.
This gives
\[
\D(Z_n\mid W)
\le
\beta\,\D(X_n\mid W).
\]
By the definition of \(W\), this is precisely the inequality of
Lemma~\ref{lem:conditional-contraction}.
\end{proof}

%%%%%%%

\begin{proof}[Proof of Lemma~\ref{lem:one-step-iteration}]
The chain rule in
Lemma~\ref{lem:standard-properties-kl} in
two different orders, conditionally on
\(\bigl(Z_{<i},X_I\bigr)\), gives
\[
\begin{aligned}
\D\!\left(
X_j,Z_i\mid Z_{<i},X_I
\right)
\ &= \
\D\!\left(
X_j\mid Z_{1:i},X_I
\right)
+
\D\!\left(
Z_i\mid Z_{<i},X_I
\right)
\\
\ &= \
\D\!\left(
Z_i\mid Z_{<i},X_j,X_I
\right)
+
\D\!\left(
X_j\mid Z_{<i},X_I
\right).
\end{aligned}
\]
Using the non-negativity of conditional KL divergence, we obtain
\[
\D\!\left(
X_j\mid Z_{1:i},X_I
\right)
\ \le \
\D\!\left(
X_j\mid Z_{<i},X_I
\right)+\D\!\left(
Z_i\mid Z_{<i},X_j,X_I
\right)
.
\]
Applying Lemma~\ref{lem:conditional-contraction} with \(n=i\)
and \(\{j\}\cup I\) in place of \(I\) to bound the second term,
we get the claimed inequality.
\end{proof}

%%%%%%

%%%%%%

\subsection{Proof of Lemma~\ref{lem:conditioning-reduced-to-subprocess}}

Fix $1\leq j\leq k\leq N$ and $i\in[j]$.
We aim to prove that
\begin{equation}
\label{eq:conditioning-reduction-to-prove}
\begin{aligned}
\D(X_j\mid Z_{<i},X_{j+1:k})
=
\D(X_j\mid Z_{<i},X_{\langle j+1:k\rangle_{j^*}})
=
\begin{cases}
\D(X_j\mid X_{\langle j+1:k\rangle_{j^*}}),
& i\leq j-h,\\[1ex]
\D(X_j\mid Z_{1:j-h},X_{\langle j+1:k\rangle_{j^*}}),
& i>j-h.
\end{cases}
\end{aligned}
\end{equation}
The domination assumption of Lemma~\ref{lem:conditioning-reduced-to-subprocess}
ensures, by marginalization, that all conditional KL divergences
used below are well defined.

A key fact used in the proof is that the subprocesses
$X_{I_1},\ldots,X_{I_h}$ remain independent after conditioning
on $Z_{1:n}$.
This follows from
Lemma~\ref{lem:independent-oartition-private-condtioning},
which applies because $X_{I_1},\ldots,X_{I_h}$ are independent
by the lag-$h$-only dependence of $X$, under both $P_+$ and $P_-$.
Thus, for every $n=0,\ldots,N$,
\begin{equation}
\label{eq:cond-indep-lag-h}
P_\pm^{(X_{I_1},\ldots,X_{I_h})\mid Z_{1:n}}
\ = \
\bigotimes_{r=1}^h P_\pm^{X_{I_r}\mid Z_{1:n}},
\qquad P_\pm\text{-a.s.}
\end{equation}
For $n=0$, this identity follows from the independence
of the subprocesses, with no conditioning.

\smallskip 

\begin{proof}[Proof of Lemma~\ref{lem:conditioning-reduced-to-subprocess}]
The proof is divided into two steps.
Step~1 proves the first equality
in~\eqref{eq:conditioning-reduction-to-prove}
by reducing the future variables $X_{j+1:k}$ in the conditioning
to those belonging to $I_{j^*}$.
Step~2 proves the second equality by simplifying the conditioning
on $Z_{<i}$, distinguishing the cases $i\leq j-h$ and $i>j-h$.

\smallskip 

\textbf{Step 1: Reducing the future to the class $I_{j^*}$.}
Applying~\eqref{eq:cond-indep-lag-h} with $n=i-1$
shows that the pair $(X_j,X_{\langle j+1:k\rangle_{j^*}})$
is conditionally independent of the future variables outside
$I_{j^*}$, given $Z_{<i}$, under $P_\pm$.
Consequently,
\begin{equation}
\label{eq:conditional-law-reduced-future}
P_\pm^{X_j\mid Z_{<i},X_{j+1:k}}
\ = \
P_\pm^{X_j\mid Z_{<i},X_{\langle j+1:k\rangle_{j^*}}},
\qquad P_\pm\text{-a.s.}
\end{equation}
Applying the domination assumption with $a=i$ and $t=k$,
and marginalizing to $(Z_{<i},X_{j+1:k})$, gives
\[
P_+^{(Z_{<i},X_{j+1:k})}
\ll
P_-^{(Z_{<i},X_{j+1:k})}.
\]
Hence, the identity \eqref{eq:conditional-law-reduced-future} for $P_-$ also holds $P_+$-almost surely.
Since both identities in~\eqref{eq:conditional-law-reduced-future}
hold $P_+$-almost surely, the conditional KL divergences,
averaged with respect to $P_+$, satisfy
\begin{equation}
\label{eq:reduce-future-to-residue-class}
\D(X_j\mid Z_{<i},X_{j+1:k})
=
\D(X_j\mid Z_{<i},X_{\langle j+1:k\rangle_{j^*}}).
\end{equation}
This proves the first equality
in~\eqref{eq:conditioning-reduction-to-prove}.

%%%%%%
\smallskip 

\textbf{Step 2: Simplifying the conditioning on $Z_{<i}$.}
We now simplify the conditioning on $Z_{<i}$ in
the right-hand side of~\eqref{eq:reduce-future-to-residue-class}.
Set
\[
I:=\{j\}\cup\langle j+1:k\rangle_{j^*}
=\langle j:k\rangle_{j^*}.
\]
We distinguish two cases.

\smallskip
\textit{Case 1: $i\leq j-h$.}
If $i=1$, then $Z_{<i}$ is empty, so
\[
\D(X_j\mid Z_{<i},X_{\langle j+1:k\rangle_{j^*}})
=
\D(X_j\mid X_{\langle j+1:k\rangle_{j^*}}),
\]
which is the second equality in~\eqref{eq:conditioning-reduction-to-prove} for $i=1$.
Suppose that $i\geq2$.
Among the indices $1,\ldots,i-1$:
\begin{itemize}[topsep=2pt,itemsep=2pt,parsep=0pt]
\item Those in $I_{j^*}$ are at most $j-2h$, whereas all
indices in $I$ are at least $j$. The lag-$h$-only dependence
therefore makes these two parts of the subprocess independent.
\item The remaining indices belong to other residue classes,
whose subprocesses are jointly independent of $X_{I_{j^*}}$.
\end{itemize}
Since $I\subseteq I_{j^*}$, these two observations imply that
$X_{1:i-1}$ and $X_I$ are independent, under both $P_+$ and $P_-$.
Then, since $Z_{<i}$ is generated only from $X_{1:i-1}$,
it is also independent of $X_I$ under both measures.
Consequently,
\[
P_\pm^{X_j\mid Z_{<i},X_{\langle j+1:k\rangle_{j^*}}}
=
P_\pm^{X_j\mid X_{\langle j+1:k\rangle_{j^*}}},
\qquad P_\pm\text{-a.s.}
\]
Marginalizing the domination established in Step~1 allows us
to use both identities above $P_+$-almost surely.
The conditional KL divergences therefore satisfy
\[
\D(X_j\mid Z_{<i},X_{\langle j+1:k\rangle_{j^*}})
\ = \
\D(X_j\mid X_{\langle j+1:k\rangle_{j^*}}).
\]
This proves the second equality
in~\eqref{eq:conditioning-reduction-to-prove}
when $i\leq j-h$.

\smallskip

\textit{Case 2: $i>j-h$.}
Set $m:=\max\{1,j-h+1\}$, so that $i\geq m$ and
$Z_{<m}=Z_{1:j-h}$, with the usual empty-conditioning convention.
If $i=m$, then $Z_{<i}=Z_{1:j-h}$, so the second equality
in~\eqref{eq:conditioning-reduction-to-prove} is immediate.

Suppose now that $i>m$.
Since $m>j-h$ and $i\leq j$ by definition, all indices $m,\ldots,i-1$
lie strictly between $j-h$ and $j$,
so none of them belongs to $I_{j^*}$.
Therefore, $X_{m:i-1}$ and $X_I$ are conditionally independent
given $Z_{<m}$, by
the independence identity~\eqref{eq:cond-indep-lag-h} with $n=m-1$, and $I\subseteq I_{j^*}$.

We can thus apply
Lemma~\ref{lem:independent-oartition-private-condtioning-Z}
with this set $I$, this value of $m$, and $n=i-1$.
It follows that
\[
X_I
\quad\text{and}\quad
Z_{m:i-1}
\quad\text{are conditionally independent given }Z_{<m}
\]
under both $P_+$ and $P_-$.
Since $X_I=(X_j,X_{\langle j+1:k\rangle_{j^*}})$, this
conditional independence gives
\[
P_\pm^{X_j\mid Z_{<m},Z_{m:i-1},X_{\langle j+1:k\rangle_{j^*}}}
=
P_\pm^{X_j\mid Z_{<m},X_{\langle j+1:k\rangle_{j^*}}},
\qquad P_\pm\text{-a.s.}
\]
Using $Z_{<i}=(Z_{<m},Z_{m:i-1})$ and $Z_{<m}=Z_{1:j-h}$,
and passing to conditional KL divergences as in Case~1, we obtain
\[
\D(X_j\mid Z_{<i},X_{\langle j+1:k\rangle_{j^*}})
=
\D(X_j\mid Z_{1:j-h},X_{\langle j+1:k\rangle_{j^*}}).
\]
This proves the second equality
in~\eqref{eq:conditioning-reduction-to-prove}
when $i>j-h$.
The proof of Lemma~\ref{lem:conditioning-reduced-to-subprocess}
is complete.
\end{proof}

%%%%%%

%%%%%%

\subsection{Proof of Lemma~\ref{lem:remove-transcript-interactive-main}}

Fix $1\leq j\leq k\leq N$.
We aim to prove that
\begin{equation}
\label{eq:remove-transcript-to-prove}
\D(X_j\mid Z_{1:j-2},X_{j+1:k})
\leq
\sum_{\ell\geq0,\, \ell h<j}
\beta^\ell
\D(X_0\mid X_{\langle k-j+\ell h\rangle_h}).
\end{equation}
The domination assumption of Lemma~\ref{lem:remove-transcript-interactive-main}
ensures, by marginalization and stationarity, that all
conditional KL divergences used below are well defined.
Recall that $I_r=r+h\mathbb Z$ for $r\in[h]$,
and that $j^*$ is the unique element of $[h]$ such that
$j\in I_{j^*}$.

\begin{proof}[Proof of Lemma~\ref{lem:remove-transcript-interactive-main}]
After handling the cases $j=1$ and $h=1$,
the proof proceeds in three steps:
a reduction of the conditioning using
Lemma~\ref{lem:conditioning-reduced-to-subprocess},
a one-step backward inequality from $j$ to $j-h$ using
Lemma~\ref{lem:one-step-iteration},
and finally an iteration along $j,j-h,j-2h,\ldots$.

\textbf{Initial cases.}
If $j=1$, the left-hand side of~\eqref{eq:remove-transcript-to-prove} becomes
$\D(X_1\mid X_{2:k})$.
As $1\in I_1$ and the subprocesses $X_{I_1},\ldots,X_{I_h}$
are independent under both $P_+$ and $P_-$,
we can remove from the conditioning $X_{2:k}$ the variables
whose indices lie outside $I_1$.
Then
\[
\D(X_1\mid X_{2:k})
=
\D(X_1\mid X_{\langle 2:k\rangle_1})
=
\D(X_0\mid X_{\langle k-1\rangle_h}),
\]
where the last equality follows from
$\langle 2:k\rangle_1-1=\langle k-1\rangle_h$
and stationarity of $X$.
This proves~\eqref{eq:remove-transcript-to-prove} for $j=1$,
since its right-hand side contains only the term $\ell=0$.

Suppose now that $j\geq2$.
If $h=1$, the process is $1$-dependent, so
$X_{1:j-2}$ and $X_{j:k}$ are independent under both measures.
Since $Z_{1:j-2}$ is generated only from $X_{1:j-2}$,
it is also independent of $X_{j:k}$.
Removing these releases from the conditioning and using
stationarity gives
\[
\D(X_j\mid Z_{1:j-2},X_{j+1:k})
=
\D(X_j\mid X_{j+1:k})
=
\D(X_0\mid X_{\langle k-j\rangle_1}).
\]
This is the term $\ell=0$ on the right-hand side
of~\eqref{eq:remove-transcript-to-prove}.
The remaining terms are nonnegative, so the desired bound follows.

\smallskip

\textbf{Step 1: Reduction to one residue class.}
For the rest of the proof, suppose that $h>1$ and $j\geq2$.
Since $j-1>j-h$, applying
Lemma~\ref{lem:conditioning-reduced-to-subprocess}
with $i=j-1$ gives
\begin{equation}
\label{eq:remove-transcript-initial-reduction}
\D(X_j\mid Z_{1:j-2},X_{j+1:k})
=
\D(X_j\mid Z_{1:j-h},X_{\langle j+1:k\rangle_{j^*}}).
\end{equation}

%%\smallskip

\textbf{Step 2: A backward step within the class $I_{j^*}$.}
Fix $q\in\langle j\rangle_{j^*}$ with $q>h$.
Applying Lemma~\ref{lem:one-step-iteration} with
$i=q-h$, $j=q$ and $I=\langle q+1:k\rangle_{j^*}$ gives
\[
\begin{aligned}
\D(X_q\mid Z_{1:q-h},X_{\langle q+1:k\rangle_{j^*}})
\ \leq \
\D(X_q\mid Z_{<q-h},X_{\langle q+1:k\rangle_{j^*}})
+
\beta\,
\D(X_{q-h}\mid Z_{<q-h},X_{\langle q:k\rangle_{j^*}}).
\end{aligned}
\]
We simplify both terms using Lemma~\ref{lem:conditioning-reduced-to-subprocess}.
Since $q$ and $q-h$ belong to $I_{j^*}$,
their residue classes are both $I_{j^*}$.
For the first term, we apply Lemma~\ref{lem:conditioning-reduced-to-subprocess}
with $(j,i)=(q,q-h)$, using the case $i\leq j-h$. This gives
\[
\D(X_q\mid Z_{<q-h},X_{\langle q+1:k\rangle_{j^*}})
=
\D(X_q\mid X_{\langle q+1:k\rangle_{j^*}}) .
\]
For the second term, apply Lemma~\ref{lem:conditioning-reduced-to-subprocess}
with $(j,i)=(q-h,q-h)$, using the case $i>j-h$, which yields
\[
\D(X_{q-h}\mid Z_{<q-h},X_{\langle q:k\rangle_{j^*}})
=
\D(X_{q-h}\mid Z_{<q-h},X_{\langle q-h+1:k\rangle_{j^*}})
=
\D(X_{q-h}\mid Z_{1:q-2h},X_{\langle q:k\rangle_{j^*}}),
\]
since $\langle q:k\rangle_{j^*}
=\langle q-h+1:k\rangle_{j^*}$.
Substituting these two equalities into the above inequality,
we obtain
\begin{equation}
\label{eq:remove-transcript-backward-step}
\D(X_q\mid Z_{1:q-h},X_{\langle q+1:k\rangle_{j^*}})\\
\ \leq \
\D(X_q\mid X_{\langle q+1:k\rangle_{j^*}})
+
\beta\,
\D(X_{q-h}\mid Z_{1:q-2h},
X_{\langle q-h+1:k\rangle_{j^*}}).
\end{equation}
Observe that the KL divergence in the second term
has the same form as the left-hand side, with $q$ replaced by $q-h$.

\smallskip

\textbf{Step 3: Iteration.}
Since $j\in I_{j^*}$ and $1\leq j^*\leq h$,
we can write $j=ph+j^*$ for an integer $p\geq0$.
Hence $(j-1)/h=p+(j^*-1)/h\in[p,p+1)$, so
\[
p=\left\lfloor\frac{j-1}{h}\right\rfloor,
\qquad j=ph+j^*.
\]
If $p\geq1$, starting from
\eqref{eq:remove-transcript-initial-reduction},
we apply~\eqref{eq:remove-transcript-backward-step}
$p$ times, with $q=j-\ell h$ for $\ell=0,\ldots,p-1$.
After these $p$ applications, the last term is
\[
\beta^p \,
\D(X_{j^*}\mid Z_{1:j^*-h},
X_{\langle j^*+1:k\rangle_{j^*}}).
\]
Since $j^*\leq h$, the conditioning on releases $Z_{1:j^*-h}$ is empty.
Hence
\begin{equation}
\label{eq:remove-transcript-iterated-bound}
\D(X_j\mid Z_{1:j-2},X_{j+1:k})
\ \leq \
\sum_{\ell=0,\ldots,p}\beta^\ell
\D(X_{j-\ell h}\mid
X_{\langle j-\ell h+1:k\rangle_{j^*}}).
\end{equation}
If $p=0$, the same inequality follows directly from
\eqref{eq:remove-transcript-initial-reduction},
since $j=j^*\leq h$ and $Z_{1:j-h}$ is empty.

For each $\ell=0,\ldots,p$, shifting the indices by $j-\ell h$
and using stationarity gives
\[
\D(X_{j-\ell h}\mid
X_{\langle j-\ell h+1:k\rangle_{j^*}})
=
\D(X_0\mid X_{\langle k-j+\ell h\rangle_h}),
\]
where we used the identity
$\langle j-\ell h+1:k\rangle_{j^*}-(j-\ell h)
=\langle k-j+\ell h\rangle_h$,
which follows from $j-\ell h\in I_{j^*}$.
Substituting into \eqref{eq:remove-transcript-iterated-bound}  yields
\[
\D(X_j\mid Z_{1:j-2},X_{j+1:k})
\leq
\sum_{\ell=0,\ldots,p}\beta^\ell
\D(X_0\mid X_{\langle k-j+\ell h\rangle_h}).
\]
Since $p=\lfloor(j-1)/h\rfloor$, the indices $\ell=0,\ldots,p$
are exactly the nonnegative integers satisfying $\ell h<j$.
This proves~\eqref{eq:remove-transcript-to-prove} and hence Lemma~\ref{lem:remove-transcript-interactive-main}.
\end{proof}

%%%
%%%%

\subsection{Proof of the domination Lemma~\ref{lem:conditioning-domination}}
\label{section-proof-domination-lemme}

Fix $1\leq j\leq t\leq N$.
Since $Z_{1:N}$ is generated from $X$ by the same sequentially
interactive mechanism under $P_+$ and $P_-$, there exists
a common Markov kernel $L_{j,t}$ such that
\[
P_\pm^{(Z_{<j},X_{j:t})}
=
L_{j,t}\circ P_\pm^{X_{1:N}}.
\]
Applying Lemma~\ref{lem:contraction-key}~\ref{item:lem:contraction-key2} with $P=P_+^{X_{1:N}}$, $Q=P_-^{X_{1:N}}$ and $K=L_{j,t}$, we see that $P_+^{X_{1:N}}\ll P_-^{X_{1:N}}$ implies the desired domination. 
It therefore suffices to prove $P_+^{X_{1:N}}\ll P_-^{X_{1:N}}$.
In fact, we will show the stronger assertion:
$$
\D(X_{1:N})<\infty\;.
$$
We first reduce this problem to finiteness of the KL divergence
along each residue class $\langle N\rangle_r$, $r\in[h\wedge N]$, 
then establish this finiteness by induction.

\smallskip 

\textbf{Step 1: Reduction.}
By the lag-$h$-only dependence of $X$, the blocks
$X_{\langle N\rangle_r}$, $r\in[h\wedge N]$, are independent
under both $P_+$ and $P_-$.
Since these blocks partition $X_{1:N}$, the tensorization
property~\ref{item:tensor-kl-va} in
Lemma~\ref{lem:standard-properties-kl} gives
\[
\D(X_{1:N})
=
\sum_{r=1,\ldots,h\wedge N}\D(X_{\langle N\rangle_r}).
\]
Since $\langle N\rangle_r-r=\langle 0:(N-r)\rangle_h$,
stationarity of $X$ gives
\[
\D(X_{\langle N\rangle_r})
=
\D(X_{\langle 0:(N-r)\rangle_h}).
\]
Thus, to prove that $\D(X_{1:N})<\infty$, it suffices to show that
\begin{equation}
\label{eq:remains-cond-domination}
\D(X_{\langle 0:m\rangle_h})<\infty,
\qquad m=(N-h)_+,\ldots,N-1.
\end{equation}

%\smallskip 

\textbf{Step 2: Initialization.}
By assumption, the right-hand side of the inequality in
Proposition~\ref{prop:abstract-kl-iteration} is finite:
\[
\beta\sum_{\substack{m,\ell\geq0\\m+\ell h<N}}
\beta^{m+\ell}(N-m-\ell h)
\D\!\left(X_0\mid X_{\langle m+\ell h\rangle_h}\right)
<\infty.
\]
Since all terms are nonnegative and $\beta>0$, considering
the terms with $\ell=0$ yields
\begin{equation}
\label{eq:well-def-finite-prop2}
\D\!\left(X_0\mid X_{\langle n\rangle_h}\right)<\infty,
\qquad n=0,\ldots,N-1.
\end{equation}
Taking $n=0$ in~\eqref{eq:well-def-finite-prop2} gives
$\D(X_0)<\infty$.
Since $\langle 0:m\rangle_h=\{0\}$ for $0\leq m<h$,
we obtain
\[
\D(X_{\langle 0:m\rangle_h})<\infty,
\qquad m=0,\ldots,h-1.
\]
This proves~\eqref{eq:remains-cond-domination} if $N\leq h$.

\smallskip 

\textbf{Step 3: Induction.}
Suppose now that $N>h$. We prove by induction on $m$ that
$\D(X_{\langle 0:m\rangle_h})<\infty$ for every $m=0,\ldots,N-1$.
This finiteness has already been established for $m=0,\ldots,h-1$ in the last display.
Fix $m\in[h:N-1]$ and assume that
\begin{equation}
\label{eq:domination-induction-hypothesis}
\D(X_{\langle 0:q\rangle_h})<\infty
\qquad\text{for every }q=0,\ldots,m-1.
\end{equation}
Since $\langle 0:m\rangle_h=\{0\}\cup\langle m\rangle_h$,
the chain rule~\ref{item:chain-rule-va} in
Lemma~\ref{lem:standard-properties-kl} gives
\[
\begin{aligned}
\D(X_{\langle 0:m\rangle_h})
&=
\D(X_0\mid X_{\langle m\rangle_h})
+\D(X_{\langle m\rangle_h})\\
&=
\D(X_0\mid X_{\langle m\rangle_h})
+\D(X_{\langle 0:(m-h)\rangle_h}),
\end{aligned}
\]
where the second equality follows from
$\langle m\rangle_h-h=\langle 0:(m-h)\rangle_h$
and stationarity of $X$.
The first term is finite by~\eqref{eq:well-def-finite-prop2},
and the second is finite by the induction hypothesis~\eqref{eq:domination-induction-hypothesis}, since $m-h\le m-1$.
Thus, $\D(X_{\langle 0:m\rangle_h})<\infty$, which completes the induction step for $m\in[h:N-1]$.
This proves~\eqref{eq:remains-cond-domination} and concludes
the proof of Lemma~\ref{lem:conditioning-domination}.

%%%%%%

\section{Proofs of the conditional independence lemmas}
\label{appendix:independence-lemmas-proof}

In this section, we prove the independence lemmas from
Section~\ref{sec:proof-kl-iteration}: Lemmas~\ref{lem:independent-oartition-private-condtioning} and~\ref{lem:independent-oartition-private-condtioning-Z}.
Throughout, we denote by $\mathcal Z_i$ the output space of
$K_i$ for all $i=1,\dots,n$ and set, for $m\in[n]$,
$\mathcal Z_{m:n}:=\mathcal Z_m\times\dots\times\mathcal Z_n$, and
$\mathcal Z_{<m}:=\mathcal Z_1\times\dots\times\mathcal Z_{m-1}$,
which is omitted when $m=1$.

%%%%%%%

\subsection{Proof of Lemma~\ref{lem:independent-oartition-private-condtioning}}

Assume that $X_{I_1},\dots,X_{I_\ell}$
are independent under $P$. We proceed by induction on $n$.
For $n=0$, the conditioning is empty, and conditional independence
directly follows from non-conditional independence.

Let now $n\geq1$ and, to proceed with an induction reasoning, assume
that $X_{I_1},\dots,X_{I_\ell}$ are conditionally independent given
$Z_{<n}$ under $P$.
Since $n\in\bigcup_{k=1}^{\ell}I_k$, we may relabel the blocks
so that $n\in I_1$.
The induction hypothesis also implies that
$(X_{I_1},Z_{<n}),X_{I_2},\dots,X_{I_\ell}$ are conditionally
independent given $Z_{<n}$, which yields that for all measurable
bounded functions
$\phi_1:\mathcal X^{I_1}\times\mathcal Z_{<n}\to\mathbb R$
and $\phi_k:\mathcal X^{I_k}\to\mathbb R$ for $k=2,\dots,\ell$,
we have, $P$-a.s.,
\begin{equation}
\label{eq:con-indep-withZ}
\mathbb E\left[
  \phi_1(X_{I_1},Z_{<n})\prod_{k=2}^{\ell}\phi_k(X_{I_k})
  \,\middle|\,Z_{<n}
\right]
=
\mathbb E\left[
  \phi_1(X_{I_1},Z_{<n})\,\middle|\,Z_{<n}
\right]
\prod_{k=2}^{\ell}
\mathbb E\left[
  \phi_k(X_{I_k})\,\middle|\,Z_{<n}
\right].
\end{equation}

The proof is now two-step:
\begin{enumerate}[label=\textbf{Step~\arabic*}]
\item\label{item:step1-cond-indep}
We prove that, for all measurable subsets
$A_k\subseteq\mathcal X^{I_k}$, $k=1,\dots,\ell$,
\begin{equation}
\label{eq:partition-one-block-update}
P\left(
  \bigcap_{k=1}^{\ell}\{X_{I_k}\in A_k\}
  \,\middle|\,Z_{1:n}
\right)
\ = \
P(X_{I_1}\in A_1\mid Z_{1:n})
\prod_{k=2}^{\ell}P(X_{I_k}\in A_k\mid Z_{<n}),
\qquad P\text{-a.s.}
\end{equation}

\item\label{item:step2-cond-indep}
We show that the claim of~\ref{item:step1-cond-indep} implies
that $X_{I_1},\dots,X_{I_\ell}$ are conditionally independent
given $Z_{1:n}$ under $P$.
\end{enumerate}

\noindent\ref{item:step1-cond-indep}.
Let $A_k\subseteq\mathcal X^{I_k}$, $k=1,\dots,\ell$, be measurable.
By the characterization of conditional expectation and the monotone
class theorem~\cite{kallenberg2021foundations}, it suffices to show
that, for all measurable $B\subseteq\mathcal Z_{<n}$ and
$C\subseteq\mathcal Z_n$,
\begin{equation}
\label{eq:partition-test-identity}
\begin{aligned}
&\mathbb E\left[
  \prod_{k=1}^{\ell}\mathbf 1_{A_k}(X_{I_k})
  \mathbf 1_B(Z_{<n})\mathbf 1_C(Z_n)
\right]\\
&\qquad =
\mathbb E\left[
  P(X_{I_1}\in A_1\mid Z_{1:n})
  \left(\prod_{k=2}^{\ell}P(X_{I_k}\in A_k\mid Z_{<n})\right)
  \mathbf 1_B(Z_{<n})\mathbf 1_C(Z_n)
\right].
\end{aligned}
\end{equation}
Let $B$ and $C$ be such measurable subsets.
The tower property and the conditional law of $Z_n$ give
\begin{equation}
\label{eq:conditional-factorization}
\begin{aligned}
&\mathbb E\left[
  \left(\prod_{k=1}^{\ell}\mathbf 1_{A_k}(X_{I_k})\right)
  \mathbf 1_B(Z_{<n})\mathbf 1_C(Z_n)
\right]\\
&\qquad =
\mathbb E\left[
  \mathbf 1_B(Z_{<n})
  \mathbb E\left[
    \left(\prod_{k=1}^{\ell}\mathbf 1_{A_k}(X_{I_k})\right)
    \mathbb E\left[
      \mathbf 1_C(Z_n)\,\middle|\,X,Z_{<n}
    \right]
    \,\middle|\,Z_{<n}
  \right]
\right]\\
&\qquad =
\mathbb E\left[
  \mathbf 1_B(Z_{<n})
  \mathbb E\left[
    \left(\prod_{k=1}^{\ell}\mathbf 1_{A_k}(X_{I_k})\right)
    K_n(C\mid X_n,Z_{<n})
    \,\middle|\,Z_{<n}
  \right]
\right]\\
&\qquad =
\mathbb E\left[
  \mathbf 1_B(Z_{<n})
  \left(\prod_{k=2}^{\ell}
    P(X_{I_k}\in A_k\mid Z_{<n})
  \right)
  \mathbb E\left[
    \mathbf 1_{A_1}(X_{I_1})K_n(C\mid X_n,Z_{<n})
    \,\middle|\,Z_{<n}
  \right]
\right],
\end{aligned}
\end{equation}
where the last equality follows from~\eqref{eq:con-indep-withZ},
since $n\in I_1$ so that the factor
$\mathbf 1_{A_1}(X_{I_1})K_n(C\mid X_n,Z_{<n})$
can be seen as a measurable function applied to
$(X_{I_1},Z_{<n})$.

Using the almost-sure identity
$K_n(C\mid X_n,Z_{<n})
=\mathbb E[\mathbf 1_C(Z_n)\mid X,Z_{<n}]$,
we obtain
\begin{align*}
\mathbb E\left[
  \mathbf 1_{A_1}(X_{I_1})K_n(C\mid X_n,Z_{<n})
  \,\middle|\,Z_{<n}
\right]
&=
\mathbb E\left[
  \mathbb E\left[
    \mathbf 1_{A_1}(X_{I_1})\mathbf 1_C(Z_n)
    \,\middle|\,X,Z_{<n}
  \right]
  \,\middle|\,Z_{<n}
\right]\\
&=
\mathbb E\left[
  \mathbf 1_{A_1}(X_{I_1})\mathbf 1_C(Z_n)
  \,\middle|\,Z_{<n}
\right],
\end{align*}
where the last equality follows from the tower property.
Using this identity and applying the tower property again,
the expression in~\eqref{eq:conditional-factorization} equals
\begin{align*}
&\mathbb E\left[
  \mathbf 1_B(Z_{<n})
  \left(\prod_{k=2}^{\ell}
    P(X_{I_k}\in A_k\mid Z_{<n})
  \right)
  \mathbf 1_{A_1}(X_{I_1})
  \mathbf 1_C(Z_n)
\right]\\
&\quad =
\mathbb E\left[
  \left(\prod_{k=2}^{\ell}
    P(X_{I_k}\in A_k\mid Z_{<n})
  \right)
  P(X_{I_1}\in A_1\mid Z_{1:n})
  \mathbf 1_B(Z_{<n})\mathbf 1_C(Z_n)
\right],
\end{align*}
where the last line follows by conditioning on $Z_{1:n}$
inside the expectation.
This proves~\eqref{eq:partition-test-identity},
and hence~\eqref{eq:partition-one-block-update}.

\noindent\ref{item:step2-cond-indep}.
We now check that~\ref{item:step1-cond-indep} implies
that $X_{I_1},\dots,X_{I_\ell}$ are conditionally independent
given $Z_{1:n}$.
For each $k=2,\dots,\ell$, taking $A_j=\mathcal X^{I_j}$
for all $j\neq k$ in~\eqref{eq:partition-one-block-update} gives
\begin{equation}
\label{eq:partition-unchanged-blocks}
P(X_{I_k}\in A_k\mid Z_{1:n})
\ = \
P(X_{I_k}\in A_k\mid Z_{<n}),
\qquad P\text{-a.s.}
\end{equation}
Substituting~\eqref{eq:partition-unchanged-blocks}
into~\eqref{eq:partition-one-block-update}, we obtain
\[
P\left(
  \bigcap_{k=1}^{\ell}\{X_{I_k}\in A_k\}
  \,\middle|\,Z_{1:n}
\right)
\ = \
\prod_{k=1}^{\ell}P(X_{I_k}\in A_k\mid Z_{1:n}),
\qquad P\text{-a.s.}
\]
Since $\mathcal X^{I_1},\ldots,\mathcal X^{I_\ell}$ are standard
Borel spaces, this implies
\[
P^{(X_{I_1},\ldots,X_{I_\ell})\mid Z_{1:n}=z}
\ = \
\bigotimes_{k=1}^{\ell}P^{X_{I_k}\mid Z_{1:n}=z},
\qquad
\text{for }P^{Z_{1:n}}\text{-a.e. }z,
\]
which is the desired conditional independence given $Z_{1:n}$.
This completes the induction and proves
Lemma~\ref{lem:independent-oartition-private-condtioning}.

%%%%%%%

%%%%%

\subsection{Proof of Lemma~\ref{lem:independent-oartition-private-condtioning-Z}}

Let $K_{m:n}$ be the Markov kernel from 
$\mathcal X^{n-m+1}\times\mathcal Z_{<m}$ to $\mathcal Z_{m:n}$ obtained by composing
$K_m,\ldots,K_n$ sequentially, so that by assumption on $P$, we have, for every measurable $B\subseteq\mathcal Z_{m:n}$,
\begin{equation}
\label{eq:sequential-block-kernel}
P(Z_{m:n}\in B\mid X,Z_{<m})
=
K_{m:n}(B\mid X_{m:n},Z_{<m}),
\qquad P\text{-a.s.}
\end{equation}
Thus, for all measurable $A\subseteq\mathcal X^I$ and
$B\subseteq\mathcal Z_{m:n}$, conditioning on $(X,Z_{<m})$
and applying the tower property gives
\[
\begin{aligned}
P(X_I\in A,\ Z_{m:n}\in B\mid Z_{<m})
&=
\mathbb E\left[
  \mathbf1_A(X_I)\,
  K_{m:n}(B\mid X_{m:n},Z_{<m})
  \,\middle|\,Z_{<m}
\right]\\
&=
P(X_I\in A\mid Z_{<m})\,
\mathbb E\left[
  K_{m:n}(B\mid X_{m:n},Z_{<m})
  \,\middle|\,Z_{<m}
\right]\\
&=
P(X_I\in A\mid Z_{<m})\,
P(Z_{m:n}\in B\mid Z_{<m}),
\qquad P\text{-a.s.},
\end{aligned}
\]
where the second equality follows from the conditional independence
of $X_I$ and $X_{m:n}$ given $Z_{<m}$.
The last equality follows again from the tower property and~\eqref{eq:sequential-block-kernel}.

Since $\mathcal X^I$ and $\mathcal Z_{m:n}$ are standard Borel
spaces, this proves that $X_I$ and $Z_{m:n}$ are conditionally independent
given $Z_{<m}$, and concludes the proof of Lemma~\ref{lem:independent-oartition-private-condtioning-Z}.

%%%%%%%%%

\section{Standard facts on conditional distributions and KL divergence}
\label{appendix:KL-properties}

We collect standard notation and identities for kernels and KL divergence used throughout the proofs.

\subsection{Random-variable formulation}
\label{appendix-notations:random-variables}

The notation and properties recalled below follow~\cite{polyanskiy2025information}.

\textit{Disintegration.}
Let \(P^{X,Y}\) be a probability measure on
\(\mathcal X\times\mathcal Y\).
We denote its marginal distributions on \(\mathcal X\) and
\(\mathcal Y\) by \(P^X\) and \(P^Y\), respectively; that is,
\(P^X=P^{X,Y}(\cdot\times\mathcal Y)\) and
\(P^Y=P^{X,Y}(\mathcal X\times\cdot)\).
We further denote by \(P^{Y\mid X}\) a Markov kernel from
\(\mathcal X\) to \(\mathcal Y\) representing the conditional
distribution of \(Y\) given \(X\), meaning that
\[
P^{X,Y}(A\times B)
=
\int_A P^{Y\mid X}(B\mid x)\,P^X(dx)
\]
for all measurable sets \(A\subseteq\mathcal X\) and
\(B\subseteq\mathcal Y\).
We write this identity more succinctly as
\(P^{X,Y}=P^X\otimes P^{Y\mid X}\).
When \(\mathcal Y\) is standard Borel, such a Markov kernel exists and
is unique \(P^X\)-almost surely.

\smallskip 
%%%%%%%%%%

\textit{Standard properties of the KL divergence.}
Recall that the conditional KL divergence was defined in Section~\ref{sec:prop-general-KL-lag-h-only}.

\begin{lemma}
\label{lem:standard-properties-kl}
The statements below hold true, assuming that the conditional KL
divergence is well defined for the chain rule.
\begin{enumerate}[topsep=1pt,itemsep=1pt,label=(\roman*)]
    \item\label{item:chain-rule-va} \emph{Chain rule:}
    \[
    \D(P^{X,Y} \,\|\, Q^{X,Y})
    \ = \
    \D\!\left(P^{Y\mid X} \,\|\, Q^{Y\mid X} \mid P^X\right)
    +
    \D(P^X \,\|\, Q^X).
    \]

    \item\label{item:tensor-kl-va} \emph{Tensorization:}
    \[
    \D\!\left(
    \bigotimes_{j=1}^n P^{X_j}
    \,\middle\|\,
    \bigotimes_{j=1}^n Q^{X_j}
    \right)
    \ = \ 
    \sum_{j=1}^n
    \D(P^{X_j} \,\|\, Q^{X_j}).
    \]
\end{enumerate}
\end{lemma}

%%%%%%%%%%%
%%%%%%%%%%%

\subsection{Measure-kernel formulation}
\label{appendix-notations:measure-kernel}

\textit{Product of measures and kernels.}
If \(\mathcal X\) and \(\mathcal Z\) are measurable spaces, \(K\) is a Markov kernel from \(\mathcal X\) to \(\mathcal Z\), and \(P\) is a probability measure on \(\mathcal X\), we write \(P\otimes K\) for the probability measure on \(\mathcal X\times\mathcal Z\) defined by
\[
(P\otimes K)(C)
=
\int_{\mathcal X}\int_{\mathcal Z}
\mathbf 1_C(x,z)\,K(dz\mid x)\,P(dx),
\]
for every measurable set \(C\subseteq\mathcal X\times\mathcal Z\).
For products of measures and kernels, see, for instance,~\cite{kallenberg2021foundations}.

\smallskip 

\textit{Conditional KL divergences via kernels.} In
Section~\ref{sec:prop-general-KL-lag-h-only}, we defined the
conditional KL through the disintegrations of two joint
distributions. However, given two kernels $K_1$ and $K_2$ from
a measurable space $\mathcal X$ to a standard Borel space
$\mathcal Z$, and a probability measure $P$ defined on $\mathcal X$,
we can directly define the conditional KL divergence between $K_1$ and
$K_2$ with respect to $P$ as
\[
\D\!\left(
K_1
\,\middle\|\,
K_2
\,\middle|\,
P
\right)
\ := \
\int_{\mathcal X}
\D\!\left(
K_1(\cdot\mid x)
\,\middle\|\,
K_2(\cdot\mid x)
\right)
P(dx).
\]
Then the chain rule property~\ref{item:chain-rule-va} in Lemma~\ref{lem:standard-properties-kl} takes the following form.

\begin{lemma}[Chain rule via kernels]
\label{lem:standard-properties-kl-kernels}
Let \(P_1\) and \(P_2\) be probability measures on a measurable space
\(\mathcal X\), and let \(K_1\) and \(K_2\) be Markov kernels from
\(\mathcal X\) to a standard Borel space \(\mathcal Z\).
Then we have
    \[
    \D(P_1\otimes K_1\|P_2\otimes K_2)
    \ = \
    \D(P_1\|P_2)+\D(K_1\|K_2\mid P_1).
    \]
\end{lemma}

\paragraph{Auxiliary lemma.}
Let $P$ and $Q$ be probability measures on a measurable space
$\mathcal X$, with $P\ll Q$, and let $K$ be a Markov kernel
from $\mathcal X$ to a measurable space $\mathcal Z$.
Let
\(X:\mathcal X\times\mathcal Z\to\mathcal X\) and
\(Z:\mathcal X\times\mathcal Z\to\mathcal Z\) denote the canonical
coordinate maps, defined by
\[
X(x,z)=x
\qquad\text{and}\qquad
Z(x,z)=z,
\qquad (x,z)\in\mathcal X\times\mathcal Z.
\]
We denote by \(\mathbb Q\) the probability measure \(Q\otimes K\) on \(\mathcal X\times\mathcal Z\).

The following lemma establishes two likelihood-ratio identities and the data processing inequality for a Markov kernel defined between general
measurable spaces.
This lemma is proved in~\cite{issartel2026privacy}.

\begin{lemma}
\label{lem:contraction-key}
In the above setting, with $P\ll Q$, the following statements hold.
\begin{enumerate}[label=(\roman*), series=kl-contraction-ass]
    
\item\label{item:lem:contraction-key1}
We have \(P\otimes K\ll Q\otimes K\), and the Radon--Nikodym
derivative satisfies
\[
\frac{d(P\otimes K)}{d(Q\otimes K)}(X,Z)
\ = \
\frac{dP}{dQ}(X),
\qquad \mathbb Q\text{-a.s.}
\]

\item\label{item:lem:contraction-key2}
We have \(K\circ P\ll K\circ Q\), and the Radon--Nikodym derivative
satisfies
\[
\frac{d(K\circ P)}{d(K\circ Q)}(Z)
\ = \
\mathbb E_{\mathbb Q}\left[
\frac{dP}{dQ}(X)\,\middle|\,Z
\right],
\qquad \mathbb Q\text{-a.s.}
\]

\item\label{item:lem:contraction-key3}
We have
\(\D(K\circ P\|K\circ Q)
\ \le \
\D(P\|Q)\).

\end{enumerate}
\end{lemma}

Assertion~\ref{item:lem:contraction-key3} also holds when
$P\not\ll Q$, since $\D(P\|Q)=+\infty$.

%%%%%%%

\section{Proof of Proposition~\ref{prop:shared-latent-reduction}}
\label{sec:proof-reduction-general}

This appendix proves Proposition~\ref{prop:shared-latent-reduction}
by adapting the argument of
\cite[proof of Proposition~7]{issartel2026privacy}
to sequentially interactive mechanisms.
We use the measure-kernel notation introduced in
Appendix~\ref{appendix-notations:measure-kernel}.

%%%%%%
%%%%%%%%

\subsection{Auxiliary lemmas}

The proof of Proposition~\ref{prop:shared-latent-reduction} relies on the following two elementary lemmas.
The first shows that averaging over the same input distribution cannot increase the KL divergence.  

\begin{lemma}
\label{newlem-conditioning-shared-latent}
Let \(\nu\) be a probability measure on a measurable space \(\mathcal V\), and let
\(M_1\) and \(M_2\) be two Markov kernels from \(\mathcal V\) to a
standard Borel space \(\mathcal Z\). Then
\[
\D\!\left(
M_1\circ\nu
\,\middle\|\,
M_2\circ\nu
\right)
\ \leq \
\D\!\left(
M_1
\,\middle\|\,
M_2
\,\middle|\,
\nu
\right).
\]
\end{lemma}

\begin{proof}[Proof of Lemma~\ref{newlem-conditioning-shared-latent}]
If \(\D(M_1\|M_2\mid\nu)=+\infty\), the result is immediate.
We may therefore assume that
\(\D(M_1\|M_2\mid\nu)<+\infty\).
By
Lemma~\ref{lem:standard-properties-kl-kernels}
and since $\D(\nu\|\nu)=0$, this implies that
\(\D(\nu\otimes M_1\|\nu\otimes M_2)<+\infty\).

For \(i\in[2]\), the marginal on \(\mathcal Z\) of \(\nu\otimes M_i\) is \(M_i\circ\nu\).
Therefore,
\[
\D\!\left(
M_1\circ\nu
\,\middle\|\,
M_2\circ\nu
\right)
\ \leq \
\D\!\left(
\nu\otimes M_1
\,\middle\|\,
\nu\otimes M_2
\right)
\ = \
\D(\nu\|\nu)
+
\D\!\left(
M_1
\,\middle\|\,
M_2
\,\middle|\,
\nu
\right)
\ = \
\D\!\left(
M_1
\,\middle\|\,
M_2
\,\middle|\,
\nu
\right).
\]
The inequality follows from the data processing inequality in
Assertion~\ref{item:lem:contraction-key3} of
Lemma~\ref{lem:contraction-key}, applied to the deterministic
projection kernel from \(\mathcal V\times\mathcal Z\) onto
\(\mathcal Z\). 
The first equality follows from the chain rule in
Lemma~\ref{lem:standard-properties-kl-kernels}.
\end{proof}

%%%%%%%%%
\medskip 
%%%%%

The second lemma shows that composing the input of an \(\alpha\)-LDP
kernel with a measurable function preserves the \(\alpha\)-LDP
property. Here and below, the variables \(z_{1:(i-1)}\) are omitted when \(i=1\).

\begin{lemma}
\label{newlem-induced-private-mechanism}
Let \(\mathcal U,\mathcal V,\mathcal X,\mathcal Z\) be measurable
spaces, let \(g:\mathcal U\times\mathcal V\to\mathcal X\) be
a measurable function, and let \(K\) be a Markov kernel from \(\mathcal X\) to
\(\mathcal Z\). For every \(v\in\mathcal V\), define $K_g^{(v)}$ by
\begin{equation}
\label{def-kernel_f}
K_g^{(v)}(A\mid u)\ :=\ K(A\mid g(u,v)),
\qquad \qquad 
u\in\mathcal U,\ A\subseteq\mathcal Z \text{ measurable}.
\end{equation}
Let $\alpha>0$. If \(K\in\mathcal M_\alpha(\mathcal X)\), then
\[
K_g^{(v)}
\in
\mathcal M_\alpha(\mathcal U)
\quad\text{for all} \quad 
v\in\mathcal V.
\]

More generally, assume that \(\mathcal U=\mathcal U_1\times\cdots\times\mathcal U_N\),
\(\mathcal X=\mathcal X_1\times\cdots\times\mathcal X_N\),
\(\mathcal Z=\mathcal Z_1\times\cdots\times\mathcal Z_N\),
and
\[
g(u,v)
=
\bigl(
g_1(u_1,v),\ldots,g_N(u_N,v)
\bigr),
\qquad \qquad 
u=(u_1,\ldots,u_N)\in\mathcal U,\ v\in\mathcal V,
\]
where each
\(g_i:\mathcal U_i\times\mathcal V\to\mathcal X_i\) is measurable.
Let \(K_{1:N}=(K_1,\ldots,K_N)\), where each \(K_i\) is a Markov
kernel from
\(\mathcal X_i\times\mathcal Z_1\times\cdots\times\mathcal Z_{i-1}\)
to \(\mathcal Z_i\).
For every \(v\in\mathcal V\) and \(i\in[N]\), define \(K_{g,i}^{(v)}\) by
\[
K_{g,i}^{(v)}(A_i\mid u_i,z_{1:(i-1)})
\ := \
K_i(A_i\mid g_i(u_i,v),z_{1:(i-1)}),
\]
for \(u_i\in\mathcal U_i\), and
\(z_{1:(i-1)}\in
\mathcal Z_1\times\cdots\times\mathcal Z_{i-1}\), and measurable
\(A_i\subseteq\mathcal Z_i\). Set 
\(K_{g,1:N}^{(v)}
 := 
\bigl(
K_{g,1}^{(v)},\ldots,K_{g,N}^{(v)}
\bigr)\).
If
\(K_{1:N}\in \mathcal M_{\alpha,\mathrm{int}}^N(\mathcal X)\),
then 
\[
K_{g,1:N}^{(v)}
\in
\mathcal M_{\alpha,\mathrm{int}}^N(\mathcal U)
\quad\text{for all} \quad 
v\in\mathcal V.
\]
\end{lemma}

\begin{proof}[Proof of Lemma~\ref{newlem-induced-private-mechanism}]
Fix \(v\in\mathcal V\).
Since \(u\mapsto g(u,v)\) is measurable,
\(K_g^{(v)}\) is a Markov kernel from
\(\mathcal U\) to \(\mathcal Z\).
Moreover, for all \(u,\tilde u\in\mathcal U\) and all measurable
\(A\subseteq\mathcal Z\),
\[
K_g^{(v)}(A\mid u)
\ = \
K(A\mid g(u,v))
\ \leq \
e^\alpha K(A\mid g(\tilde u,v))
\ = \
e^\alpha K_g^{(v)}(A\mid\tilde u),
\]
because \(K\) is \(\alpha\)-locally differentially private.
Hence
\(K_g^{(v)}\in\mathcal M_\alpha(\mathcal U)\).

For the \(N\)-coordinate case, fix \(i\in[N]\) and
\(z_{1:(i-1)}\).
Since
\(K_i(\cdot\mid\,\cdot\,,z_{1:(i-1)})
\in\mathcal M_\alpha(\mathcal X_i)\),
applying the preceding argument to this kernel and \(g_i\) yields
\[
K_{g,i}^{(v)}(\cdot\mid\,\cdot\,,z_{1:(i-1)})
\in\mathcal M_\alpha(\mathcal U_i).
\]
Since this holds for every \(i\in[N]\) and every
\(z_{1:(i-1)}\), we obtain
\(K_{g,1:N}^{(v)}
\in\mathcal M_{\alpha,\mathrm{int}}^N(\mathcal U)\).
\end{proof}

%%%%%%%%
%\medskip
%%%%%%%%

\subsection{Main proof}

We now combine the two lemmas above.

\begin{proof}[Proof of Proposition~\ref{prop:shared-latent-reduction}]
Fix $\alpha>0$ and
$K_{1:N}\in\mathcal M_{\alpha,\mathrm{int}}^N(\mathcal X)$.
Let $\mathcal Z=\mathcal Z_1\times\cdots\times\mathcal Z_N$
be its output space, and let $K_{g,1:N}^{(v)}$ be the mechanism
defined in Lemma~\ref{newlem-induced-private-mechanism}.
Here, $K_{1:N}(A\mid x)$ denotes the probability that
$Z_{1:N}\in A$ when the mechanism is applied to the input vector $x$.
Thus, for every fixed $v$, we have
\[
K_{g,1:N}^{(v)}(A\mid u)
\ =\
K_{1:N}(A\mid g(u,v)).
\]
Define $M_P$ and $M_Q$ from $\mathcal V$ to $\mathcal Z$ by
\[
M_P(\cdot\mid v)
\ :=\
K_{g,1:N}^{(v)}\circ P^U,
\qquad
M_Q(\cdot\mid v)
\ :=\
K_{g,1:N}^{(v)}\circ Q^U.
\]
These are Markov kernels.
Indeed, for every measurable $A\subseteq\mathcal Z$,
\[
M_P(A\mid v)
\ =\
\int_{\mathcal U}K_{1:N}(A\mid g(u,v))\,P^U(du).
\]
The integrand is jointly measurable in $(u,v)$, so integration
with respect to $P^U$ gives a measurable function of $v$ (by Tonelli's theorem).
The same argument applies to $M_Q$.

For every measurable \(A\subseteq\mathcal Z\), the identity
\(P^{U,V}=P^U\otimes P^V\) gives
\[
\begin{aligned}
\left(K_{1:N}\circ P^{g(U,V)}\right)(A)
&=\int_{\mathcal U\times\mathcal V}
K_{1:N}(A\mid g(u,v))\,P^U(du)\,P^V(dv)\\
&=\int_{\mathcal V}M_P(A\mid v)\,P^V(dv)
=\left(M_P\circ P^V\right)(A).
\end{aligned}
\]
Similarly, $Q^{U,V}=Q^U\otimes P^V$ gives
$K_{1:N}\circ Q^{g(U,V)}=M_Q\circ P^V$.

Lemma~\ref{newlem-conditioning-shared-latent}, applied with
$\nu=P^V$, therefore gives
\[
\begin{aligned}
\D\!\left(K_{1:N}\circ P^{g(U,V)}
\,\middle\|\,K_{1:N}\circ Q^{g(U,V)}\right)
&\leq \D(M_P\|M_Q\mid P^V)\\
&=\int_{\mathcal V}
\D\!\left(K_{g,1:N}^{(v)}\circ P^U
\,\middle\|\,K_{g,1:N}^{(v)}\circ Q^U\right)\,P^V(dv).
\end{aligned}
\]
By Lemma~\ref{newlem-induced-private-mechanism},
$K_{g,1:N}^{(v)}\in\mathcal M_{\alpha,\mathrm{int}}^N(\mathcal U)$
for every $v\in\mathcal V$.
Consequently,
\[
\D\!\left(K_{1:N}\circ P^{g(U,V)}
\,\middle\|\,K_{1:N}\circ Q^{g(U,V)}\right)
\ \leq\
\sup_{\widetilde K_{1:N}\in\mathcal M_{\alpha,\mathrm{int}}^N(\mathcal U)}
\D\!\left(\widetilde K_{1:N}\circ P^U
\,\middle\|\,\widetilde K_{1:N}\circ Q^U\right).
\]
Taking the supremum over
$K_{1:N}\in\mathcal M_{\alpha,\mathrm{int}}^N(\mathcal X)$
proves the proposition.
\end{proof}

%%%%%%%%

\section{Proof of Lemma~\ref{lem:general-contraction-with-contiionning}}
\label{proof-general-condiotional-contraction}

We adapt the argument of~\cite[Lemma~4]{issartel2026privacy}
to allow the kernel to depend on a conditioning variable $Y$.
By the disintegration result recalled in Appendix~\ref{appendix-notations:random-variables}, since \(\mathcal X\) and \(\mathcal Z\) are standard Borel spaces, there
exist regular versions (\textit{i.e.} Markov kernels)
\(P_\pm^{X\mid Y}\) and \(P_\pm^{Z\mid Y}\) of the conditional
distributions of \(X\) given \(Y\) and of \(Z\) given \(Y\) under
\(P_\pm\), respectively; these kernels are unique \(P_\pm^Y\)-almost surely.  
Writing \(\mathbb E_\pm\) for expectation under \(P_\pm\),
the disintegration formula gives, for every nonnegative measurable
function \(\varphi:\mathcal X\times\mathcal Y\to[0,\infty]\),
\begin{equation}
\label{desintegration}
\mathbb E_\pm\!\left[\varphi(X,Y)\right]
\ = \
\int_{\mathcal Y}\pa{\int_{\mathcal X}
\varphi(x,y)\,
P_\pm^{X\mid Y=y}(dx)}\,P_\pm^Y(dy).
\end{equation}

Let \(A\subseteq\mathcal Z\) and \(B\subseteq\mathcal Y\) be measurable.
We have
\begin{align*}
\int_B
\left(K^{(y)}\circ P_\pm^{X\mid Y=y}\right)(A)\,P_\pm^Y(dy)
&\ = \
\int_B \left(\int_{\mathcal X}
K(A\mid x,y)\,P_\pm^{X\mid Y=y}(dx)\right)P_\pm^Y(dy) \\
&\ = \
\mathbb E_\pm\!\left[
\mathbf 1_{\{Y\in B\}}K(A\mid X,Y)
\right] \\
&\ = \
\mathbb E_\pm\!\left[
\mathbf 1_{\{Y\in B\}}
P_\pm(Z\in A\mid X,Y)
\right] \\
&\ = \
P_\pm(Z\in A,Y\in B),
\end{align*}
where the first equality follows from the definition of kernel composition, the second from~\eqref{desintegration} applied to
\(\varphi(x,y)=\mathbf 1_B(y)K(A\mid x,y)\), 
the third from the assumption on the conditional distribution of \(Z\) given \((X,Y)\), and the last from the tower property.
The obtained equality shows that
\(y\mapsto K^{(y)}\circ P_\pm^{X\mid Y=y}\) satisfies the
disintegration identity for the conditional distribution of \(Z\)
given \(Y\) under \(P_\pm\); hence this kernel is a version of that
conditional distribution.
By uniqueness of this representation,
\begin{equation}
\label{eq:condtional-ditrib:Z-Y}
P_\pm^{Z\mid Y=y}
\ = \
K^{(y)}\circ P_\pm^{X\mid Y=y}
\quad\text{for}\quad
P_\pm^Y\text{-almost every }y.
\end{equation}

For each \(y\in\mathcal Y\) satisfying the equalities
in~\eqref{eq:condtional-ditrib:Z-Y}, setting
\(\mu_\pm^y:=P_\pm^{X\mid Y=y}\), and using the
\(\beta\)-contraction property of \(K^{(y)}\) yields
\[
\D\!\left(
P_+^{Z\mid Y=y}
\,\middle\|\,
P_-^{Z\mid Y=y}
\right)
\ = \
\D\!\left(
K^{(y)}\circ\mu_+^y
\,\middle\|\,
K^{(y)}\circ\mu_-^y
\right)
\ \le \
\beta\,
\D\!\left(
\mu_+^y
\,\middle\|\,
\mu_-^y
\right)
\ = \
\beta\,
\D\!\left(
P_+^{X\mid Y=y}
\,\middle\|\,
P_-^{X\mid Y=y}
\right).
\]
Since \(P_+^Y\ll P_-^Y\), the identity
in~\eqref{eq:condtional-ditrib:Z-Y} for \(P_-^{Z\mid Y=y}\), which
holds \(P_-^Y\)-almost surely, also holds \(P_+^Y\)-almost surely.
Consequently, the identities for \(P_+^{Z\mid Y=y}\) and
\(P_-^{Z\mid Y=y}\) in~\eqref{eq:condtional-ditrib:Z-Y} hold
simultaneously for \(P_+^Y\)-almost every \(y\).
Hence, we can integrate the previous inequality with respect to
\(P_+^Y\), which gives
\[
\D\!\left(
P_+^{Z\mid Y}
\,\middle\|\,
P_-^{Z\mid Y}
\,\middle|\,
P_+^Y
\right)
\ \le \
\beta\,
\D\!\left(
P_+^{X\mid Y}
\,\middle\|\,
P_-^{X\mid Y}
\,\middle|\,
P_+^Y
\right).
\]
This concludes the proof of
Lemma~\ref{lem:general-contraction-with-contiionning}.

%%%%%

\section{Additional Experiments}
\label{appendix:additional-experiments}

\begin{figure}[h!]
    \centering
    \begin{subfigure}{0.35\textwidth}
        \centering
        \includegraphics[width=\textwidth]{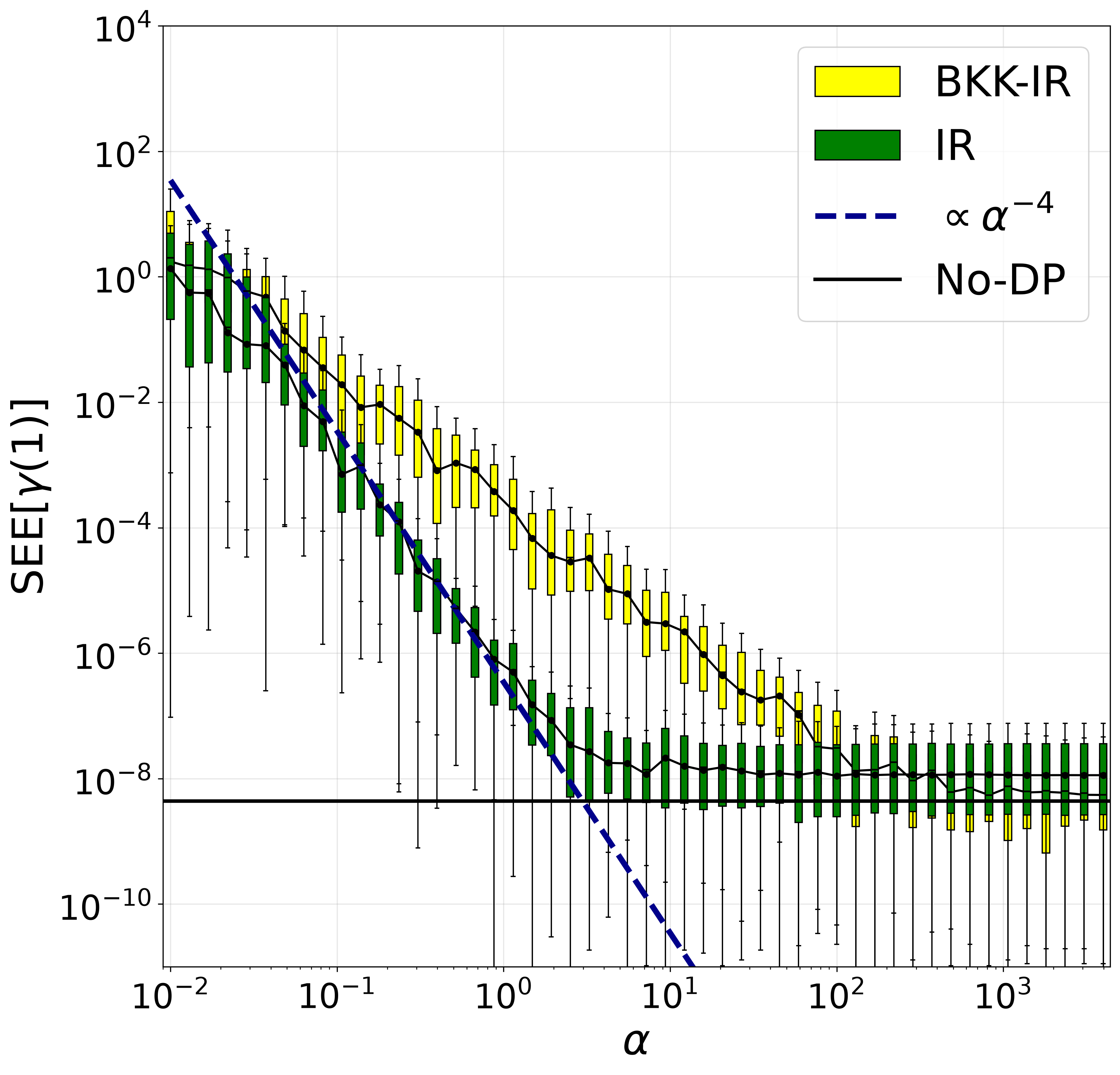}
    \end{subfigure}
    \hspace{0.03\textwidth}
    \begin{subfigure}{0.35\textwidth}
        \centering
        \includegraphics[width=\textwidth]{figures/sigma_2_BKKIR_1.png}
    \end{subfigure}

    \vspace{0.25cm}

    \begin{subfigure}{0.35\textwidth}
        \centering
        \includegraphics[width=\textwidth]{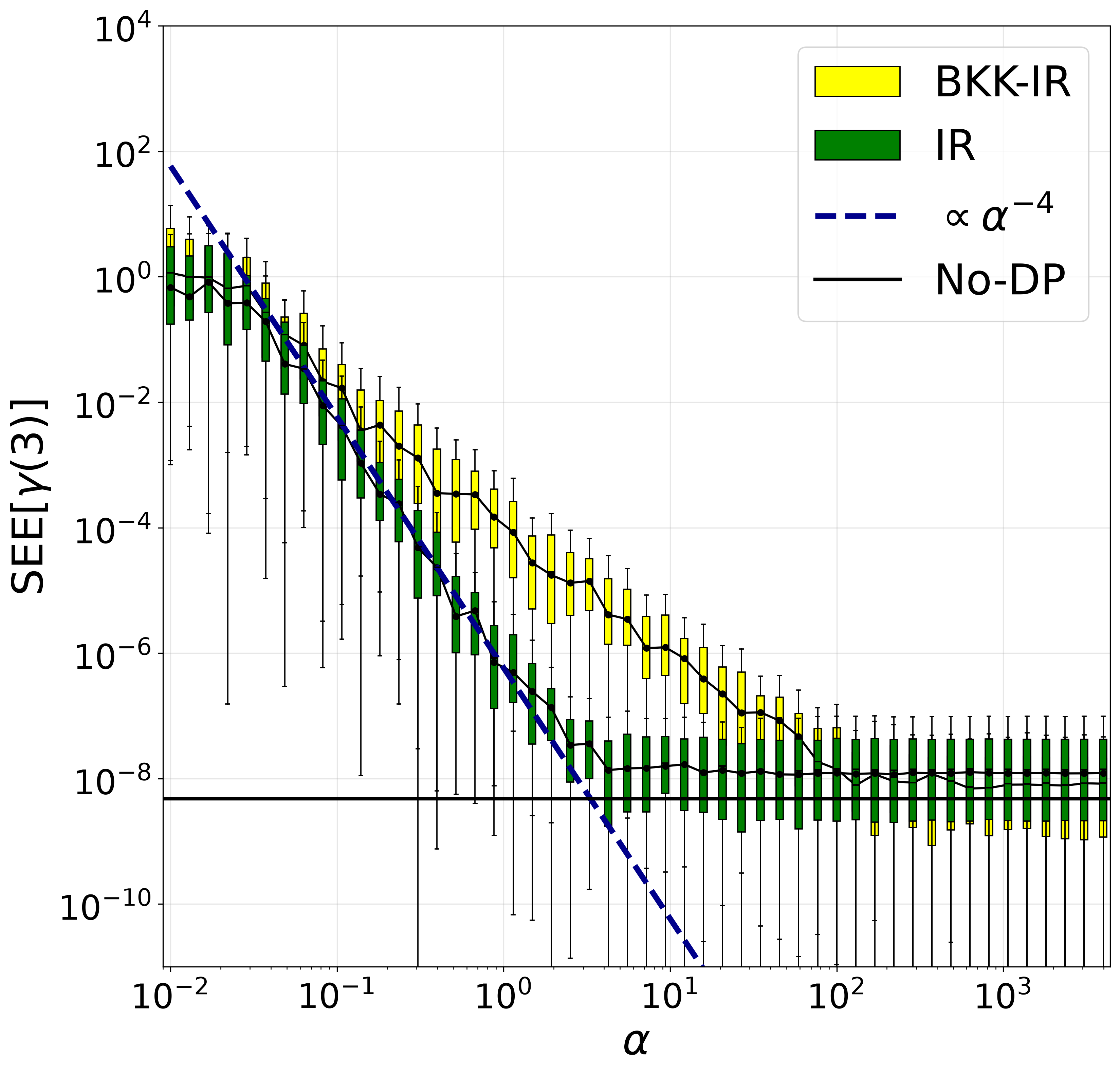}
    \end{subfigure}
    \hspace{0.03\textwidth}
    \begin{subfigure}{0.35\textwidth}
        \centering
        \includegraphics[width=\textwidth]{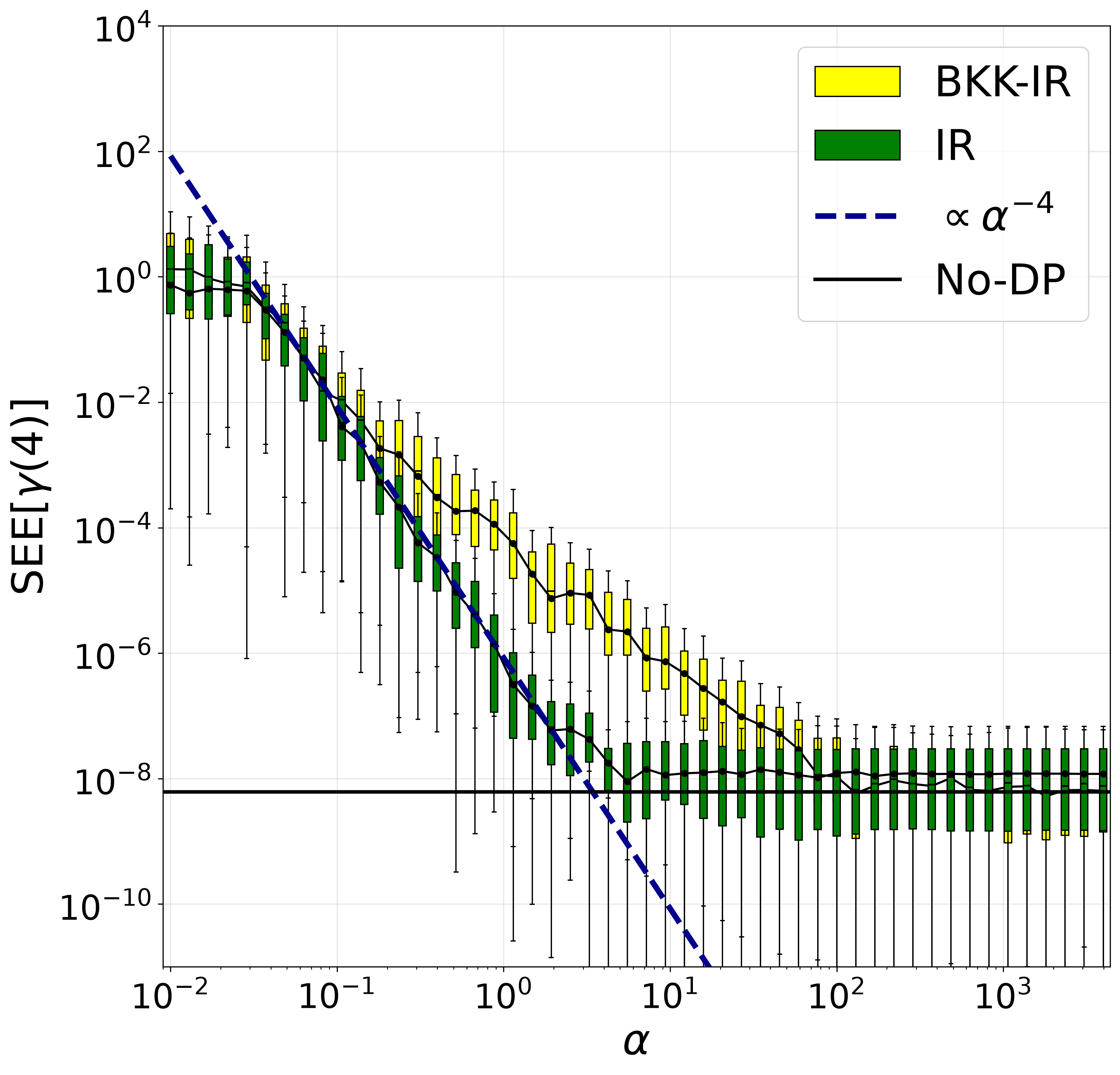}
    \end{subfigure}
\caption{Autocovariance estimation with IR and BKK-IR for lags
$h=1,2,3,4$, from left to right and top to bottom.
%\ya{Tim: p-e ajouter le choix de N et de MC 64?}
}
\label{fig:sigma_BKKIR}
\end{figure}

Additional comparisons between the BKK-IR and IR estimators are detailed in Figure~\ref{fig:sigma_BKKIR} at different lags $h$.

Figure~\ref{fig:additional-experiments} below presents the computed squared estimation errors for autocovariance lags  $h=0,\ldots,4$. The observed results are consistent with the previous analysis in Section~\ref{sec-numerics}.
\begin{figure}[htbp]
    \centering

    % Lag 0
    \includegraphics[width=0.26\textwidth]{figures/IR_BKK_sigma_0_1.png}
    \hfill
    \includegraphics[width=0.26\textwidth]{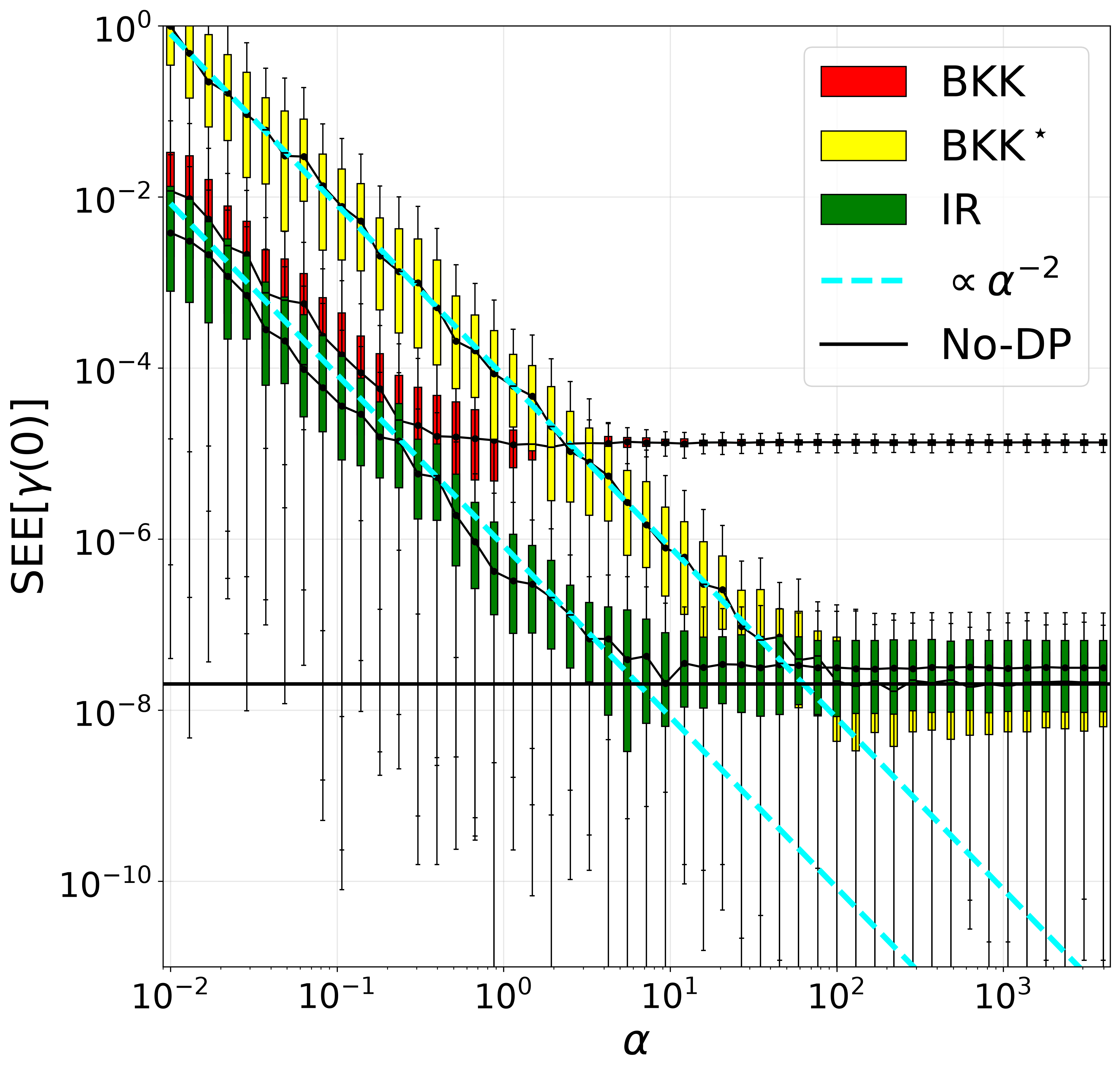}
    \hfill
    \includegraphics[width=0.26\textwidth]{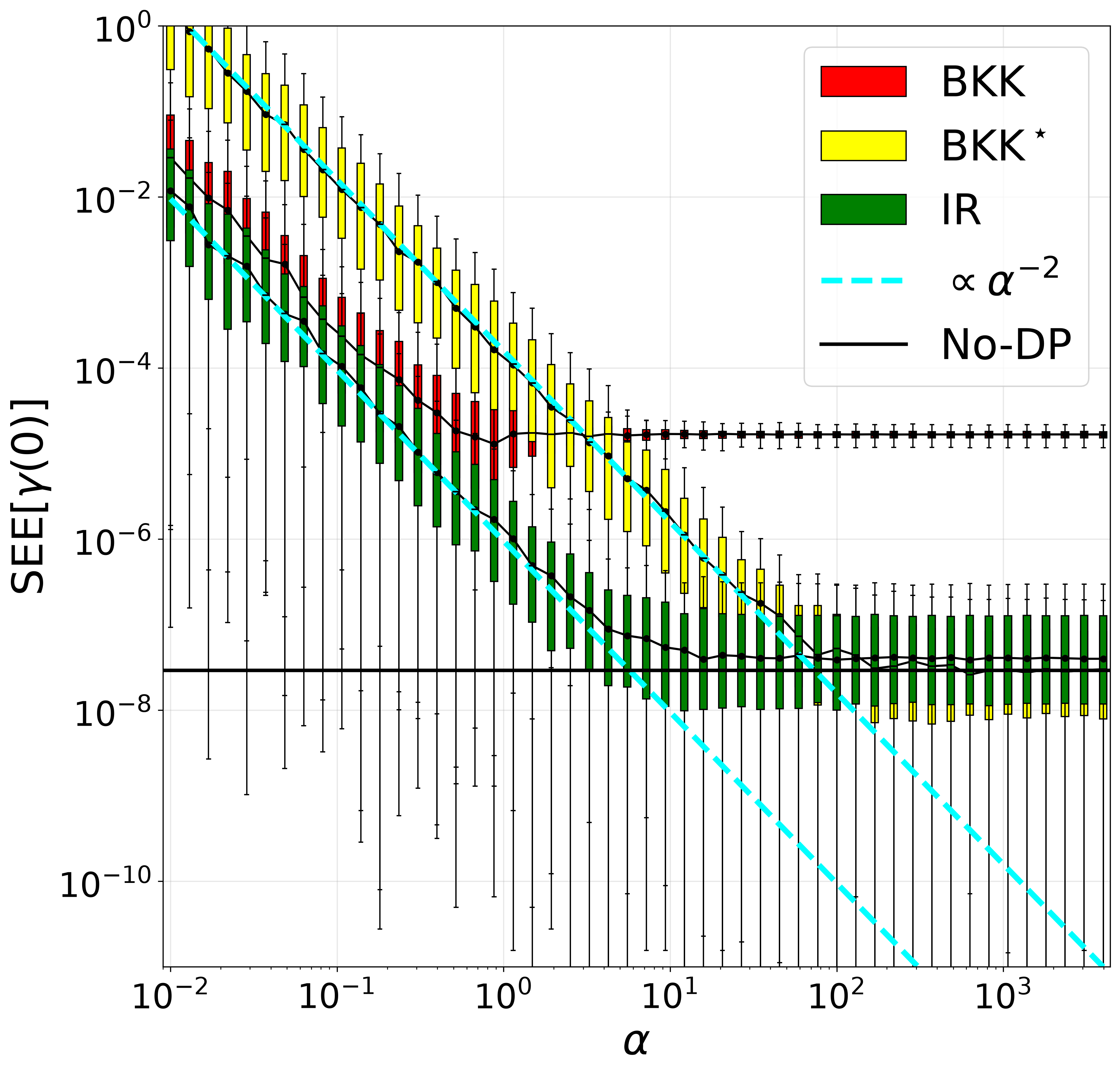}

    % Lag 1
    \includegraphics[width=0.26\textwidth]{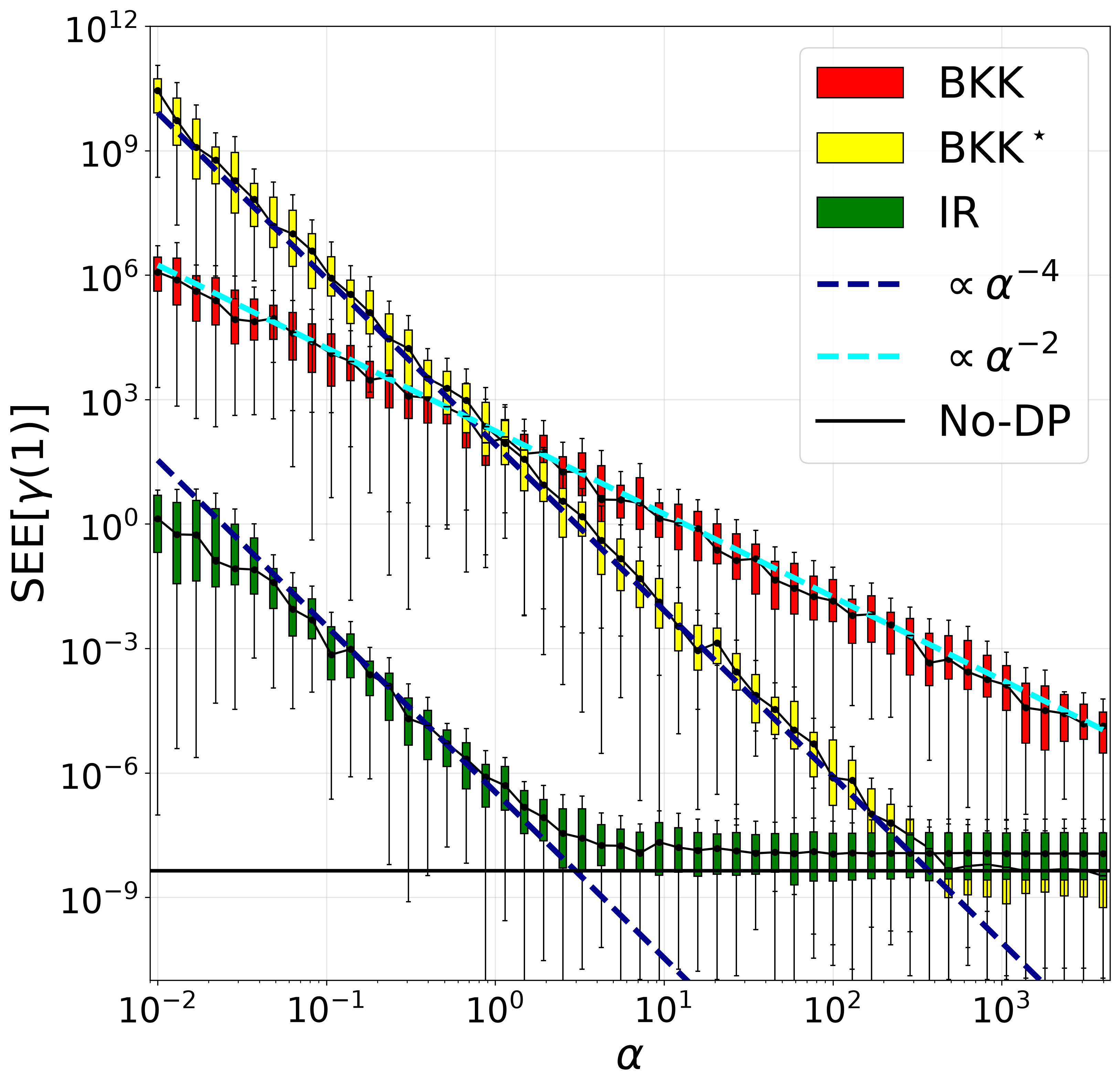}
    \hfill
    \includegraphics[width=0.26\textwidth]{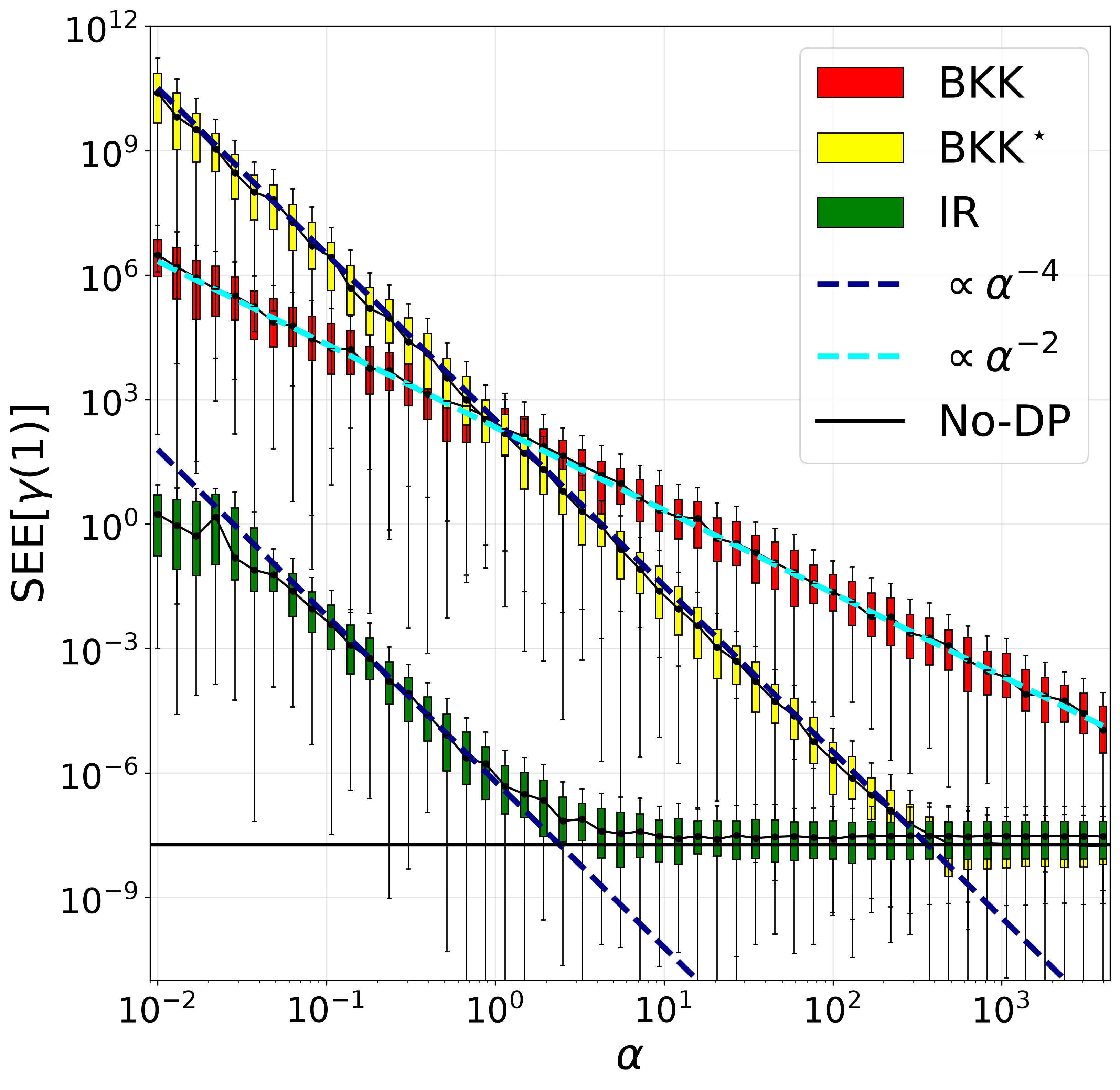}
    \hfill
    \includegraphics[width=0.26\textwidth]{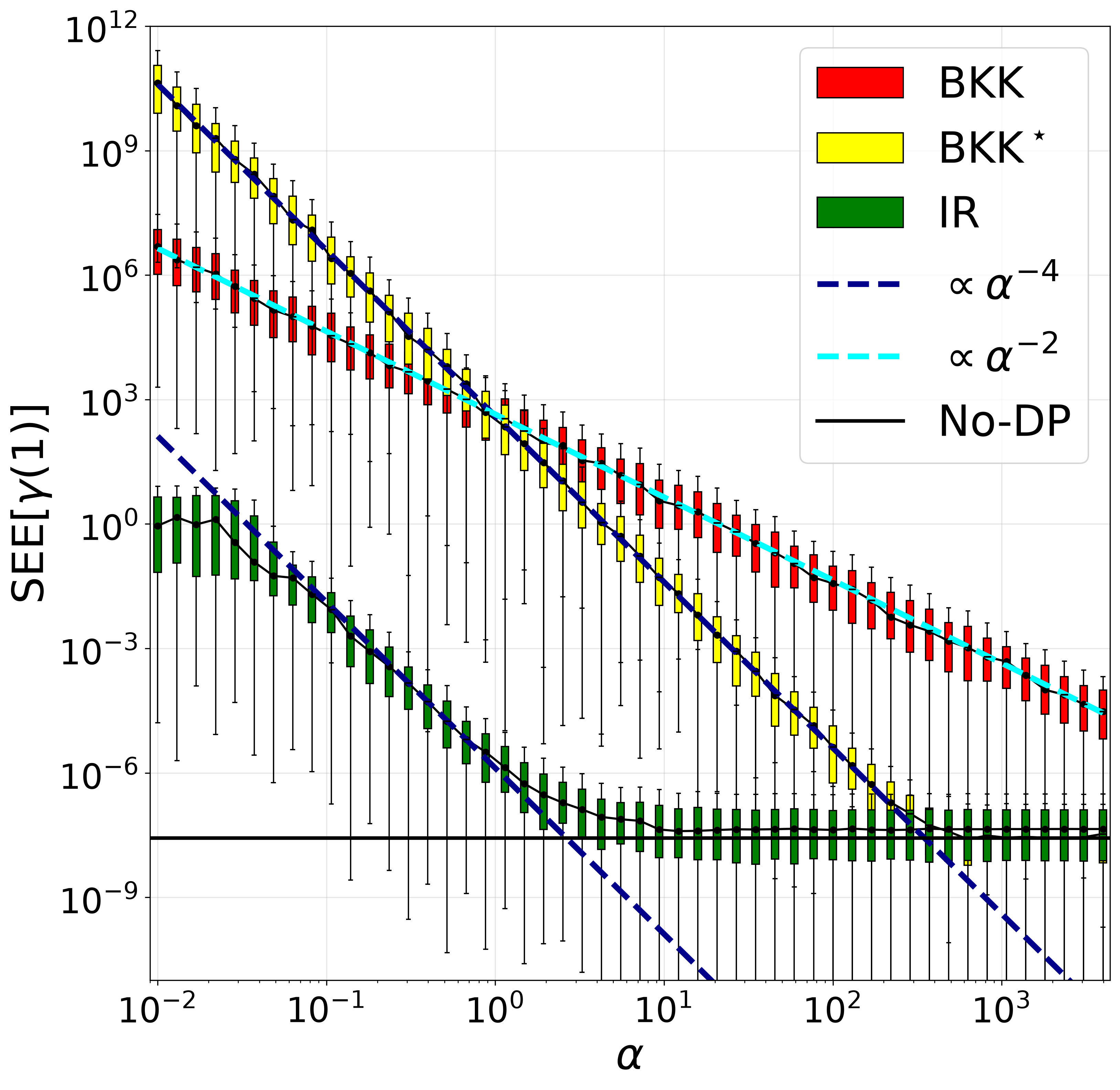}

    % Lag 2
    \includegraphics[width=0.26\textwidth]{figures/IR_BKK_sigma_2_1.png}
    \hfill
    \includegraphics[width=0.26\textwidth]{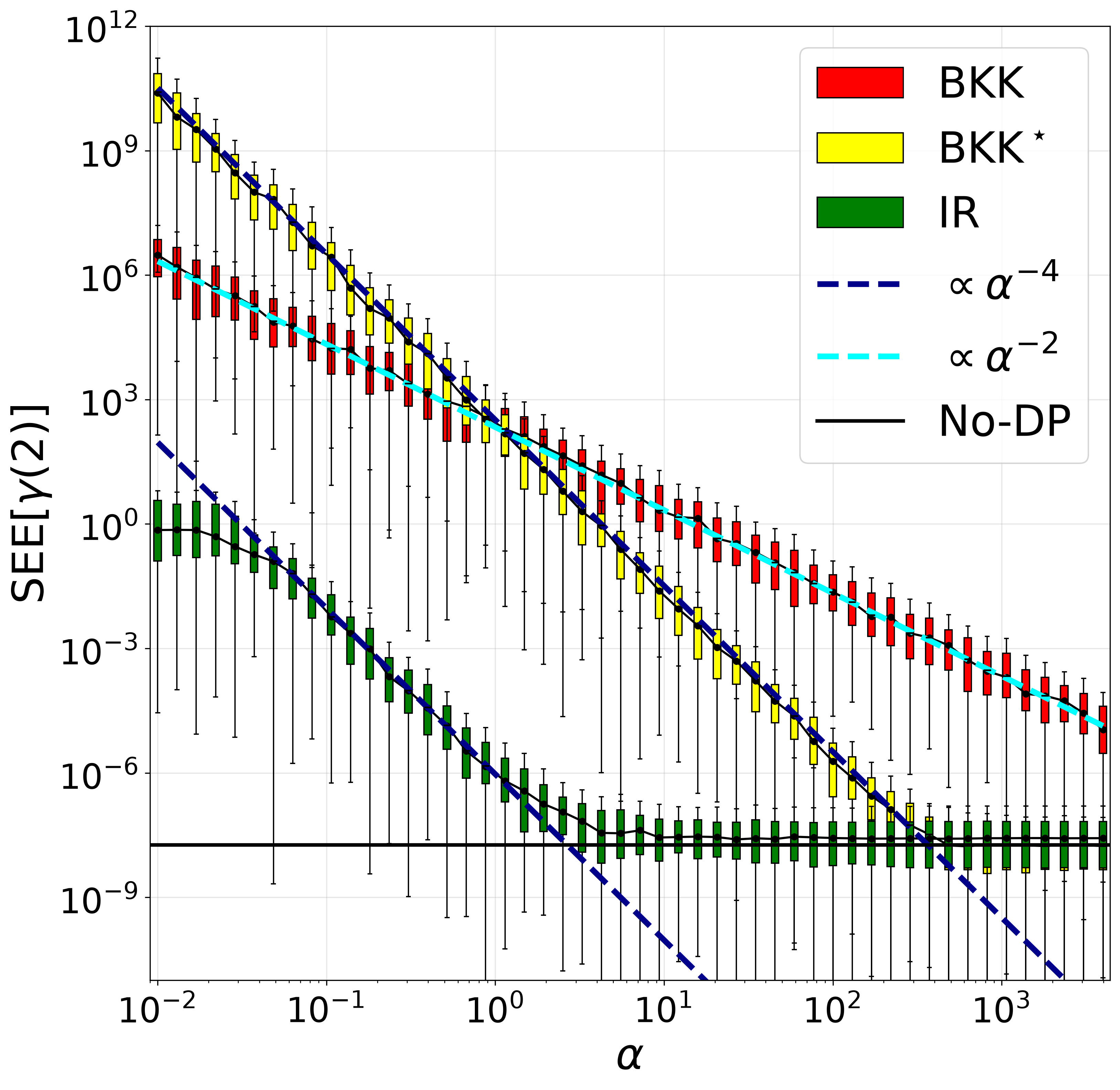}
    \hfill
    \includegraphics[width=0.26\textwidth]{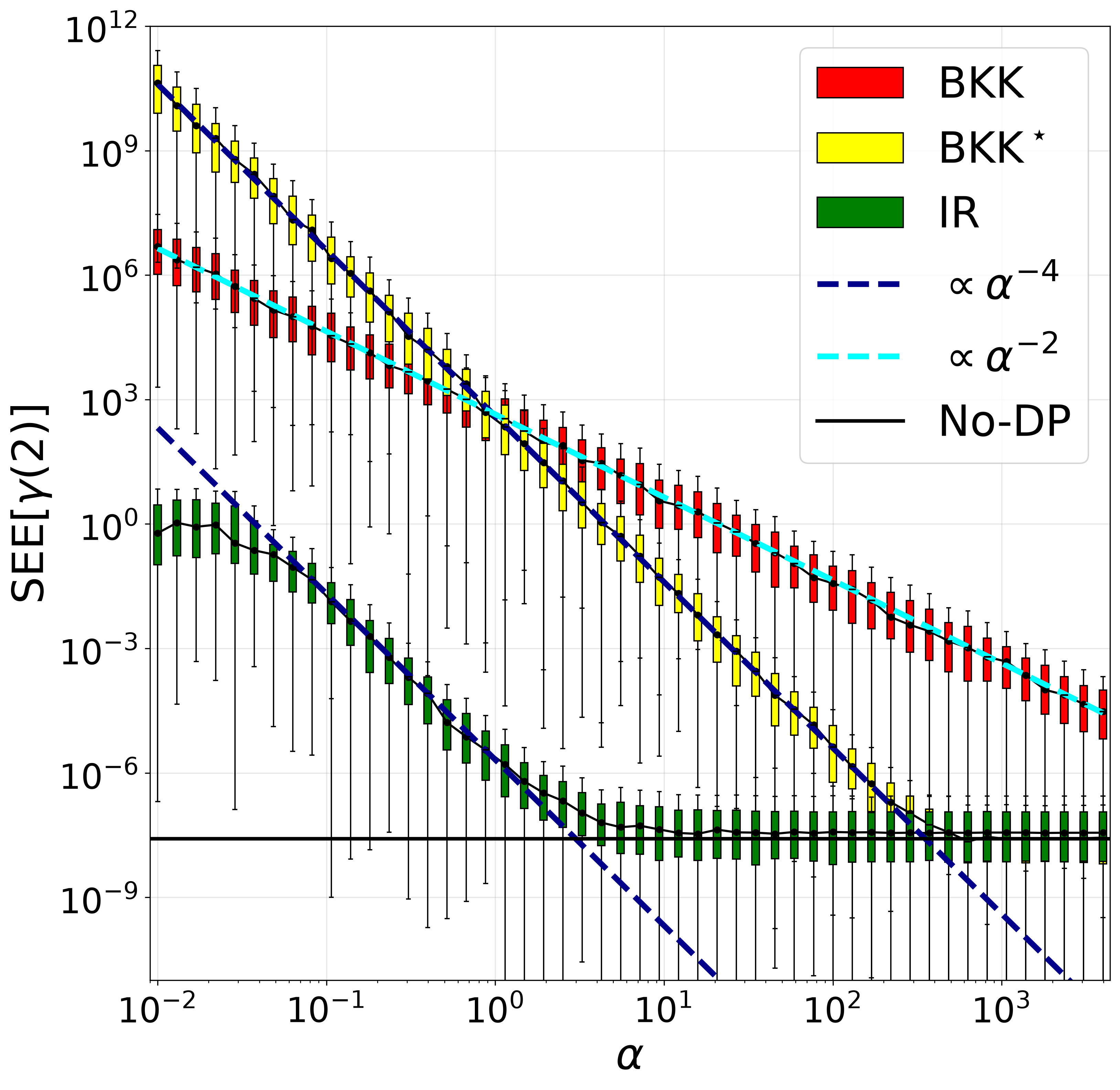}

    % Lag 3
    \includegraphics[width=0.26\textwidth]{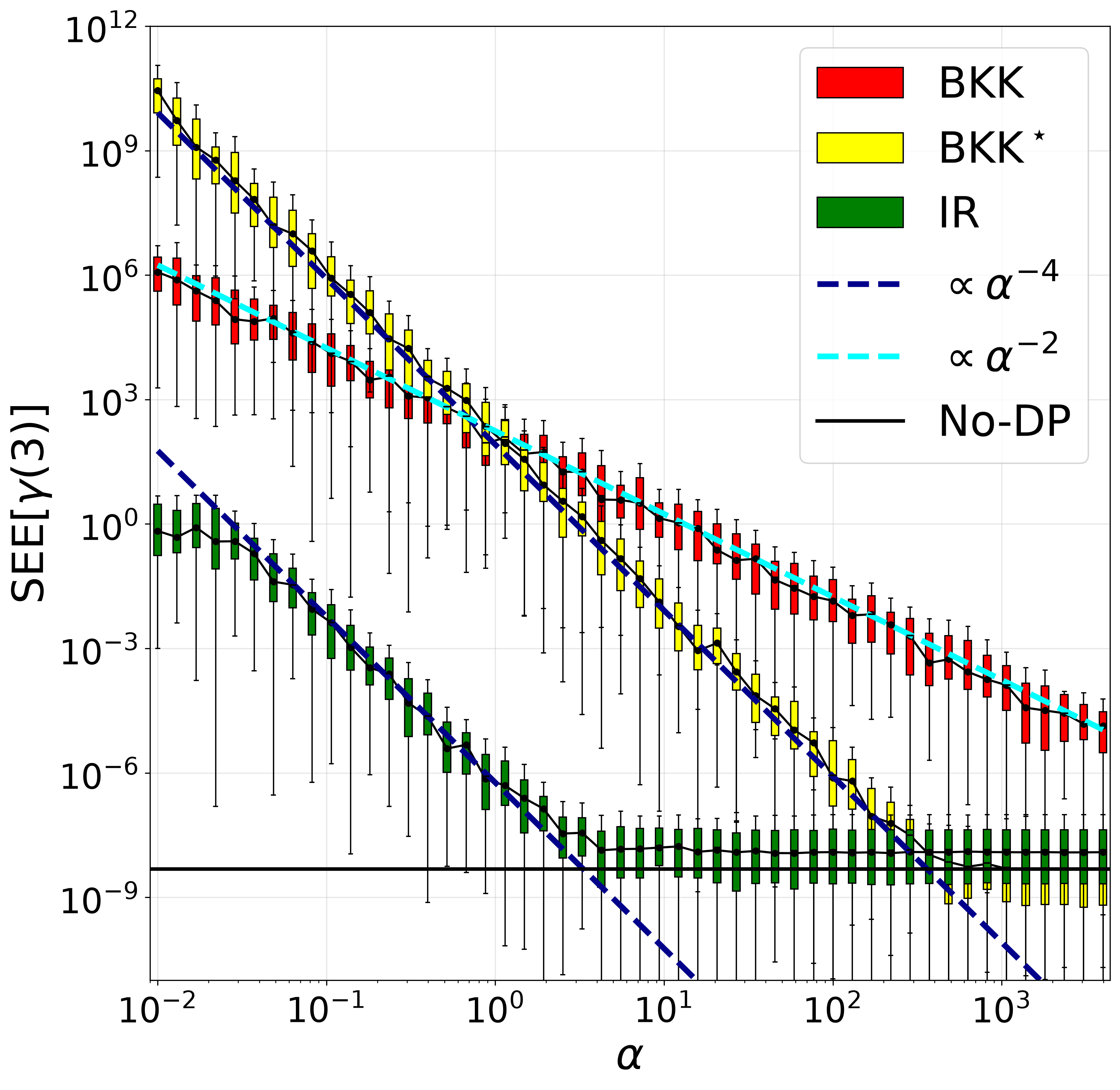}
    \hfill
    \includegraphics[width=0.26\textwidth]{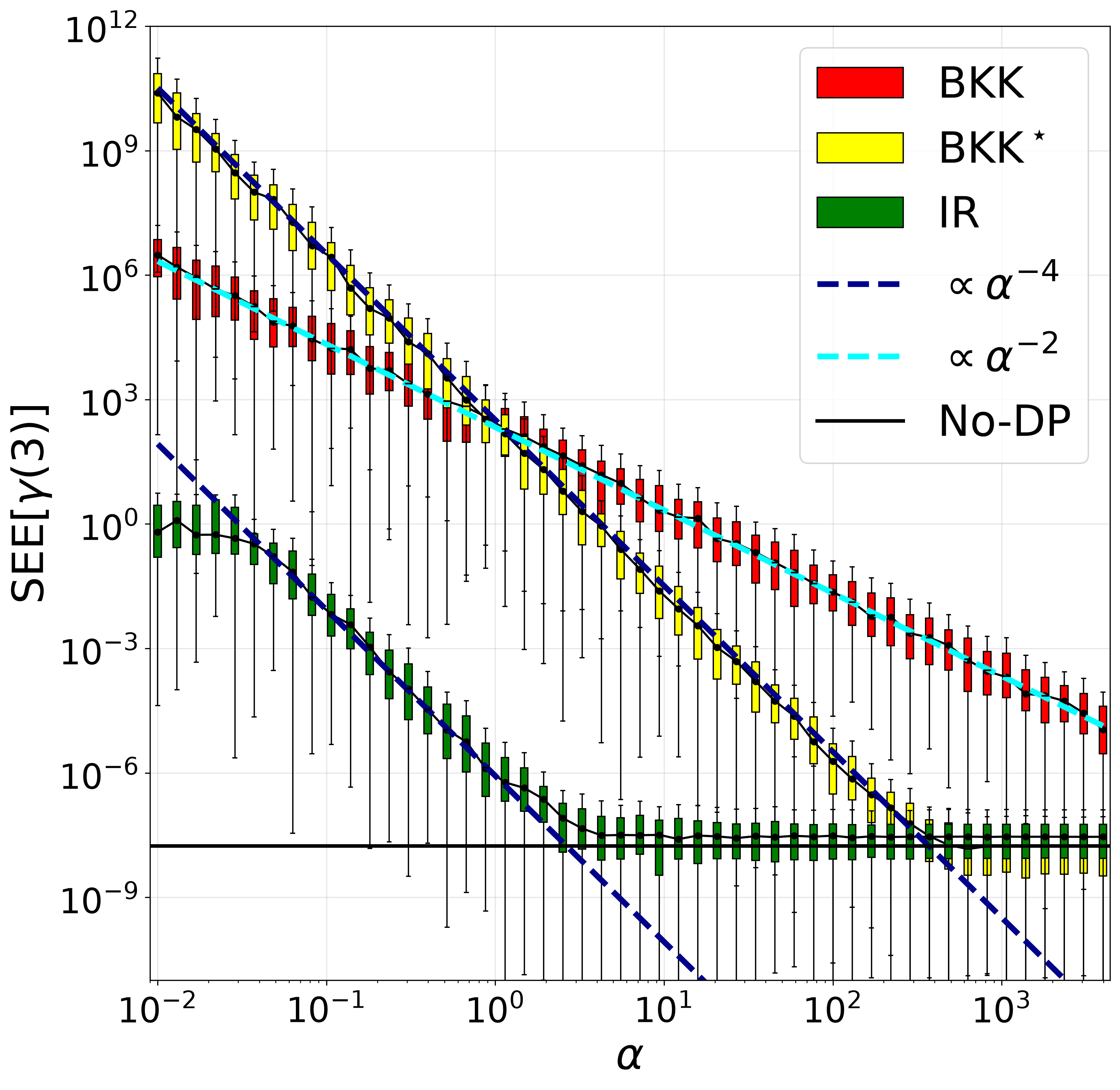}
    \hfill
    \includegraphics[width=0.26\textwidth]{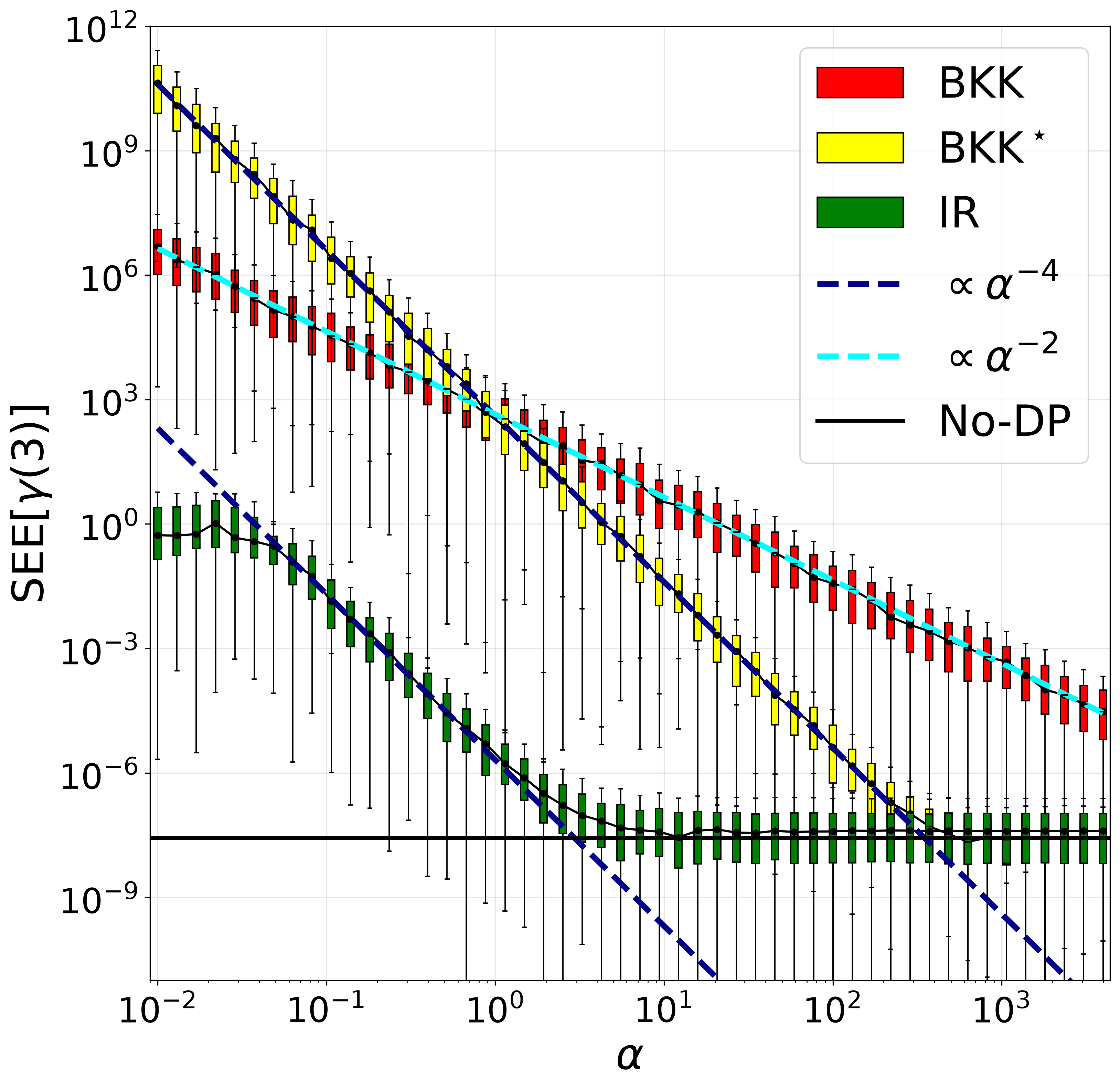}

    % Lag 4
    \includegraphics[width=0.26\textwidth]{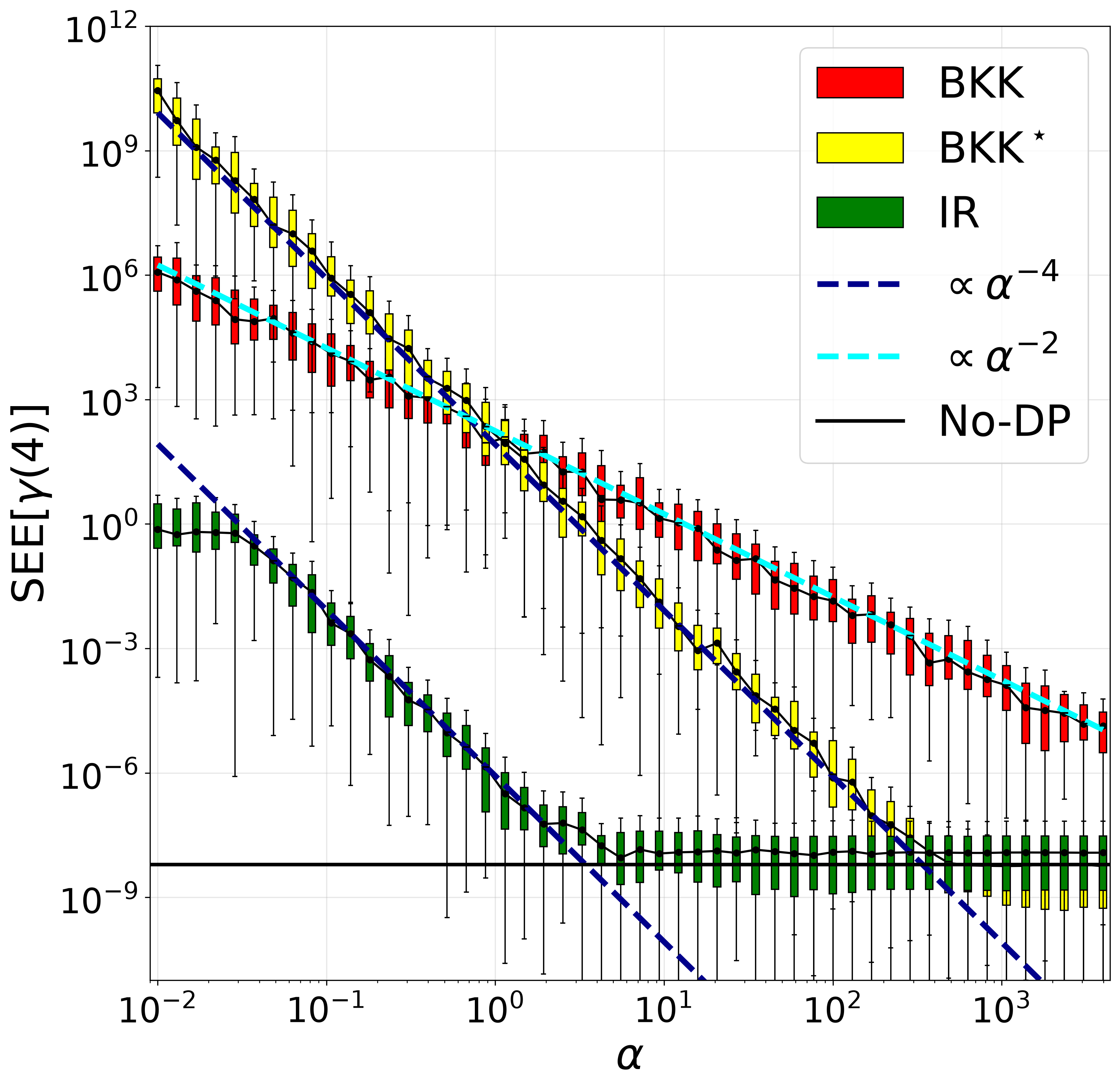}
    \hfill
    \includegraphics[width=0.26\textwidth]{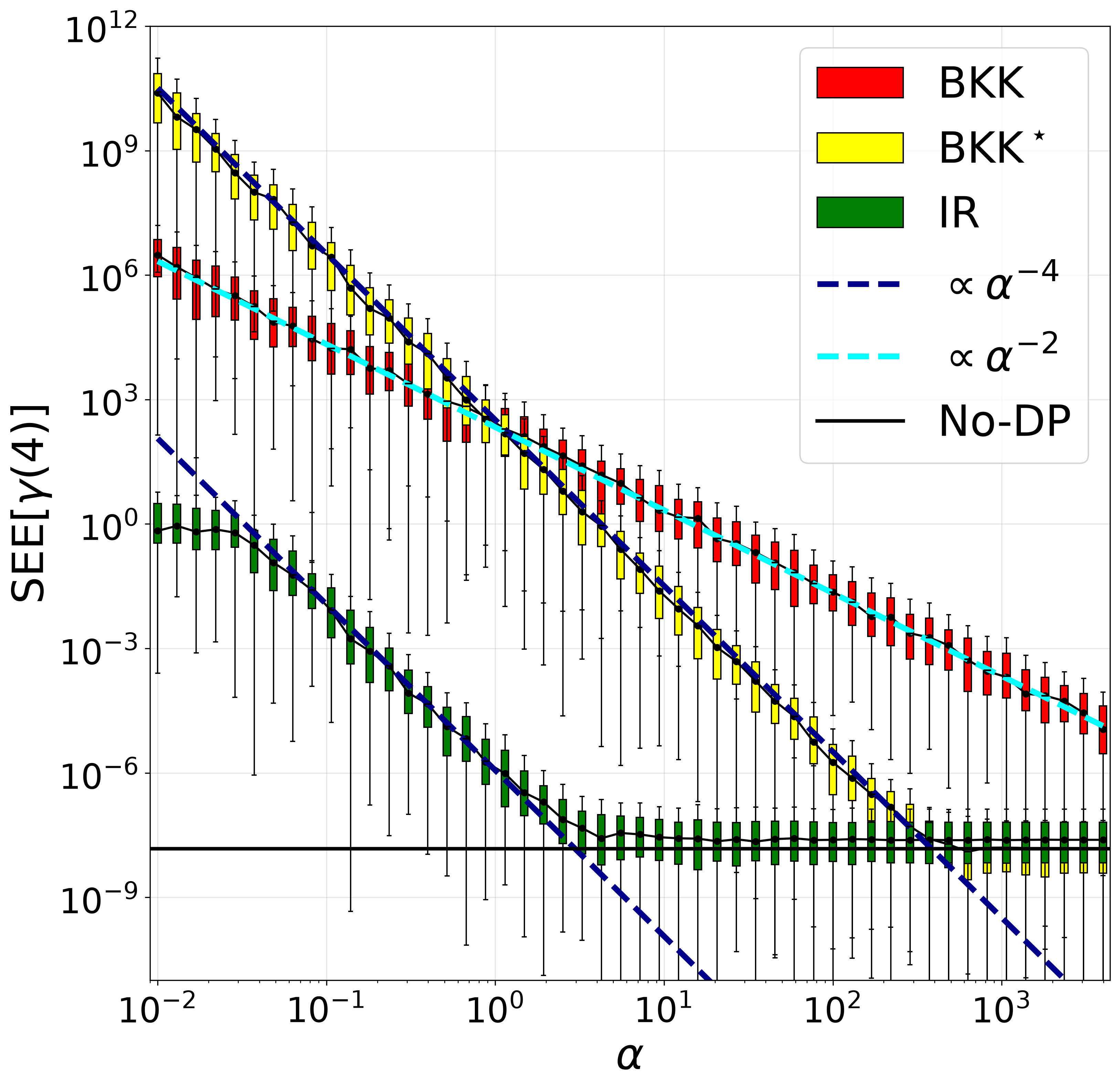}
    \hfill
    \includegraphics[width=0.26\textwidth]{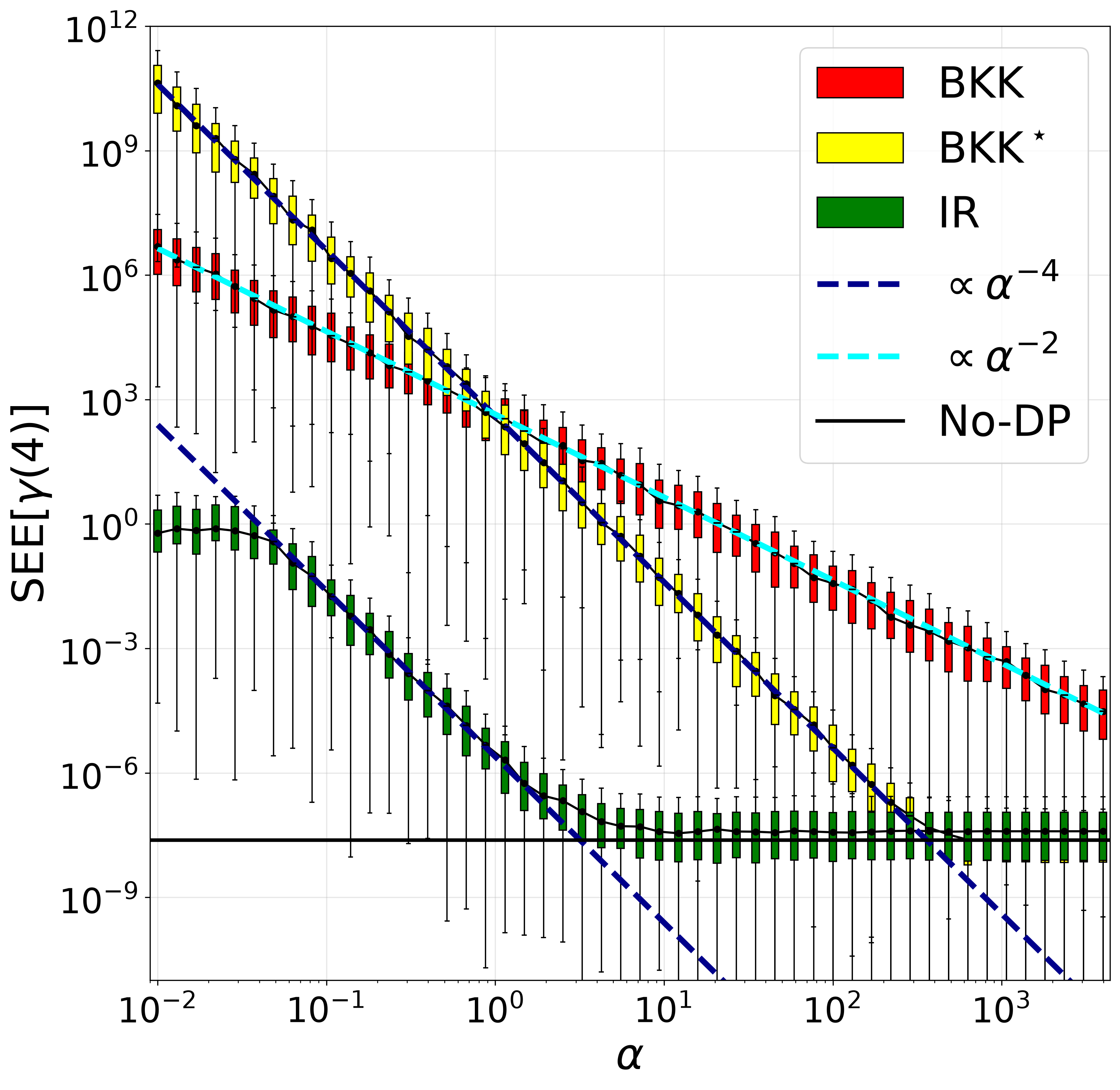}

\caption{Autocovariance estimation with IR, BKK and BKK$^\star$
for lags $h=0,\ldots,4$, from top to bottom.
In the first column, $N=2^{30}$ with 64 Monte Carlo replications.
In the second column, $N=2^{29}$ with 128 replications.
In the third column, $N=2^{28}$ with 256 replications.}
    \label{fig:additional-experiments}
\end{figure}

\end{document}